\documentclass[11pt]{amsart}

\usepackage[english]{babel}

\usepackage[a4paper, vmargin={2.5cm,4.5cm}, hmargin=2.5cm, marginparwidth=1.75cm]{geometry}

\usepackage[skip=.5\baselineskip plus 2pt,indent=17pt]{parskip}
\usepackage{layouts}

\usepackage{amsmath, amssymb, amsthm, bbm, stmaryrd}
\usepackage{centernot}
\usepackage{mathtools}
\usepackage{comment}
\usepackage{hyperref}

\usepackage{tikz-cd}

\usepackage[shortlabels]{enumitem}

\usepackage[dvipsnames]{xcolor}
\usepackage{pifont}
\usepackage{graphicx}
\usepackage{pgfplots}
\pgfplotsset{compat=1.18, width=10cm}
\usepackage{tikz}

\theoremstyle{plain}
\newtheorem{theorem}{Theorem}[section]
\newtheorem*{theorem*}{Theorem}
\newtheorem*{question*}{Question}
\newtheorem{lemma}[theorem]{Lemma}
\newtheorem{proposition}[theorem]{Proposition}
\newtheorem{corollary}[theorem]{Corollary}

\newtheorem{mainthm}{Theorem}

\theoremstyle{definition}
\newtheorem{introdef}[mainthm]{Definition}
\newtheorem{remark}[theorem]{Remark}
\newtheorem{definition}[theorem]{Definition}
\newtheorem{example}[theorem]{Example}
\newtheorem*{example*}{Example}

\newtheorem{notation}[theorem]{Notation}

\numberwithin{equation}{section}

\newcommand{\dotdotdot}{, \dots \, ,}
\newcommand{\foralltext}{\quad \text{ for all }\ }

\newcommand{\cR}{\mathcal R}
\newcommand{\cM}{\mathcal M}

\newcommand{\C}{\mathbb C}
\newcommand{\N}{\mathbb N}
\newcommand{\R}{\mathbb R}

\newcommand{\leb}{\tau_{\mathrm{leb}}}

\newcommand{\cN}{\mathcal{N}}
\newcommand{\cQ}{\mathcal{Q}}

\newcommand{\norm}[1]{\left\lVert #1 \right\rVert}

\DeclareMathOperator{\re}{Re}

\DeclareMathOperator{\tr}{tr}
\DeclareMathOperator{\id}{id}

\DeclareMathOperator{\im}{Im}

\DeclareMathOperator{\Spec}{Spec}

\DeclareMathOperator{\Span}{Span}

\title{Selfless $\mathrm{W}^*$-bundles}

\author{David Jekel}
\address{David Jekel, Department of Mathematics and Statistics, University of Ottawa, Ottawa, Canada}
\email{djekel@uottawa.ca}

\author{Maxwell Ryder}
\address{Maxwell Ryder, Mathematical Institute, University of Oxford, Oxford, United Kingdom}
\email{maxwell.ryder@magd.ox.ac.uk}

\author{Stuart White}
\address{Stuart White, Mathematical Institute, University of Oxford, Oxford, United Kingdom}
\email{stuart.white@maths.ox.ac.uk}

\thanks{This work was funded by EU Horizon Marie Sklodowska Curie Action FREEINFOGEOM, grant id: 101209517 (DJ), and by the Engineering and
	Physical Sciences Research Council [EP/X026647/1] (MR, SW). Some of the final work on this paper was undertaken at the thematic trimester on operator algebras at the Institut Henri-Poincar{\'e}, supported by ANR-10-LABX-59-01.  For the purpose of open access, the authors have applied a CC-BY license to any author accepted manuscript arising from a submission of this paper.  Views and opinions expressed are those of the author(s) only and do not necessarily reflect those of the European Union or the Research Executive Agency. Neither the European Union nor the granting authority can be held responsible for them.}

\date{}

\begin{document}
	
	\begin{abstract}
	We develop asymptotic freeness methods for bundles of von Neumann algebras, analogous to Robert's concept of selflessness for $\mathrm{C}^*$-algebras or the applications of Popa's asymptotic freeness theorem for von Neumann algebras.  We say that a $\mathrm{W}^*$-bundle $(\mathcal{M},K)$ is selfless if the embedding of $(\mathcal{M},K)$ into the fibrewise free product bundle $(\mathcal{M},K) * (L^\infty[0,1],\tau_{\leb})$ is existential, or if $(\cM,K)$ admits a net $u_i$ that is asymptotically free Haar unitary with respect to the trace, uniformly over the fibres.  Combining free probability techniques with Baire category and approximation arguments, we show that selflessness of a $\mathrm{W}^*$-bundle implies several regularity properties, including real rank zero, stable rank one, and comparison of projections.  As consequences, we obtain Dixmier averaging in operator norm, computation of $K$-theory, and classification of traces and quasitraces.  We also show that several classes of $\mathrm{W}^*$-bundles are selfless, including all locally trivial bundles of $\mathrm{II}_1$ factors.
	\end{abstract}
	
	\maketitle
	
	\section{Introduction}
	
	Self-adjoint operator algebras are $*$-subalgebras of the algebra of bounded operators on a Hilbert space. They divide into two branches -- $\mathrm{C}^*$-algebras and von Neumann algebras  -- according to whether they are closed in the norm, or the strong operator topology.  These algebras have topological and measure theoretic flavours respectively, as seen in the commutative case, where the Gelfand transform shows that every commutative $\mathrm{C}^*$-algebra arises as the continuous functions vanishing at infinity on a locally compact Hausdorff space, while abelian von Neumann algebras all take the form $L^\infty(X,\mu)$ for some measure space $(X,\mu)$. This paper is concerned with operator algebras on the interface between $\mathrm{C}^*$-algebras and von Neumann algebras. Precisely, we consider section algebras of continuous bundles of tracial von Neumann algebras. These objects -- called (tracial) $\mathrm{W}^*$-bundles -- blend the topology of the base space with the measure-theoretic behaviour of the von Neumann algebra fibres, and were introduced by Ozawa in \cite{Ozawa2013} to abstract arguments in the structure theory of simple nuclear $\mathrm{C}^*$-algebras. Subsequently, they have become part of a toolkit for transferring concepts between von Neumann and $\mathrm{C}^*$-algebras (\cite{BBSTWW,CCEGSTW}) as well as frameworks for studying continuous versions of von Neumann algebraic problems (\cite{Hayes2026generators}), and (universal functions on) the spaces of non-commutative laws (see \cite[Section 13.6]{JekelThesis} and \cite[Section 2, see Remark ~2.5]{HJNS2021}).
	
	
	The purpose of this paper is to develop asymptotic freeness methods in the $\mathrm{W}^*$-bundle framework, in the spirit of Popa's work \cite{Popa95} for $\mathrm{II}_1$ factors and Robert's recent concept of selflessness \cite{Rob24} for $\mathrm{C}^*$-algebras, to obtain regularity results for a range of $\mathrm{W}^*$-bundles.  We will discuss these ideas later in the introduction together with most of the of our main results, but first let us give an easy to state example of what can be achieved using these methods.
	
	Recall that a $\mathrm{II}_1$ factor $M$ has a continuous dimension range, given by the unique trace $\tau:M\to\mathbb C$ which determines the size of projections in $M$ in just the same way that the trace determines the rank of projections in matrices. Precisely, Murray and von Neumann's foundational work shows that every value in $[0,1]$ occurs as the trace of a projection in $M$ and for projections $p,q\in M$, $p$ is subequivalent to $q$ (i.e., there is some $v\in M$ -- a partial isometry -- with $v^*v=p$ and $vv^*\leq q$) if and only if $\tau(p)\leq \tau(q)$.\footnote{This result is actually first expressed in \cite[Lemma 8.3.1]{MvN1936ROO1} in terms of dimension functions on left $M$-modules rather than traces of projections.  The trace is constructed in Section 15 and shown to be (in modern terminology) a $1$-quasitrace \cite[Lemma 15.4.2]{MvN1936ROO1}, while additivity is proved in their second paper \cite[Section 2]{MvN1937ROO2}.} Asymptotic freeness allows Murray--von Neumann comparison to be achieved continuously. 
	
	\begin{mainthm}\label{Intro:ThmA}
		Let $K$ be a compact Hausdorff space and let $M$ be a $\mathrm{II}_1$ factor with trace $\tau$.  Given two functions $p,q$ from $K$ into the projections on $M$ which are continuous with respect to the $\|\cdot\|_2$-norm and satisfy $\tau(p(t))\leq \tau(q(t))$ for all $t\in K$, there exists a $\|\cdot\|_2$-continuous map $v:K\to M$ with $v^*(t)v(t)=p(x)$ and $v(t)v(t)^*\leq q(t)$ for all $t\in K$ (see Theorem \ref{thm: classification of projections} and Proposition \ref{prop: trivial implies selfless}).
	\end{mainthm}
	
	To our knowledge, these continuous Murray--von Neumann comparison problems first arose explicitly in \cite{CCEGSTW}, which gave a positive answer in the case that $M$ has Murray and von Neumann's property $\Gamma$ (\cite[Theorem E]{CCEGSTW}).  Last year, Farah and Vaccaro combined Popa and Takesaki's work \cite{PopaTakesaki93} showing that the unitary group of the hyperfinite $\mathrm{II}_1$ factor is $\|\cdot\|_2$-contractible\footnote{Popa and Takesaki in fact achieve this result for any $\mathrm{II}_1$ factor $M$ such that $M\,\overline{\otimes}\,\mathcal B(\ell^2)$ has a trace scaling one parameter group of automorphisms.} with further continuous selection arguments\footnote{Michael's selection theorem is also fundamental in \cite{PopaTakesaki93}.} to obtain Theorem \ref{Intro:ThmA} in the case that $K$ is one dimensional, or when $M$ tensorially absorbs the free group factor on infinitely many generators (\cite{FarahVaccaro}).\footnote{Today, via openAI's \cite{OpenAIFGF} (see also \cite{ShlyakhtenkoFGF}), the number of generators is no longer relevant.}  
	
	Theorem \ref{Intro:ThmA} is definitive: no restriction either on the base space $K$, or the $\mathrm{II}_1$ factor $M$ is required. Our approach is inspired by DJ's use of Popa's asymptotic freeness theorem (\cite{Popa95}) to obtain a full resolution of the Popa--Takesaki contractibility problem (\cite{Jekel25}). We will give a sketch of the proof of Theorem \ref{Intro:ThmA} in Subsection \ref{subsec: proof techniques}.  
	
	In the next two sections of the introduction (Sections \ref{S1.1} and \ref{S1.2}), we describe $\mathrm{W}^*$-bundles, indicating the role their structure plays in results for simple $\mathrm{C}^*$-algebras, and set out existing local-to-global methods for analysing $\mathrm{W}^*$-bundles based mainly on asymptotically central sequences. We then contrast asymptotic freeness with asymptotic centrality, describing the impact of asymptotic freeness on von Neumann and $\mathrm{C}^*$-algebras (Section \ref{S1.3}), before outlining the definition of selfless $\mathrm{W}^*$-bundles in Section \ref{S1.4} and describing examples in Section \ref{S1.5}.

	\subsection{$\mathrm{W}^*$-bundles and tracial completions}\label{S1.1}
	
	Ozawa formalised tracial $\mathrm{W}^*$-bundles over a compact Hausdorff space $K$ as those $\mathrm{C}^*$-algebras $\mathcal M$ with a central copy of $C(K)$ and a faithful tracial conditional expectation $E\colon \mathcal M\to C(K)$ such that the operator norm unit ball of $\mathcal M$ is complete in the uniform $2$-norm $\|a\|_{2,K}\coloneqq \|E(a)^*E(a)\|_{C(K)}^{1/2}$. Each $\tau\in K$, gives a trace on $\mathcal M$ by $\mathrm{ev}_{\tau}\circ E$, also denoted by $\tau$.  The completeness condition ensures that the GNS representations $\pi_\tau(\mathcal M)$, associated to points of $K$ are automatically tracial von Neumann algebras (\cite[Theorem 11]{Ozawa2013}).  These are known as the \emph{fibres} of $\mathcal M$, and elements $a\in\mathcal M$ can be seen as continuous sections of a bundle over $K$ taking the values $\pi_\tau(a)$ in the fibres $\pi_\tau(\mathcal M)$. The most basic example is the \emph{trivial $\mathrm{W}^*$-bundle} over $K$ with a tracial von Neumann algebra $M$ as the constant fibre. This is the algebra
	\begin{equation}
		C_\sigma(K,M)=\{f:K\to M\ |\ f\text{ is }\|\cdot\|\text{-bounded and }\|\cdot\|_2\text{-continuous}\},
	\end{equation}
	and can be used to build further examples, namely subtrivial and locally trivial  bundles. The former can be used, for example, to consider continuously varying families of subfactors (see \cite[Section 5]{Evington2018}).  Following Ozawa's \cite{Ozawa2013}, an expository account of the theory was given in Evington's thesis (\cite{Evington2018}) which explicitly sets out the viewpoint of these algebras as (the section algebras of) bundles of von Neumann algebras.
	
	A very different source of examples of $\mathrm{W}^*$-bundles, and indeed the reason behind their introduction, come from tracial completions of $\mathrm{C}^*$-algebras. For a unital $\mathrm{C}^*$-algebra $A$, the tracial state space $T(A)$ is weak$^*$-compact convex subset of $A^*$ which additionally has the structure of a Choquet simplex (see \cite[Theorem 3.1.18]{Sakai:Book}, for example).  Each trace $\tau\in T(A)$ gives rise to a corresponding $2$-seminorm $\|a\|_{2,\tau}\coloneqq \tau(a^*a)^{1/2}$ and the GNS-representation $\pi_\tau$ gives rise to an associated von Neumann algebra $\pi_\tau(A)''$. One way to construct $\pi_\tau(A)''$ without explicitly building the GNS representation is by completing the unit ball of $A$ with respect to $\|\cdot\|_{2,\tau}$ (after quotienting by the kernel of $\|\cdot\|_{2,\tau}$). The \emph{uniform tracial completion} of $A$, denoted $\overline{A}^{T(A)}$, is obtained in the same way, using the \emph{uniform trace (semi)norm} $\|a\|_{2,T(A)}\coloneqq \sup_{\tau\in T(A)}\|a\|_{2,\tau}$.  When $A$ has a unique trace $\tau$, the uniform tracial completion $\overline{A}^{T(A)}$ is just $\pi_\tau(A)''$, and similarly when $A$ has finitely many extremal traces, then $\overline{A}^{T(A)}$ is just the finite part of the bidual (which is the finite direct sum of the GNS-representations $\pi_\tau(A)''$ at these extreme traces), and so a finite von Neumann algebra.  In general, the tracial completion of a $\mathrm{C}^*$-algebra will not be a von Neumann algebra, but in the case when $T(A)$ is a \emph{Bauer simplex} -- i.e. the set of extreme points is closed -- Ozawa showed that $\overline{A}^{T(A)}$ is a $\mathrm{W}^*$-bundle whose fibres are the von Neumann algebras generated by the GNS-representations of the extreme traces of $A$ (\cite[Theorem 3]{Ozawa2013}, see also \cite[Section 3.6]{CCEGSTW}). That is, $\overline{A}^{T(A)}$ is obtained by gluing together all the extremal GNS-representations in a continuous way.  Beyond the Bauer setting, $\overline{A}^{T(A)}$ has the structure of a \emph{tracially complete $\mathrm{C}^*$-algebra} (formalised in \cite{CCEGSTW}), which is morally a kind of affine bundle of the GNS-representations of $A$. 
	
	Tracial completions, and hence $\mathrm{W}^*$-bundles, provide tools for bridging between $\mathrm{C}^*$-algebras and von Neumann algebras, and have been instrumental in the structure and classification of simple $\mathrm{C}^*$-algebras. The underlying idea is that the ultraproduct $A_\omega$ of $A$ sits in a short exact sequence\footnote{The first instance of this idea (\cite{MatuiSato12}), and subsequent follow up papers on the Toms--Winter conjecture, used the central sequence version of the trace--kernel extension. The power of \eqref{TraceKernel} was revealed later in Schafhauser's proof of the quasidiagonality theorem (\cite{Schafhauser:Crelle}).}
	\begin{equation}\label{TraceKernel}
		0\longrightarrow J_A\longrightarrow A_\omega\longrightarrow (\overline{A}^{T(A)})^\omega\longrightarrow 0,
	\end{equation}
	where $(\overline{A}^{T(A)})^\omega$ is the ultrapower of the tracial completion -- an ultrapower of $\mathrm{W}^*$-bundles in the sense of \cite[Section 3.2]{BBSTWW}, in the case when $T(A)$ is a Bauer simplex.  This enables problems about $A_\omega$ to be tackled by lifting back properties of the quotient $(\overline{A}^{T(A)})^\omega$ to $A_\omega$ provided $A$ satisfies a suitable comparison hypothesis (which we will not go in to here).  This strategy is at the heart of work on the Toms--Winter conjecture (\cite{CETWW21,kir14}), and the abstract approach to classification (\cite{CGSTW}), but also underpins the recent results that simple finite pure $\mathrm{C}^*$-algebras have stable rank one  (\cite{Lin2025}), and simple $\mathrm{C}^*$-algebras which have strict comparison with respect to a unique trace are automatically selfless (\cite{Rob26}).  The sort of properties needed on the quotient depend of course on the application, but typically what is required is an appropriate von Neumann algebra version of the desired property on $A_\omega$.  For example in the selflessness theorem of \cite{Rob26}, the relevant input is Popa's asymptotic freeness theorem for $\mathrm{II}_1$ factors, and the goal is to lift this back to $A_\omega$. In the classification theorem, one needs to classify maps from nuclear $\mathrm{C}^*$-algebras into these quotients by traces and have a full $K$-theory computation for these quotients.
	
	Accordingly, the trace--kernel lifting strategy is easiest to implement when $\mathcal M\coloneqq\overline{A}^{T(A)}$ is a von Neumann algebra, or even better a $\mathrm{II}_1$ factor: many decades of von Neumann algebra theory is available on the quotient. For this reason, the foundational results using trace--kernel techniques were obtained in the unique trace setting (\cite{MatuiSato12,MatuiSato14,Schafhauser:Annals}). In order to advance beyond finite-dimensional trace simplices, one needs to know that $\overline{A}^{T(A)}$ (or its ultrapower) shares the essential properties of a finite von Neumann algebra used in any particular trace--kernel lifting argument. This leads to the following overarching question.
	\begin{quote}
		\emph{How much like a finite von Neumann algebra is the uniform tracial completion of a separable (simple nuclear) $\mathrm{C}^*$-algebra?} 
	\end{quote}
	In our setting, this asks whether $\mathrm{W}^*$-bundles are spiritually closer to $\mathrm{C}^*$-algebras or von Neumann algebras, i.e., does the topology of the base space or the measurabilty of the fibres dominate? Applications will need broadly applicable conditions which force a factorial $\mathrm{W}^*$-bundles to have analogous properties to $\mathrm{II}_1$ factors.
	
	
	\subsection{Trace--kernel techniques and local-to-global arguments}\label{S1.2}
	
	Up to now, progress on the structure of tracially complete $\mathrm{C}^*$-algebras and $\mathrm{W}^*$-bundles has primarily come from local-to-global arguments aiming to glue together properties of the fibres (\cite{FarahVaccaro} using continuous selection, is to our knowledge the singular exception). Some of these arguments work generally, either via partition of unity arguments over $K$, or via Hahn--Banach arguments. The latter is typically only possible when the conditions to be glued are preserved under convex combinations; one instance is \cite[Theorem 4.11]{CCEGSTW}, which shows that amenability of all fibres, can be combined into a global uniform $2$-norm completely positive approximation property. However, most of the properties needed in trace kernel lifting methods are not compatible with either of these processes. For example, given a $\mathrm{II}_1$-factor bundle $\mathcal M$, certainly every fibre has a projection of trace $1/2$, but combining projections either via convexity or a direct partition of unity argument will not yield a projection. It is unclear whether a $\mathrm{II}_1$-factor bundle necessarily has a projection $p$ of global trace $1/2$, and if so, whether $p$ can be chosen to be equivalent to $1-p$, and so give rise to a unital embedding $M_2\hookrightarrow \mathcal M$.
	
	Accordingly, more sophisticated local-to-global arguments are needed. A major tool for this has been the presence of suitable approximately central sequences: an appropriate version of Murray and von Neumann's property $\Gamma$ for tracially complete $\mathrm{C}^*$-algebras (cf. Definition \ref{def: uniform Gamma}. \cite[Definition 2.1]{CETWW21}). In the $\mathrm{W}^*$-bundle framework, property $\Gamma$ allows partition of unity arguments to be performed with approximately central orthogonal projections whose trace functions realise a specified partition of unity. For example, Ozawa's trivialisation theorem shows that for a $\mathrm{W}^*$-bundle over $K$ whose fibres are copies of the hyperfinite $\mathrm{II}_1$ factor and which has this global version\footnote{As the fibres are copies of the hyperfinite $\mathrm{II}_1$ factor, such a bundle has property $\Gamma$ fibre-wise.} of property $\Gamma$ is automatically trivial (\cite[Theorem 15]{Ozawa2013}).  This, and the generalisation to complemented partitions of unity for tracially complete $\mathrm{C}^*$-algebras in \cite{CETWW21,CCEGSTW}, has provided a route to the sort of properties needed in trace--kernel lifting arguments (particularly in situations involving Jiang-Su stable $\mathrm{C}^*$-algebras, where the tensorial absorption hypothesis immediately gives property $\Gamma$). Of particular relevance to this paper is the specialisation of the results \cite[Theorems 7.17 and 7.18]{CCEGSTW} to the $\mathrm{W}^*$-bundle framework. This classifies projections in a $\mathrm{II}_1$-factor bundle with property $\Gamma$ by their rank function on $K$ in the following sense (and so gives Theorem \ref{Intro:ThmA} when $M$ has property $\Gamma$).
	
	\begin{introdef} \label{def: classification of projections}
		A $\mathrm{W}^*$-bundle $(\cM,K)$ has \emph{classification of projections} if
		\begin{enumerate}[(i)]
			\item it has \emph{existence of projections}: for every $\varphi \in C(K,[0,1])$ there exists a projection $p \in \cM$ with $\tau(p) = \varphi(\tau)$ for $\tau \in K$; and
			\item it has \emph{comparison of projections}: for projections $p,q\in\cM$ with $\tau(p) \leq \tau(q)$ for all $\tau \in K$,  there exists a partial isometry $v \in \cM$ with $vv^* = p$ and $v^*v \leq q$.
		\end{enumerate}
	\end{introdef}
	
	Furthermore, specialising recent work of Evington and Tikuisis (\cite{EvingtonTikuisis}) to the $\mathrm{W}^*$-bundle framework gives stable rank one and real rank zero for $\mathrm{II}_1$ factorial $\mathrm{W}^*$-bundles with property $\Gamma$. Combining the classification of projections with having enough projections to understand positive elements (real rank zero) gives complete access to  dimension functions.  In particular all traces on $\mathcal M$ come from probability measures on $K$ (and there are no quasitraces which are not traces);\footnote{This result was earlier obtained by Evington (\cite{Evington25}).} equivalently they are all $\|\cdot\|_{2,K}$-continuous (in just the same way that the trace on a $\mathrm{II}_1$ factor is automatically normal). This is an instance of the \emph{trace problem}, whose full incarnation asks whether all traces on a factorial tracially complete $\mathrm{C}^*$-algebra $(\mathcal M,X)$ are automatically $\|\cdot\|_{2,X}$ continuous (i.e that $T(\mathcal M)=X$); see \cite[Question 1.1]{CCEGSTW}. This should be viewed as an analogous to the fundamental fact that the unique trace on a $\mathrm{II}_1$ factor is automatically normal.
	
	The challenge we address here is to find methods to obtain the same results outside the setting of property $\Gamma$. Even for trivial bundles $C_\sigma(K,M)$, essentially no global properties have been obtained unless the fibre has property $\Gamma$. 
	
	\subsection{Asymptotic freeness and selfless operator algebras}\label{S1.3} We now turn to the concept of asymptotic freeness from the theory of free probability. The framework is given by viewing a $\mathrm{C}^*$ or von Neumann algebra $A$ equipped with a state $\varphi$ as an algebra of ``noncommuting random variables'' with the expectation given by a state $\varphi$ (which is often a trace). The direct generalisation of classical probabilistic independence is described by tensor products, but this certainly does not take full advantage of the non-commutative setting.  Voiculescu recognised in \cite{Voiculescu1985} that reduced free products provide another analogue of independence, leading him to develop the theory of free probability.  Ever since Voiculescu's later discovery that free independence arises in the large-$n$ limit of many natural random matrix models \cite{voiculescu1991limit}, there have been profound interactions between operator algebras and random matrix theory. This has cut both ways, with random matrix methods underpinning major structural results particularly for the operator algebras associated to free groups, and operator algebraic applications spurring the development of new results and techniques in random matrix theory. Highlights include \cite{VoiculescuFE3,Ge:Prime} on indecomposability of free group factors, \cite{HaagerupThorbjornsen} giving strong convergence random matrix models with applications to the BDF-theory for the reduced group $\mathrm{C}^*$-algebras of the free group, and the resolution of the Peterson--Thom conjecture across \cite{Hayes2022PT,belinschi2022strong,bordenave2023norm,dlSM2024,Parraud2024tensor,CGVvH2024strong2}.
	
	
	For each type of independence, one can study approximate versions, or asymptotic independence that arises internally from the algebra itself.  In an atomless classical standard probability space, for instance, there exists a sequence of uniform random variables $(Y_n)$ that are asymptotically tensor-independent as $n \to \infty$ from any fixed family of random variables; indeed, we can assume that the probability space is $[0,1]$ with Lebesgue measure and express $L^\infty[0,1] \cong L^\infty[0,1]^{\overline{\otimes} \infty}$ and take $Y_n$ from the $n$th tensorand.  In a $\mathrm{II}_1$ factor, the existence of asymptotically tensor-independent elements coincides with Murray and von Neumann's property $\Gamma$. That is (using a reformulation due to Diximier in \cite{Diximer1969}), there is an embedding of $L^\infty[0,1]$ into an ultrapower $M^\omega$ of $M$ which is tensorially independent from the canonical copy of $M\subset M^\omega$.
	
	Surprisingly, while asymptotically central sequences need not exist, Popa showed that all $\mathrm{II}_1$ factors admit asymptotically free sequences in \cite{Popa95} through a powerful application of his local quantisation technique going back through \cite{Popa1981}. That is, there is a copy of $L^\infty[0,1]$ in free position from $M$ inside $M^\omega$.\footnote{In fact Popa's theorem goes further and shows that for an irreducible subfactor $N\subset M$, one can in fact find  the copy of $L^\infty[0,1]$ inside $N^\omega\subset M^\omega$.} By taking a Haar unitary $u$ in $L^\infty[0,1]$, it follows that $uMu^*$ and $M$ are free subalgebras of $M^\omega$. Conversely, it is straightforward to check that Popa's asymptotic freeness property characterises type $\mathrm{II}_1$ factoriality for a tracial von Neumann algebra (see, the beginning of Section \ref{S3.1} below).  Popa's original motivation appears to have been two-fold: the ideas inspired his construction of irreducible subfactors of all possible index greater than $4$ in \cite{Popa1993}, and also the search for potential abstract characterisations of being a free group factor.\footnote{While the particular suggestions made in Section 3.2 of \cite{Popa95} do not characterise the free group factor (Ozawa's later discovery of solidity gives rise to counter examples), the section is notable for its suggestion -- very topical in light of openAI's recent resolution of the free group factor problem (\cite{OpenAIFGF}; see also Shlyakhtenko's account \cite{ShlyakhtenkoFGF}) -- that the free group factors should all be isomorphic. The problem, raised in \cite[Section 3.2]{Popa95} of abstractly characterising the free group factor is now even more important.} While for some time after its introduction direct applications of Popa's asymptotic freeness theorem were not so extensive, like a fine wine it has aged very well; today asymptotic freeness feels a central concept in operator algebras.  Within the last couple of years, Popa's asymptotic freeness theorem has played a key role in DJ's proof of contractibility of the unitary group for $\mathrm{II}_1$ factors \cite{Jekel25}, the proof of genericity of irreducible subfactors \cite{LN2025irred} and \cite[Proposition 3.30]{GKEPT2026}, as well as OpenAI's recent resolution of the generator problem for von Neumann algebras \cite{OpenAIgeneratorproblem}.  A common strategy in each of these applications is to prove certain properties using free probabilistic tools and then transfer them to a much more general setting via Popa's theorem. In the type $\mathrm{III}$ setting, Houdayer and Marrakchi recently showed that asymptotic freeness coincides with Connes' bicentralizer property (\cite{HM2025typeIIIselfless}, building on the earlier work \cite{HoudayerIsono} of Houdayer and Isono).
	
	In the setting of a $\mathrm{C}^*$-probability space $(A,\sigma)$, the analogous asymptotic freeness property was introduced relatively recently.  In 2023, Robert (\cite{Rob24}) defined a non-trivial $\mathrm{C}^*$-probability space $(A,\sigma)$ to be \emph{selfless} if there is an embedding $\theta$ of $(A,\sigma)$ into the norm ultrapower $(A_\omega,\sigma_\omega)$ so that $\theta(A)$ is in free position from the diagonal copy of $A$ with respect to the canonical state $\sigma_\omega$ on $A_\omega$. Equivalently, if there is an embedding of $(C(\mathbb T),\leb)\hookrightarrow (A_\omega,\sigma_\omega)$ (where $\leb$ is the trace obtained from the normalized Lebesgue measure on $\mathbb T$) free from the image of $A$.  Just as Popa's asymptotic freeness property forces a tracial von Neumann algebra to be a $\mathrm{II}_1$ factor, being selfless forces a lot of structure on a $\mathrm{C}^*$-algebra (\cite[Theorem 3.1]{Rob24}). In particular, if $A$ is selfless with respect to a trace $\tau$ with faithful GNS-representation, then $A$ is simple, and $\tau$ is the unique trace. Moreover, $A$ enjoys analogues of two fundamental properties of $\mathrm{II}_1$ factors: the uniform Diximier property (for each $x\in A$, the element $\tau(x)1$ can be approximated in norm by averages of unitary conjugates of $x$), and importantly \emph{strict comparison}. Getting into the details of strict comparison would take us too far off topic, but in a nutshell it is the appropriate $\mathrm{C}^*$-analogue of Murray and von Neumann's comparison of projections in a $\mathrm{II}_1$ factor, and simple $\mathrm{C}^*$-algebras with strict comparison with respect to a unique tracial state are those which are most akin to a $\mathrm{II}_1$ factor. Furthermore strict comparison, particularly with respect to a unique tracial state has numerous consequences: to give one example, such algebras can be used as codomains in powerful classification theorems (see \cite{Robert12,CHS,CGSTW2}).
	
	The real power of Robert's work only became evident in late 2024, when the authors of \cite{AGKEP2025comparison} noticed that ideas of Louder and Magee from \cite{LM:JFA} can be used to obtain strict comparison for the reduced group $\mathrm{C}^*$-algebra of free groups on finitely many generators. Up to then, while the power of strict comparison with respect to a unique trace was well appreciated by experts, naturally occurring examples (outside the simple nuclear setting) were rare.\footnote{One of very few naturally occurring non-nuclear examples prior to \cite{AGKEP2025comparison} was strict comparison for $C^*_r(\mathbb F_\infty)$. This follows from work of Dykema and R{\o}rdam (\cite{DykRor1998projections}) in the 90s, as noted by R{\o}rdam and recorded by Robert in \cite[Section 6]{Robert12}.} A prominent application was quickly given by Kunnawalkam Elayavalli and Schafhauser (\cite{SKE2025Tarski}), who used strict comparison to access the methods of \cite{Schafhauser:Annals,CGSTW} and show that the $\mathrm{C}^*$-algebras associated to free groups of different rank are not elementarily equivalent. Subsequently, a whole host of examples of simple $\mathrm{C}^*$-algebras have been found where the route to strict comparison is through selflessness (such as  \cite{HRKE,Vigdorovich2026,FKOM26}). The first phase of this large activity mainly ran through extensions of the rapid decay and quantified freeness ideas from \cite{AGKEP2025comparison,LM:JFA} and the second was powered by Ozawa's recent Toeplitz methods of \cite{Ozawa2025proximality}, which allow selflessness to be obtained for many $\mathrm{C}^*$-simple groups in a more dynamical fashion. 
	
	In a very recent development, Robert discovered the $\mathrm{C}^*$-algebraic analogue of Popa's asymptotic freeness theorem, giving a route from strict comparison with respect to a unique tracial state to selflessness (\cite{Rob26}). But while the two conditions are equivalent, and a-priori the route from comparison with respect to a unique trace back to selflessness is technically harder than obtaining comparison from selflessness, the powerful theories of strong convergence, and free probability have led to highly effective tools for verifying asymptotic freeness, where no direct route to comparison is in sight.
	
	\subsection{Selfless $\mathrm{W}^*$-bundles}\label{S1.4}
	
	In this paper we examine asymptotic freeness in the land between $\mathrm{C}^*$-algebras and $\mathrm{W}^*$-algebras, introducing the appropriate analogue of selflessness for a factorial $\mathrm{W}^*$-bundle $\mathcal M$ over $K$. This asks for a sequence of unitaries $(u_n)$ in $\mathcal M$ which is asymptotically free from $\mathcal M$ in a uniform fashion. That is, not only do we want the sequences $(\pi_\tau(u_n))$ to be asymptotically free from finite families in $\pi_\tau(\mathcal M)$ for each $\tau\in K$, but the estimates witnessing the freeness hold uniformly over $\tau\in K$ (see Proposition \ref{prop: characterisations of selflessness} for a precise quantified statement). 
	
	To package this cleanly, we develop the theory of free products of $\mathrm{W}^*$-bundles in Section \ref{subsec: free products of bundles}.  The free product of $(\mathcal{M},K)$ and $(\mathcal{N},L)$ is a bundle over $K \times L$ whose fibres are the tracial von Neumann algebra free products of the fibres of $\mathcal{M}$ and $\mathcal{N}$. This is obtained by considering the tracial (quotient) completion of the universal unital $\mathrm{C}^*$-algebra free product of $\mathcal M$ and $\mathcal N$ with respect to the collection of the free product traces $\tau*\sigma$ with $\tau\in K$ and $\sigma\in L$. In particular, the free product of trivial bundles $C_\sigma(K,M)$ and $C_\sigma(L,N)$ is the trivial bundle $C_\sigma(K\times L,M*N)$, and in the case when the base spaces are one-point sets, this reduces to the usual von Neumann algebraic free product. Once the language of a $\mathrm{W}^*$-bundle free product has been set up, the definition of selflessness takes the familiar form from Popa and Robert's work: the existence of an embedding from a free product $(\cM,K) * (L^\infty[0,1],\leb)$ into an ultrapower of $(\cM,K)$ that restricts to the diagonal embedding on $(\cM,K)$.  Just as in the $\mathrm{C}^*$ and $\mathrm{W}^*$ cases, selflessness of a $\mathrm{W}^*$-bundle $(\cM,K)$ can also be expressed from the viewpoint of (continuous) model theory by saying that the embedding of $(\cM,K)$ into the free product $(\cM,K) * (L^\infty[0,1],\leb)$ is \emph{existential}; we collect a number of technical aspects regarding existential embeddings in Appendix \ref{app: existential embeddings}.
	
	\begin{introdef}
		A $\mathrm{W}^*$-bundle $(\cM,K)$ is \emph{selfless} if there exists a free ultrafilter $\omega$ on some indexing set $I$ and an embedding of $\mathrm{W}^*$-bundles
		\begin{equation}
			\psi: (\cM,K)*(L^\infty[0,1],\leb)\hookrightarrow (\cM^\omega,K^\omega)
		\end{equation}
		such that the diagram
		\begin{equation}
			\begin{tikzcd}
				{(\mathcal{M},K)} \arrow[rd, "\iota"', hook] \arrow[rr,, hook] &   & {(\mathcal{M}^\omega,K^\omega)} \\
				& {(\mathcal{M},K)*(L^\infty[0,1],\leb )} \arrow[ru, "\psi"', dashed, hook] &                                
			\end{tikzcd}
		\end{equation}
		commutes, where the top row is the canonical inclusion of $\cM$ into its ultrapower.
	\end{introdef}
	
	Since free products of nontrivial tracial von Neumann algebras are typically factors,\footnote{The free product only fails to be a factor if the two algebras have finite-dimensional summands with the weights satisfying certain inequalities; see \cite{Ueda2011freeproduct}.} free product traces will typically be extremal. As such, and in contrast to the tensor product, for $\mathrm{W}^*$-bundles $\cM$ and $\cN$ over $K$ and $L$, and $\sigma\in L$, the map $T(\cM)\to T(\cM*\cN)$ given by $\tau\mapsto \tau*\sigma$ is not affine: all the traces in the image are extremal. Accordingly it is important to appreciate that the $\mathrm{W}^*$-bundle free product is built only from the free products of traces from $K$ and $L$ (and not from free products of traces coming from probability measures on $K$ and $L$ which are not both Dirac masses, i.e. not from the non-extreme traces of the Bauer simplex $\mathrm{Prob}(K)$). The lack of affineness of the free product also makes this theory difficult to generalize to tracially complete $\mathrm{C}^*$-algebras. Suppose one starts with a tracially complete $\mathrm{C}^*$-algebra $(\cM,X)$ over a Chouquet simplex $X$ that is not Bauer, and tries to build an analogous free product with a tracial von Neumann algebra $(N,\sigma)$ using the closure of the collection of free product traces $\tau*\sigma$ where $\tau\in\partial_e(X)$. Then a limit $\mu\in X$ of extremal traces, will give rise to a trace $\mu*\sigma$ on the free product which will be extremal.  Accordingly, unlike the $\mathrm{W}^*$-bundle setting, such a construction changes the Choquet simplex $X$.  Moreover, using the easy direction of Popa's asymptotic freeness theorem, a tracially complete $\mathrm{C}^*$-algebra which is uniformly selfless at its extreme traces (in the same way as selflessness is quantified for $\mathrm{W}^*$-bundles) must already be a $\mathrm{W}^*$-bundle with $\mathrm{II}_1$ factor fibres (see Lemma \ref{Lem3.22}). For these reasons, this paper focuses on the $\mathrm{W}^*$-bundle setting.
	
	Just as the power of Robert's concept of selflessness for $\mathrm{C}^*$-algebras is the route it gives to strict comparison, so in the $\mathrm{W}^*$-bundle setting selflessness provides a tool to obtain desired von Neumann algebraic behaviour. Our first such result concerns projections: the Murray--von Neumann equivalence classes of projections in selfless $\mathrm{W}^*$-bundles are exactly given by the induced trace functions, and moreover selfless $\mathrm{W}^*$-bundles have the wealth of projections needed  to be able to infer information about the structure of positive elements from the projections (in terms of the Cuntz semigroup). 
	
	\begin{mainthm} \label{thm: RR0 and classification}
		Let $(\cM,K)$ be a selfless $\mathrm{W}^*$-bundle. Then
		\begin{enumerate}[(i)]
			\item $(\cM,K)$ has real rank zero (see Theorem \ref{thm: RR0 and FU}(i));
			\item $(\cM,K)$ has classification of projections (see Theorem \ref{thm: classification of projections}).
		\end{enumerate} 
	\end{mainthm}
	
	Turning from self-adjoints and projections to general elements and unitaries, the analogous results hold. Just as $\mathrm{II}_1$ factors have path-connected unitary groups and stable rank one, so too do selfless $\mathrm{W}^*$-bundles. 
	
	\begin{mainthm} \label{thm: trivial K1}
		Suppose that $(\cM,K)$ is a selfless $\mathrm{W}^*$-bundle. Then 
		\begin{enumerate}[(i)]
			\item every unitary $u\in\cM$ can be approximated in norm by unitaries of finite spectrum (see Theorem \ref{thm: RR0 and FU}(ii));
			\item $\cM$ has stable rank one (see Theorem \ref{thm: SR1}).
		\end{enumerate}
	\end{mainthm}
	
	Since selflessness passes to matrix amplifications (Proposition \ref{prop: selfless amplification}), these results compute the $K$-theory of a selfless $\mathrm{W}^*$-bundle $(\cM,K)$: $K_0(\mathcal M)=C(K,\mathbb R)$ and $K_1(\cM)=0$.
	
	Over the last 10 years, a major theme in the study of (simple) $\mathrm{C}^*$-algebras, both in the nuclear setting and beyond, is that good behaviour of positive elements leads to a wealth of consequences. The appropriate condition is the notion of \emph{pureness} (and certainly all selfless $\mathrm{C}^*$-algebras are pure) which has been heavily studied (see \cite{Winter12,RobertTikuisis17,PHV:ExtensionPure,Thiel2026ranks}, amongst others).  With this in mind, it is natural to look for a similar notion of regularity for tracially complete $\mathrm{C}^*$-algebras.  The results in this paper showing that very many $\mathrm{W}^*$-bundles have both a full classification of projections and real rank zero, together with the corresponding results for factorial tracially complete $\mathrm{C}^*$-algebras with property $\Gamma$, directly inspired the work \cite{EHSSTW} of Evington, Hua, Seth, Schafhauser, Tikuisis and SW, providing the insight that these two conditions\footnote{In the tracially complete setting, classification of projections is defined analogously to Definition \ref{def: classification of projections} using continuous affine functions; see \cite[Definition 3.2]{EHSSTW}.} should provide the dividing line separating tractable factorial tracially complete $\mathrm{C}^*$-algebras, from exotic examples (such as the tracial completion of Toms' examples of simple nuclear $\mathrm{C}^*$-algebras without uniform property $\Gamma$; \cite{Toms:Gamma}).  Making crucial use from a lemma provided by ChatGPT, the authors of \cite{EHSSTW} showed that the combination of real rank zero and classification of projections gives rise to property $\Gamma$ for amenable factorial tracially complete $\mathrm{C}^*$-algebras (and hence for $\mathrm{W}^*$-bundles whose fibres are copies of the hyperfinite $\mathrm{II}_1$ factor). In combination with the recent work \cite{Thiel2026ranks} of Thiel, this completed the proof of the Toms--Winter conjecture, contemporaneously with openAI's manuscripts on this topic (\cite{OpenAICuntz,OpenAIGamma}).  For these reasons, a tracially complete $\mathrm{C}^*$-algebra is said to be \emph{regular} when it has classification of projections and real rank zero.  Already the concept of regularity for tracially complete $\mathrm{C}^*$-algebras is proving fruitful in new directions -- for example, being an important aspect of the discovery that suitably regular separable $\mathrm{C}^*$-algebras are singly generated (\cite{ELN:Generators}).
	
	The essential distinction between our work and that of \cite{EHSSTW} is the different route to regularity. In the spirit of Robert's work on $\mathrm{C}^*$-algebras, we obtain regularity and hence comparison conditions (see below) from asymptotic freeness.  In contrast, \cite{EHSSTW} goes in the other direction, using comparison and divisibility conditions as an input to obtain regularity and then combine this with amenability to obtain property $\Gamma$. In the application to the Toms-Winter conjecture in \cite{EHSSTW}, one starts with pure (i.e. regular) $\mathrm{C}^*$-algebras, and then passes this regularity to the tracial completion. But, from the perspective of studying $\mathrm{W}^*$-bundles and tracial completions as objects in their own right, this is the wrong way round, as there will be very many non-regular $\mathrm{C}^*$-algebras whose tracial completion will be regular (including the examples of Villadsen and Toms from \cite{Villadsen98,Toms08}, which have regular tracial completion by \cite{Vaccaro2026}). Likewise, of course the tracial completion of a monotracial simple $\mathrm{C}^*$-algebra is a $\mathrm{II}_1$ factor, where regularity is automatic (this covers Viladensen's second family of examples of simple nuclear stably finite $\mathrm{C}^*$-algebras with higher stable rank).  So one would not want the source of regularity to be the existence of a uniform trace norm dense $\mathrm{C}^*$-algebra with nice regularity properties, and must verify that important examples of $\mathrm{W}^*$-bundles are selfless directly. We will provide a range of examples in Section \ref{sec: examples} below, all using Popa's asymptotic freeness theorem as the fundamental tool. 
	
	Having identified regularity as a fundamental property, it is natural to obtain other properties directly from it.  For example, the Cuntz semigroup of a real rank zero $\mathrm{C}^*$-algebra is determined by the behaviour of projections (\cite{Perera97}), and this gives a route to the trace problem for regular factorial tracially complete $\mathrm{C}^*$-algebras set out in \cite{EHSSTW}.  For regular $\mathrm{W}^*$-bundles we can obtain the same result -- that all traces factor through the conditional expectation -- in the same way as one learns that a II$_1$ factor has a unique trace (and not just a unique normal trace): by establishing the Dixmier approximation property in norm.  This shows that the centre-valued expectation on a regular $\mathrm{W}^*$-bundle can be approximated in norm by averages of unitary conjugates; see the discussion in Section \ref{sec: consequences}.  Experts knew that $\mathrm{W}^*$-bundles with property $\Gamma$ satisfied a Dixmier approximation property in the uniform $\|\cdot\|_2$-norm (though to our knowledge this isn't explicitly in the literature). However this weaker form of approximation is not enough to obtain control of all traces. 
	
	\begin{mainthm} \label{thm: consequences of RR0 and classification}
		Suppose that $(\cM,K)$ be a $\mathrm{II}_1$ factor-bundle with classification of projections and real rank zero. Then:
		\begin{enumerate}[(i)]
			\item $\cM$ has the uniform $\mathrm{C}^*$-algebraic Dixmier property
			\item $T(\cM)\cong \mathrm{Prob}(K)$ and all quasi-traces on $\cM$ are traces.
		\end{enumerate}
		(See {Theorems \ref{thm: Dixmier}} and \ref{thm trace-problem}).
	\end{mainthm}
	
	While this paper is in the spirit of accessing regularity from selflessness {\`a} la Robert's first paper \cite{Rob24}, it is also natural to ask for the converse -- whether separable regular factorial $\mathrm{W}^*$-bundles are selfless. This has recently been obtained by Mommaerts and MR (\cite{MR:InPrep}), giving a $\mathrm{W}^*$-bundle version of Robert's second paper \cite{Rob26}. This reinforces how natural and fundamental a concept regularity is.   
	
	Over the last 9 months, Flores, Hayes, Manzoor, and Schafhauser have developed a related concept of $\mathrm{C}^*$-algebraic selflessness with respect to a family of traces (\cite{FHMS2026}).  This requires the asymptotic freeness to hold with respect to operator norm, but in particular it implies that the tracial completion is a selfless $\mathrm{W}^*$-bundle in our sense.  As with Robert's original theory, a $\mathrm{C}^*$-algebra $A$ which is selfless with respect to a family $K$ of traces (which, very much in the spirit of Lemma \ref{Lem3.22} forces the trace space of $A$ to be a Bauer simplex with extreme boundary $K$), must be pure, so this new tool gives a route to obtaining regularity for non-amenable simple $\mathrm{C}^*$-algebras outside the unique trace setting.  While there is no overlap between the main results of this paper and \cite{FHMS2026}, there is commonality through the concept of uniform reduced free products over families of traces (see Remark \ref{Rem3.5}). Indeed, the relationship between the two theories should be thought of as the Bauer simplex version of the connection between Robert's selflessness and Popa's asymptotic freeness in the unique trace setting.
	
	\subsection{Examples of selfless $\mathrm{W}^*$-bundles}\label{S1.5} We now describe a range of examples of selfless $\mathrm{W}^*$-bundles, to which we can apply the preceding Theorems \ref{thm: RR0 and classification}, \ref{thm: trivial K1}, and \ref{thm: consequences of RR0 and classification}. 
	
	\begin{mainthm} \label{thm: examples of selfless bundles}
		The following classes of $\mathrm{II}_1$-bundles are selfless.
		\begin{enumerate}[(i)]
			\item Trivial $\mathrm{II}_1$-factor bundles (see Proposition \ref{prop: trivial implies selfless}).
			\item Locally trivial $\mathrm{II}_1$-factor bundles (see Corollary \ref{cor: locally trivial implies selfless}).\label{thm: examples of selfless bundles.2}
			\item Bundles of the form
			\begin{equation}
				(\cN,K)= \{a\in C_\sigma(K,M) : a(\tau) \in N \text{ for all } \tau \in L\},
			\end{equation}
			where $N \subseteq M$ is an inclusion of $\mathrm{II}_1$ factors and $L \subseteq K$ is closed (see Example \ref{ex: finite step subtrivial}).\label{thm: examples of selfless bundles.3}
			\item $\mathrm{II}_1$-factor bundles with (uniform) property $\Gamma$ (see Definition \ref{def: uniform Gamma} and Proposition \ref{prop: property gamma gives selfless}).
			\item $\mathrm{II}_1$-factor bundles of the form $(\cM,K) * (N,\tau_N)$ where $(N,\tau_N)$ is a diffuse tracial von Neumann algebra.  More generally, if $(\cN,L)$ is selfless, then $(\cM,K) * (\cN,L)$ is selfless (see Proposition \ref{prop: free products preserve selflessness}).\label{thm: examples of selfless bundles.5}
		\end{enumerate}
	\end{mainthm}
	
	The first of these is an immediate consequence of Popa's theorem, by placing an asymptotically free sequence in the underlying $\mathrm{II}_1$ factor $M$ as constant functions over the base space $K$. The case of free products with a selfless bundle is immediate from the definition of selfless $\mathrm{W}^*$-bundles, and is analogous to results concerning $\mathrm{C}^*$-algebraic selflessness. The fourth part, allows us to recapture all the existing results using property $\Gamma$ via selflessness. The idea is a standard use of uniform property $\Gamma$ to build approximately central partitions of unity over the base space $K$ consisting of projections. These can be used to glue together elements witnessing asymptotic freeness in fibres (given by Popa's theorem) to obtain elements witnessing asymptotic freeness in a global fashion.
	
	Cases \ref{thm: examples of selfless bundles.2} and \ref{thm: examples of selfless bundles.3} use a partition of unity argument based on the fact that for standard free semicirculars $s_1$ and $s_2$ and $0\leq t\leq 1$, the operator $t^{1/2}s_1+(1-t)^{1/2}s_2$ is also a standard semicircular operator. This enables us to obtain selflessness for a $\mathrm{W}^*$-bundle over $K$ by from the combination of selflessness of the restriction to a closed subset $L$ and selflessness of restrictions to $K\setminus U$ for open neighbourhoods $U$ of $L$; see Proposition \ref{prop: general restriction} for the details.

	Earlier this year, Mommaerts gave the first examples of $\mathrm{W}^*$-bundles with constant fibres that are not-locally trivial (\cite{Mommaerts}). These are of the form covered by Theorem \ref{thm: examples of selfless bundles}\ref{thm: examples of selfless bundles.3}, so are selfless. Using property (T) groups, we are able to build examples of $\mathrm{W}^*$-bundles with constant fibres, such as examples of $\mathrm{W}^*$-bundles which are not subtrivial (i.e they do not embed into any trivial bundle); see Section \ref{subsec: non subtrivial example}. While we haven't examined whether that particular construction is selfless, Theorem \ref{thm: examples of selfless bundles}\ref{thm: examples of selfless bundles.5} enables us to free product on a von Neumann algebra and obtain a selfless bundle. This operation does not affect the obstruction to subtriviality, so there exist selfless (and hence regular) constant fibre $\mathrm{II}_1$-factor bundles which are not subtrivial.
	
	Recent work of Ben Hayes \cite{Hayes2026generators} gives a route to finding non-regular II$_1$ factor bundles. Motivated by the generator problem for separable II$_1$ factors, Hayes shows that there exists a uniform $\|\cdot\|_2$-norm separable $\mathrm{W}^*$-bundle so that no finite set of elements can generate every fibre. This preceded the solution to the generator problem for von Neumann algebras in \cite{OpenAIgeneratorproblem}, and shows that one can not find a $\|\cdot\|_2$-norm continuous algorithm for converting a countable dense family in a separable II$_1$ factor into a generator (see the discussion after \cite[Corollary 4]{Hayes2026generators}). On the $\mathrm{C}^*$-algebra side, simple separable $\mathrm{C}^*$-algebras with a sufficient amount of regularity are singly generated (\cite{BCC:generators,ELN:Generators}). Jorge Castillejos has informed us that the analogous results also hold in the tracially complete setting.  In particular his forthcoming work will show that Hayes' examples give non-regular $\mathrm{II}_1$-factor bundles (\cite{Cas:InPrep}).
	
	\subsection{Proof Techniques} \label{subsec: proof techniques}
	
	We conclude the introduction by sketching the techniques behind the use of selflessness to obtain our main structural results. The core idea behind all these results is the same: find conditions on the spectral measures which enables familiar von Neumann algebraic operations (such as polar decompositions, or taking spectral projections) to be performed in a $\mathrm{W^*}$-bundle, and then use asymptotic freeness in combination with tools from free probability to access these operations generically. For illustrative purposes, we primarily focus on Theorem \ref{Intro:ThmA} which, in the language of $\mathrm{W}^*$-bundles, states that trivial $\mathrm{W}^*$-bundles have comparison of projections.\footnote{For a trivial $\mathrm{W}^*$-bundles the existence of projections is straightforward. A fixed diffuse abelian subalgebra $A\subset M$ can be identified with $L^\infty([0,1])$ so that the trace on $M$ induces Lebesgue measure. Then given a continuous $f\colon K\to[0,1]$, the projection $p(t)=\chi_{[0,f(t)]}$ gives an element of $C_\sigma(K,A)\subset C_\sigma(K,M)$ with $\tau(p(t))=f(t)$ for all $t\in K$.}
	
	The most naive way to obtain a partial isometry $v$ from projections $p$ and $q$ in a finite factor $M$, is by taking the polar decomposition $qp=v(pqp)^{1/2}$. This has $v^*v\leq p$ and $vv^*\leq q$. However, if $p$ and $q$ are orthogonal, then $v=0$ and this approach gives us nothing.  Fortunately this situation is rare and more typically we can expect $v$ to satisfy \begin{equation}\label{Intro.Sizev}
		\tau(v^*v)=\min(\tau(p),\tau(q)).
	\end{equation} 
	In this case, either $v$ transports $p$ under $q$, or $v^*$ transports $q$ under $p$. Indeed, in the algebra of $n\times n$ matrices, $v$ satisfies \eqref{Intro.Sizev} provided that the ranges of $p$ and $1-q$ intersect only to the extent forced by the rank nullity theorem. The same holds in a $\mathrm{II}_1$ factor when the minimal intersection condition $\tau(p\wedge (1-q))=\max(\tau(p)+\tau(q)-1,0)$ holds, or equivalently when trace of the kernel projection $pqp$ is exactly $1-\min(\tau(p),\tau(q))$.   The idea is that conjugating $q$ by a suitable unitary $u\in M$, will bring $p$ and $1-uqu^*$ into general position, giving us the required partial isometry. Using continuous test functions applied to $puqu^*p$, one can write the collection of such unitaries $u$ as a countable intersection of open sets. 
	
	It goes back to the work of Voiculescu (\cite{Voiculescu1999}) that a conjugating by unitary $u$ free from $p$ and $q$ (and satisfying a mild condition on its spectral distribution) will bring $p$ and $u(1-q)u^*$ in to this general position. As such Popa's asymptotic freeness theorem allows us to find such a unitary $u$ in the ultrapower $M^\omega$ (and arbitrarily close to the identity) and so suitable approximations to $u$ will have the required behaviour on the continuous test functions to lie in the open sets. In this way the Baire category theorem can be used to show that set of unitaries $u$ for which $p$ and $1-uqu^*$ are in general position is generic.
	
	The previous paragraph is unnecessarily complicated as a route to Murray and von Neumann's result in a $\mathrm{II}_1$ factor (even circular, as comparison for projections is certainly a component of the proof of Popa's theorem).  However, this argument has the advantage of working almost just as well in the continuous setting of Theorem \ref{Intro:ThmA} and more generally for selfless $\mathrm{W}^*$-bundles, yielding the comparison of projections aspect of Theorem \ref{thm: RR0 and classification}.   However, a priori one might be concerned that not not all elements $a\in C_\sigma(K,M)$ will have polar decompositions with a partial isometry lying in $C_\sigma(K,M)$. However, this is not a problem as the obstruction to having a polar decomposition is found in the spectral measures: $a$ has a polar decomposition precisely when the mass of the spectral measure of $a(t)^*a(t)$ at $0$ varies continuously in $t$ (see Lemma \ref{lem: polar decomposition}).  Accordingly after we conjugate projections $p,q\in C_\sigma(K,M)$ by a unitary so that $p(t)$ and $1-q(t)$ intersect minimally for all $t\in K$, then the polar decomposition of $qp$ will exist, and give a partial isometry $v\in C_\sigma(K,M)$ with $v^*v\leq p$, $vv^*\leq q$ and $\tau(v^*(t)v(t))=\min(\tau(p(t)),\tau(q(t))$ for all $t\in K$. This works equally well in any selfless $\mathrm{W}^*$-bundle.
	
	The proof that selfless $\mathrm{W}^*$-bundles have stable rank one is also powered by the analysis of polar decompositions in $\mathrm{W}^*$-bundles. Using this it suffices to show that the elements $a\in\cM$ such that $a^*a$ is injective in every fibre are dense.  This is achieved via a similar Baire category argument, where the free probability ingredient (combining ideas from \cite{BYZ2024,HaagerupLarsen2000}) is that perturbation by a (small) free circular element provides this injectivity. 
	
	For real rank zero (and the density of unitaries of finite spectrum), we show that self-adjoint or unitary elements in $\mathrm{W^*}$-bundles have spectral projections when their spectral distributions are (uniformly) continuous in all fibres (see Section \ref{subsec: spectral projections}). This time the free probability ingredient is a  
	result of Bercovici and Voiculescu \cite{BercoviciVoiculescu1998} showing that, for self-adjoints $a$ and $x$ if $x$ is free from $a$ with uniform spectral distribution on $[0,1]$, then $a + \varepsilon x$ has continuous spectral distribution. The unitary result is similar, using a multiplicative rather than additive perturbation.
	
	\subsection{Organization}
	
	The rest of the paper is organized as follows:
	\begin{itemize}
		\item \S \ref{sec: preliminaries} recalls background on operator algebras and $\mathrm{W}^*$-bundles.
		\item \S \ref{sec: selflessness} defines free products and selflessness for $\mathrm{W}^*$-bundles and establishes basic properties.
		\item \S \ref{sec: examples} shows that several classes of $\mathrm{W}^*$-bundles are selfless, proving Theorem \ref{thm: examples of selfless bundles}.
		\item \S \ref{sec: real rank zero} shows that self-adjoint and unitary operators in selfless $\mathrm{W}^*$-bundles can be approximated by those with finite spectrum, proving Theorem \ref{thm: RR0 and classification} (i) and Theorem \ref{thm: trivial K1} (i).
		\item \S \ref{sec: sr1} shows that selfless $\mathrm{W}^*$-bundles have stable rank one, proving Theorem \ref{thm: trivial K1} (ii).
		\item \S \ref{sec: comparison of proj} shows that selfless $\mathrm{W}^*$-bundles have classification of projections in the sense of Definition \ref{def: classification of projections}, proving Theorem \ref{thm: RR0 and classification} (ii).
		\item \S \ref{sec: consequences} shows that regularity (real rank zero and classification of projections) for a $\mathrm{W}^*$-bundle implies Dixmier averaging in operator norm and shows that  and more generally $1$-quasitraces, proving Theorem \ref{thm: consequences of RR0 and classification}.
	\end{itemize}
	
	\subsection*{Acknowledgements} We thank Hannes Thiel for suggesting the application of free probability techniques to $\mathrm{W}^*$-bundles after DJ's paper on contractibility of the unitary group in von Neumann algebras, which was part of the impetus for starting this project. We thank Jennifer Pi for stimulating discussions, particularly during DJ's visit to Oxford in Sepember 2025, and over the following few months.  Finally, we thank Ching Wei Ho for pointing out the references on kernel, Brown measure, and free circular perturbations for Section \ref{subsec: free circular perturbation}.
	
	\subsection*{AI Declaration}
	
	We did not use any AI tools in preparing the first arXiv version of this paper.
	
	\subsection*{Timeline} This paper was instigated in September 2025, during a visit of DJ to the University of Oxford, when an outline of Theorem \ref{Intro:ThmA} was obtained, together with the concept of selflessness for $\mathrm{W}^*$-bundles, and approaches for other results.  Pretty much all of the mathematical content was established the early  Summer 2026, predating the work \cite{EHSSTW}, and the ubiquity of classification of projections and real rank zero obtained in this paper played a part in inspiring the notion of regularity in \cite{EHSSTW}. This paper was finalised during November and December 2026.
	
	\section{Preliminaries} \label{sec: preliminaries}
	
	We assume familiarity with the basic theory of $\mathrm{C}^*$ and von Neumann algebras.  This section will recall necessary background and notation on free products of operator algebras, as well as several aspects of $\mathrm{W}^*$-bundles (the definition, behaviour of functional calculus, homomorphisms and special constructions, and their relationship with tracially complete $\mathrm{C}^*$-algebras).
	
	\subsection{Free Products of $\mathrm{C}^*$ and von Neumann algebras} \label{subsec: operator algebra basics}
	
	For a unital $\mathrm{C}^*$-algebra $A$, we denote by $S(A)$ the space of states, and by $T(A)$ the space of tracial states, which is a convex and weak-$*$ compact subset of the dual of $A$.  If $\tau \in T(A)$, we denote by the corresponding GNS representation by $\pi_\tau$ and the associated von Neumann algebra by $\pi_\tau(A)''$; $\tau$ passes to a well-defined faithful normal tracial state on $\pi_\tau(A)''$.  It is well-known that $T(A)$ is a Choquet simplex and that a point $\tau \in T(A)$ is extreme if and only if $\pi_\tau(A)''$ is a factor (see e.g.\ \cite{BlaRor2026traces}).
	Recall that a \emph{tracial von Neumann algebra} refers to a pair $(M,\tau)$ where $M$ is a von Neumann algebra and $\tau$ is a faithful, normal, tracial state.  For a tracial state $\tau$ on a von Neumann algebra, or more generally, on a $\mathrm{C}^*$-algebra, we write $\norm{x}_{2,\tau} = \tau(x^*x)^{1/2}$. Recall that for a tracial von Neumann algebra, $\norm{\cdot}_{2,\tau}$ metrises the strong operator topology on bounded sets.
	
	Free products will be essential to our study, so we recall the following background (see e.g.\ \cite[Section 1.5, Section 2.5]{VoiculescuDykemaNica1992}).  Given unital $\mathrm{C}^*$-algebras $A$ and $B$, their algebraic free product $A *_\mathrm{alg} B$ (\cite[Definition 1.2.1]{VoiculescuDykemaNica1992}) is a $*$-algebra spanned by words $a_1 b_1\dots \,a_n b_n$, $a_i\in A$, $b_i\in B$, $n\in \N$. The universal unital free product $A *_\mathrm{u} B$ (\cite[Definition 1.4.1]{VoiculescuDykemaNica1992}) is the $\mathrm{C}^*$ algebra obtained by taking the completion of $A *_\mathrm{alg} B$ with respect to the norm
	\begin{equation}
		\|y\| := \sup \{\|\pi(y)\|: \text{$\pi$ is a unital $*$-representation of $A *_\mathrm{alg} B$}\}.
	\end{equation}
	Given states $\varphi \in S(A)$ and $\psi \in S(B)$, there is a unique state $\varphi * \psi$ on $A *_\mathrm{u} B$ which satisfies the property that for $m \in \N$ and $a_1, \dots  ,a_m \in A$ and $b_1, \dots  ,b_m \in B$,
	\begin{equation} \label{eq: free independence}
		\varphi * \psi[a_1 (b_1 - \psi(b_1)1) (a_2 - \varphi(a_2)1) \dots   (b_{m-1} - \psi(b_{m-1}))(a_m - \varphi(a_m)1) b_m] = 0.
	\end{equation}
	The state $\varphi * \psi$ is called the \emph{free product state} of $\varphi$ and $\psi$. When $\varphi \in T(A)$ and $\psi \in T(B)$ are tracial states, the free product state $\varphi * \psi$ is tracial \cite[Proposition 2.5.3]{VoiculescuDykemaNica1992}.
	
	The $\mathrm{C}^*$-algebra $A *_r B = \pi_{\varphi * \psi}(A *_\mathrm{u} B)$ generated by its GNS representation is called the \emph{reduced free product} of $A$ and $B$ with respect to $\varphi$ and $\psi$; the induced state on $\pi_{\varphi * \psi}(A *_\mathrm{u} B)$ is also referred to as $\varphi * \psi$, and we denote the pair $(A *_r B, \varphi * \psi )$ by $(A,\varphi) * (B,\psi)$.  The reduced free product is often also defined by constructing the Hilbert space representation corresponding to $\varphi * \psi$ explicitly; it is easy to show that this gives an equivalent definition.  There are state-preserving $*$-homomorphisms from $A$ and $B$ into the reduced free product $A *_r B$, and the condition \eqref{eq: free independence} is called \emph{free independence} of (the images of) $A$ and $B$. 
	
	For tracial von Neumann algebras $(M,\tau)$ and $(N,\sigma)$, the reduced free product $(M *_r N, \tau * \sigma) = (\pi_{\tau * \sigma}(M *_\mathrm{u}N), \tau * \sigma)$ can be completed to a tracial von Neumann algebra $(\pi_{\tau * \sigma}(M *_\mathrm{u}N), \tau * \sigma)''$, which is known as the \emph{(von Neumann algebraic) free product} of $(M,\tau)$ and $(N,\sigma)$. In this setting, we use $(M,\tau) * (N,\sigma)$ to denote the von Neumann algebraic free product (rather than the $\mathrm{C}^*$-algebraic reduced free product).
	
	The evaluation of the free product trace $\tau * \sigma$ on a \emph{word} $w(a_1,\dots ,a_n,b_1,\dots ,b_m)$, i.e. a monic $*$-monomial (e.g. $w(a_1,a_2,b_1) = (a_1)^2 (b_1^*)(a_2^*)^3(b_1)$), may be broken down into a polynomial expression of the value of $\tau$ on $a_1,\dots ,a_n$ and of $\sigma$ on $b_1,\dots ,b_m$. For instance, if $w(a_1,a_2,b_1,b_2)=a_1b_1a_2b_2$, then
	\begin{equation}
		\begin{array}{rccl}
			(\tau*\sigma) (a_1b_1a_2b_2)& =& & \tau(a_1a_2)\sigma(b_1)\sigma(b_2)\\
			& & +& \tau(a_1)\tau(a_2)\sigma(b_1b_2)\\
			& & -& \tau(a_1)\tau(a_2)\sigma(b_1)\sigma(b_2).
		\end{array}
	\end{equation}
	The following standard lemma asserts that these polynomial expressions exist in full generality, which can be seen by inductive computation of the joint moments as in \cite[proof of Proposition 4.3]{Voiculescu1985} and \cite[proof of Lemma 5.13]{Nica2006lectures}. A more systematic way of computing the moments $(\tau * \sigma)(w(a_1,\dots ,a_n,b_1,\dots ,b_m))$ with respect to the free product trace is given by the theory of \emph{free cumulants} (see e.g. \cite[Sections 2 and 11]{MS2017} for more on this).
	

	\begin{lemma} \label{lem: polynomial dependence of moments}
		Let $w = w(\underline{x},\underline{y})$ be a word in self-adjoint variables $\underline{x} = (x_1,\dots ,x_n)$ and $\underline{y} = (y_1,\dots ,y_m)$. Then there exist polynomials $q_1,\dots ,q_k$ and $r_1,\dots ,r_\ell$ and a polynomial function $p: \C^{k+\ell} \to \C$ such that for any $(A,\varphi)$ and $(B,\psi)$ unital $\mathrm{C}^*$-algebras with states, and any tuples $\underline{a} = (a_1,\dots , a_n)\subseteq A$ and $\underline{x} = (b_1,\dots ,b_m)\subseteq B$,
		\begin{equation}
			\varphi * \psi (w(\underline{a},\underline{x})) = p(\varphi(q_1(\underline{a})),\dots ,\varphi(q_k(\underline{a})), \psi(r_1(\underline{x})),\dots , \psi(r_\ell(\underline{x}))).
		\end{equation}
	\end{lemma}
	

	
	This lemma will be important in defining the free product of $\mathrm{W}^*$-bundles, for showing continuous dependence of a free product trace $\tau * \sigma$ on the given traces $\tau$ and $\sigma$.
	
	\subsection{$\mathrm{W}^*$-bundles}\label{subsec: W^*-bundles}
	
	We recall Ozawa's definition of a $\mathrm{W}^*$-bundle, \cite[Section 5]{Ozawa2013}.
	
	\begin{definition}
		A $\mathrm{W}^*$-bundle is a pair $(\cM,K)$, where $\cM$ is a unital $\mathrm{C}^*$-algebra (called the \emph{section algebra}) and $K$ is a compact Hausdorff space (called the \emph{base space}), along with distinguished choices of:
		\begin{enumerate}[(i)]
			\item a unital embedding $C(K)\hookrightarrow Z(\cM)$,
			\item a faithful conditional expectation $E:\cM \to C(K)$ with $E(ab)=E(ba)$ for all $a,b \in \cM$,
		\end{enumerate}
		such that the operator norm unit ball of $\cM$ is complete with respect to the uniform 2-norm
		\begin{equation}
			\|a\|_{2,K}:= \|E(a^*a)^{1/2}\|_{C(K)}.
		\end{equation}
	\end{definition}
	
	Note that composing the tracial map $E:\cM\to C(K)$ with point evaluation at any $\tau\in K$ induces a corresponding trace, $\delta_\tau(a):=E(a)(\tau)$.
	The fact that $E(a)\in C(K)$ is continuous for every $a\in \cM$ means precisely that the correspondence $\tau \mapsto \delta_\tau$ between points in $K$ and these traces in $T(\cM)$ is a homeomorphism from $K$ onto its image in $T(\cM)$, equipped with the weak$^*$ topology. We henceforth identify $K$ with this subset of the trace space, and write $\tau$ in place of $\delta_\tau$. Under this identification, the uniform 2-norm is more simply expressed as
	\begin{equation}
		\|a\|_{2,K}= \sup_{\tau\in K}\|a\|_{2,\tau}.
	\end{equation}
	
	For each $\tau \in K \subseteq T(\mathcal{M})$, there is a corresponding GNS representation $\pi_\tau$, and $\tau$ descends to a well defined trace on $\pi_\tau(\cM)$, given by $\tau(\pi_\tau(a)):= \tau(a)$. It turns out that $\pi_\tau(\cM)$ is automatically a von Neumann algebra, i.e. $\pi_\tau(\cM)=\pi_\tau(\cM)''$ (see \cite[Theorem 3.2.9]{Evington2018}, \cite[Theorem 3]{Ozawa2013}).  The tracial von Neumann algebra $(\pi_\tau(\cM),\tau)$ is called the \emph{fibre} of $\cM$ at $\tau$, and we may sometimes write $a(\tau) := \pi_\tau(a)$ for the value of an element in a given fibre. In this sense, evaluating the trace $\tau(a)$ for an element $a\in \cM$ of the bundle is the same as taking the trace $\tau(\pi_\tau(a))$ of this element within the corresponding fibre.
	
	\begin{example}[Trivial $\mathrm{W}^*$-bundles] \label{ex: trivial bundles}
		If $(M,\tau_M)$ is a tracial von Neumann algebra and $K$ is a compact Hausdorff set, then one may define
		\begin{equation}
			C_\sigma(K,M):=\{\,f:K\to M \;\;\text{s.t. $f$ is $\|\cdot\|$-bounded, $\|\cdot\|_{2,\tau}$-continuous} \}.
		\end{equation}
		The embedding $C(K) \hookrightarrow C_\sigma(K,M)$ is the obvious one, and the conditional expectation $E$ is given by pointwise application of the trace, that is, $E(f)(\tau) = \tau_M(f(\tau))$.  We call $C_\sigma(K,M)$ the \emph{trivial $\mathrm{W}^*$-bundle over $K$ with fibre $(M,\tau_M)$}, and it may indeed be shown that $(\pi_\tau(C_\sigma(K,M)),\tau) \cong (M,\tau_M)$ for each point $\tau \in K$, with this isomorphism given by $\pi_\tau(f)\mapsto f(\tau)$. If we take the base space to be given by a single point, $K \cong \{\tau\}$ , this reduces to $(M,\tau)$; in particular, every tracial von Neumann algebra is a trivial $\mathrm{W}^*$-bundle over a one point space.
	\end{example}

	\subsection{Functional calculus on $\mathrm{W}^*$-bundles}
	
	As $\mathrm{C}^*$-algebras, $\mathrm{W}^*$-bundles are closed under continuous functional calculus of normal elements. Since many of our arguments will rely on functional calculus, we will need to use continuity estimates for functional calculus with respect to the uniform $2$-norm and more generally uniform noncommutative $L^p$-norms.
	
	For a $\mathrm{W}^*$-bundle $(\cM,K)$ and for $p \in [1,\infty)$, let
	\begin{equation}
		\norm{a}_{p,K} = \sup_{\tau \in K} \tau(|a|^p)^{1/p},
	\end{equation}
	and by convention set $\norm{a}_{\infty,K}$ to be the operator norm $\norm{a}$.  As a consequence of the non-commutative H{\"o}lder's inequality, we have
	\begin{equation}
		\norm{ab}_{p,K} \leq \norm{a}_{p_1,K} \norm{b}_{p_2,K} \text{ when } \frac{1}{p} = \frac{1}{p_1} + \frac{1}{p_2}.
	\end{equation}
	We will mostly use this in the cases of $1$, $2$, and $\infty$.  For later use, we observe the following fact based on the Stone--Weierstrass theorem.  While similar results are well-known, note carefully here that we assert a global uniform continuity without assuming any bounds on the operator norm of the inputs, so of course it is necessary to use $C_0$ functions.  This result is used in Propositions \ref{prop: generic equicontinuous distribution} and \ref{prop: unif triv kernel generic} to show that certain sets are generic with respect to the uniform $2$-norm (again, without assuming any bounds on operator norm).  We also remind the reader that, outside of the commutative setting, the modulus of uniform continuity of $f$ as a function on operators is by no means the same as the modulus of uniform continuity as a scalar-valued function; for instance, it is well known in operator theory that a Lipschitz function on $\R$ need not be operator Lipschitz.
	
	\begin{lemma} \label{lem: uniform continuity of functional calculus}
		Let $(\cM,K)$ be a $\mathrm{W}^*$-bundle, and let $f \in C_0(\C)$.  Let $p \in [1,\infty]$.  Then for every $\varepsilon > 0$, there exists $\delta > 0$ such that for normal $a, b \in \cM$,
		\begin{equation}
			\norm{a - b}_{p,K} < \delta \implies \norm{f(a) - f(b)}_{p,K} < \varepsilon.
		\end{equation}
	\end{lemma}
	
	\begin{proof}
		Let $\mathcal{C}$ be the set of $f$ in $C_0(\R)$ which satisfy the conclusion of the lemma.  By the Stone--Weierstrass theorem, it suffices to show that $\mathcal{C}$ is a closed $*$-subalgebra, contains a non-vanishing function $f$, and separates points.
		\begin{itemize}
			\item $\mathcal{C}$ is a vector subspace immediately from the properties of the norms.
			\item $\mathcal{C}$ is closed under adjoints since $\norm{a}_{p,K} = \norm{a^*}_{p,K}$ for $a \in \cM$.
			\item To show that $\mathcal{C}$ is closed under products, note that for $f, g \in C_0(\C)$ and $a, b \in \cM_{\mathrm{s.a.}}$,
			\begin{equation}\begin{split}
					\norm{(fg)(a) - (fg)(b)}_{p,K} &\leq \norm{(f(a) - f(b))g(a)}_{p,K} + \norm{f(b)(g(a) - g(b))}_{p,K} \\
					&\leq \norm{f(a) - f(b)}_{p,K} \norm{g(a)}_{\infty,K} + \norm{f(b)}_{\infty,K} \norm{g(a) - g(b)}_{p,K} \\
					&\leq \norm{f(a) - f(b)}_{p,K} \norm{g}_{C_0(\C)} + \norm{f}_{C_0(\C)} \norm{g(a) - g(b)}_{p,K},
			\end{split}\end{equation}
			and apply a standard three epsilon argument.
			\item To show that $\mathcal{C}$ is closed under limits in the uniform norm of $C_0(\R)$, note that for $f, g \in C_0(\R)$ and $a, b \in \cM_{\mathrm{s.a.}}$,
			\begin{equation}\begin{split}
					\norm{f(a) - f(b)}_{p,K} &\leq \norm{g(a) - g(b)}_{p,K} + \norm{f(a) - g(a)}_{p,K} + \norm{f(b) - g(b)}_{p,K} \\
					&\leq \norm{g(a) - g(b)}_{p,K} + 2 \norm{f - g}_{C_0(\C)},
			\end{split}\end{equation}
			from which it is easy to see that $\mathcal{C}$ is closed by a three epsilon argument.
			\item To show that $\mathcal{C}$ separates points and contains a non-vanishing function, consider the function
			\begin{equation}
				f(t) = (\re(t) + i)^{-1}(\im(t)^2 + 1)^{-1} = (\re(t) + i)^{-1} \im((\im(t) - i)^{-1}),
			\end{equation}
			which is non-vanishing on $\R$ and bounded in absolute value by $1$.  Note that $f$ vanishes at $\infty$ because $f(t) = f_0(\re(t)) f_1(\im(t))$ where $f_0(t) = (t + i)^{-1}$ and $f_1(t) = \im((t - i)^{-1})$ are in $C_0(\R)$. We also observe that $f_0$ is $1$-Lipschitz on $\cM_{\mathrm{s.a.}}$ with respect to $\norm{\cdot}_{p,K}$ since
			\begin{equation}\begin{split}
					\norm{(a + i)^{-1} - (\re(b) + i)^{-1}}_{p,K} &= \norm{(a + i)^{-1}(b + i)(b + i)^{-1} - (a + i)^{-1}(a + i)(b + i)^{-1} }_{p,K} \\
					&= \norm{(a + i)^{-1}(b - a)(b + i)^{-1}}_{p,K} \\
					&\leq \norm{(a + i)^{-1}}_{\infty,K} \norm{b - a}_{p,K} \norm{(b + i)^{-1}}_{\infty,K} \\
					&\leq \norm{a - b}_{p,K},
			\end{split}\end{equation}
			where we used that $\norm{f_0}_{C_0(\R)} \leq 1$.  Similarly, $f_1$ is $1$-Lipschitz on $\cM_{\mathrm{s.a.}}$ with respect to $\norm{\cdot}_{p,K}$ and also bounded by $1$ in operator norm.  Since $a \mapsto \re(a)$ and $a \mapsto \im(a)$ are $1$-Lipschitz with respect to $\norm{\cdot}_{p,K}$ on $\cM$, we have altogether that $f_0(\re(a)) f_1(\im(a))$ is bounded in operator norm and Lipschitz with respect to $\norm{\cdot}_{p,K}$.  Moreover, it is non-vanishing on $\C$ since $f_0$ and $f_1$ are non-vanishing on $\R$.
			
			Furthermore, we claim that if $f(t) = f(t')$, then $\re(t) = \re(t')$.  Indeed, $f_1(\im t)$ is positive, so the argument of $f(t)$ is the same as that of $f_0(\re t)$.  As $s$ ranges over $\R$, $f_0(s)$ traces out the circle of diameter $1$ centred at $i/2$, and a point on this circle is uniquely determined by its argument.  Hence, $f(t) = f(t')$ implies that $\re(t) = \re(t')$.  In a similar way, if $g(t) = f_0(\im t) f_1(\re(t))$, then $g \in \mathcal{C}$ and $g(t) = g(t')$ implies that $\im t = \im t'$.  Thus, the functions $f$ and $g$ together separate all pairs of points in $\mathbb{C}$.
		\end{itemize}
	\end{proof}
	
	\subsection{Transformations of $\mathrm{W}^*$-bundles} \label{subsec: transformations of bundles}
	
	In Section \ref{sec: selflessness}, we will use several standard constructions of $\mathrm{W}^*$-bundles, and introduce a number of new definitions. Underlying each of these is the notion of morphisms within the category of $\mathrm{W}^*$-bundles.

	\begin{definition}[{\cite[Definition 3.4.1]{Evington2018}, see also \cite[Section 5]{Ozawa2013}}]
		Let $(\cM,K)$ and $(\cN,L)$ be $\mathrm{W}^*$-Bundles. A morphism of $\mathrm{W}^*$-bundles $\psi:(\cM,K)\to (\cN,L)$ is a unital $*$-homomorphism $\psi:\cM \to \cN$ for which $\psi(C(K)) \subseteq C(L)$ and the following following diagram commutes: 
		\begin{equation}
			\begin{tikzcd}
				\cM \arrow[r, "\psi"] \arrow[d, "E_{\cM}"'] & \cN \arrow[d, "E_\cN"] \\
				C(K) \arrow[r, "\psi"']                     & C(L)                   
			\end{tikzcd}
		\end{equation}  
	\end{definition}
	
	Note that this definition generalises the notion of morphisms of tracial von Neumann algebras (unital, trace-preserving $*$-homomorphisms), which corresponds to the case when the $C(K)$ and $C(L)$ are both $\C$, i.e. $K$ and $L$ are both singletons, and the maps $E_{\cM}$ and $E_{\cN}$ are tracial states.
	
	\begin{example}[Embeddings of $\mathrm{W}^*$-bundles] \label{ex: embeddings}
		An embedding $(\mathcal{M},K) \to (\mathcal{N},L)$ of $\mathrm{W}^*$-bundles is a morphism which is injective.  In particular, since the map $C(K) \to C(L)$ is injective, it is given by precomposition with some continuous  $g: L \to K$. The morphism also produces trace-preserving $*$-homomorphisms from the fibre at $g(\sigma)$, $\sigma \in L$ to the fibre at $\sigma$, for each $\sigma \in L$.  An injective morphism of $\mathrm{W}^*$-bundles is automatically isometric with respect to the operator norm and the uniform $2$-norm \cite[Proposition 3.4.4]{Evington2018}.  Moreover, to check that a morphism is injective, it suffices to check that it is injective on $C(K)$.  Indeed, if it is injective on $C(K)$, then it must be an isometric map $C(K) \to C(L)$ with respect to operator norm, and therefore for $a \in \cM$,
		
		\begin{equation}
			\begin{split}
				\norm{\psi(a)}_{2,L}^2 = \norm{E_{\cN}(\psi(a)^* \psi(a))}_{C(L)} &= \norm{E_{\cN} \circ \psi(a^*a)]}_{C(L)} \\
				&= \norm{\psi \circ E_{\cM}(a^*a)}_{C(L)} = \norm{E_{\cM}(a^*a)}_{C(K)} = \norm{a}_{2,K}^2,
			\end{split}
		\end{equation}
		which implies that $\psi$ is injective on $\cM$.
	\end{example}
	
	\begin{example}[Restrictions of $\mathrm{W}^*$-bundles] \label{ex: restrictions}
		Let $(\cM,K)$ be a $\mathrm{W}^*$-bundle, and $L\subseteq K$ be a closed subset of the base space.   Let $I_L = \{a \in \cM: \tau(a^*a) = 0 \text{ for } \tau \in L \}$, which is a closed ideal, and let $\cM|_L = \cM / I_L$.  The inclusion $C(K) \to \cM$ passes to an inclusion $C(L) \to \cM / I_L = \cM|_L$, and there exists a compatible conditional expectation making $\cM|_L$ a $\mathrm{W}^*$-bundle by \cite[Proposition 3.4.14]{Evington2018}.  We call $(\cM|_L,L)$ the \emph{restriction of $\cM$} to $L$.  Remark that the quotient map $\cM \to \cM|_L$ agrees on $C(K)$ with the restriction map $C(K) \to C(L)$, and it defines a morphism of $\mathrm{W}^*$-bundles.
	\end{example}
	
	\begin{example}[Ultrapowers of $\mathrm{W}^*$-bundles] \label{ex: ultrapowers}
		The definition of the \emph{(uniform tracial) ultrapower} for $\mathrm{W}^*$-bundles (originating from \cite{BBSTWW}) directly generalises that of the (tracial) ultrapower for tracial von Neumann algebras, with the uniform 2-norm $\|\cdot\|_{2,K}$ replacing the role of $\|\cdot\|_{2,\tau}$.
		
		Let $(\cM,K)$ be a $\mathrm{W}^*$-bundle, and $\omega$ a free ultrafilter on some index set $I$. The ultrapower of $(\cM,K)$ is a $\mathrm{W}^*$-bundle $(\cM^\omega, \Sigma_\omega K)$, where the section algebra $\cM^\omega$ is given by
		\begin{equation}
			\cM^\omega=\frac{\ell^\infty(I;\cM)}{\{(a^{(i)}):\lim_{i \to\omega}\|a^{(i)}\|_{2,K}=0\}},
		\end{equation}
		and the base space $\Sigma_\omega K \subseteq T(\cM^\omega)$ is the unique space for which $C(K)_\omega \cong C(\Sigma_\omega K)$. The proof that this forms a $\mathrm{W}^*$-bundle may be found in \cite[Proposition 3.9]{BBSTWW}. The space $\Sigma_\omega K$ may be viewed more concretely as the weak$^*$-closure of the \emph{limit traces} on $\cM^\omega$ coming from $K$, those traces of the form
		\begin{equation}
			\tau_\omega\big((a^{(i)})\big) = \lim_{i \to\omega}\tau_i(a^{(i)})
		\end{equation}
		for a net of traces $(\tau_i)\subseteq K$, the set of which we denote by by $T_\omega(K) \subseteq T(\cM^\omega)$. More abstractly, $\Sigma_\omega K$ may also be described as the topological \emph{ultra-coproduct} of $K$, see \cite[Section 4.2.15]{Evington2018}. We may also write $K^\omega$ for $\Sigma_\omega K$.
		
		Note that the uniform 2-norm of an element $(a^{(i)})\in \cM^\omega$, which by definition is given by 
		\begin{equation}
			\|(a^{(i)})\|_{2,\Sigma_\omega K} = \|(a^{(i)})\|_{2,T_\omega(K)} = \sup_{\tau_\omega \in T_\omega(K)}\|(a^{(i)}) \|_{2,\tau_\omega} = \sup_{\tau_\omega \in T_\omega(K)} \lim_{i \to \omega}\|a^{(i)} \|_{2,\tau_{i}},
		\end{equation}
		may equivalently be expressed as the term-wise limit of the uniform 2-norms,
		\begin{equation}
			\lim_{i \to \omega}\| a^{(i)} \|_{2,K} = \lim_{i \to \omega}\sup_{\tau \in K}\|a^{(i)}\|_{2,\tau}.
		\end{equation}
		The equality of above expressions follows from a more general elementary fact, which we will require for similar purposes later on, that for any sequence of functions $f^{(i)}:S\to \R$ on some set $S$, one has
		\begin{equation}\label{eq: ultrapower lim sup exchange}
			\lim_{i\to \omega} \sup_{s\in S} f^{(i)}(s) = \sup_{(s_{i})\subseteq S} \lim_{i\to\omega} f^{(i)}(s_{i}).
		\end{equation}
		
		Every $\mathrm{W}^*$-bundle $(\cM,K)$ has a natural diagonal embedding into its ultrapower,
		\begin{equation}
			\Delta:(\cM,K) \hookrightarrow (\cM^\omega, K^\omega),
		\end{equation}
		by viewing an element of $a\in \cM$ as a constant sequence $(a)\in \cM^\omega$. This map restricts to the embedding $C(K) \to C(\Sigma_\omega K) \cong C(K)^\omega$, and hence defines a morphism of $\mathrm{W}^*$-bundles, which we will use in Section \ref{sec: selflessness} for our definition of selflessness.
	\end{example}
	
	\subsection{$\mathrm{W}^*$-Bundles as tracial completions} \label{subsec: tracial completion and bundle}
	
	In his paper \cite{Ozawa2013}, Ozawa introduced the notion of the \emph{uniform tracial completion} of a $\mathrm{C}^*$-algebra, and subsequently the abstract theory of $\mathrm{W}^*$-bundles, which arise as the tracial completion of any $\mathrm{C}^*$-algebra whose trace simplex is Bauer. Later, in \cite{CCEGSTW} extended this theory to define the abstract theory of \emph{tracially complete $\mathrm{C}^*$-algebras}.
	
	\begin{definition}[{\cite[Definition 3.19]{CCEGSTW}, cf. \cite{Ozawa2013}}] \label{def: tracial completion}
		Given a $\mathrm{C}^*$-algebra $A$ and a compact convex subset of the trace space $X \subseteq T(A)$, the corresponding \emph{uniform $2$-norm} is
		\begin{equation}
			\norm{a}_{2,X} := \sup_{\tau \in X} \norm{a}_{2,\tau}.
		\end{equation}
		The \emph{tracial quotient-completion} of $A$ with respect to $X$ is
		\begin{equation}
			\overline{A}^X:= \frac{\{(a_n)\in\ell^\infty(A): \text{ $(a_n)$ is $\|\cdot\|_{2,X}$-Cauchy}\}}{\{(a_n)\in\ell^\infty(A):\lim\limits_{n\to\infty}\|a_n\|_{2,X}=0\}}.
		\end{equation}
		The traces $\tau\in X$ naturally induce traces on $\overline{A}^X$ via $\tau((a_n)):=\lim_{n\to\infty}\tau(a_n)$.
	\end{definition}
	
	In the case that $X\subseteq T(A)$ is faithful on $A$, the natural map $A \to \overline{A}^X$ is injective, and $(\overline{A}^X,X)$ is simply referred to as the \emph{tracial completion}. This is typically assumed in the definition, though it will be useful for us to allow $X$ to be non-faithful for our definition of free products of $\mathrm{W}^*$-bundles in Section \ref{subsec: free products of bundles}.
	
	\begin{definition}[{\cite[Definition 3.4]{CCEGSTW}}]
		A tracially complete $\mathrm{C}^*$-algebra is a pair $(\cM, X)$ where $\cM$ is a unital $\mathrm{C}^*$-algebra, and $X\subseteq T(\cM)$ is a compact convex set such that:
		\begin{enumerate}[(i)]
			\item $X$ is faithful (i.e. if $\tau(a^*a)=0$ for all $\tau \in X$, then $a=0$),
			\item the operator norm unit ball of $\cM$ is complete with respect to $\|\cdot\|_{2,X}$.
		\end{enumerate}
	\end{definition}
	
	By construction, the pair $(\overline{A}^X,X)$ forms a \emph{tracially complete algebra} for any $\mathrm{C}^*$-algebra $A$ and compact convex subset $X\subseteq T(A)$.
	
	We remark that if $K \subseteq T(A)$ is any subset of the trace space (not necessarily compact or convex), and $X_K$ is defined to be the closed convex hull of $K$, then by the Krein-Milman theorem we have that $\norm{a}_{2,K} = \norm{a}_{2,X}$. Each $\mathrm{W}^*$-bundle $(\cM,K)$ may therefore be viewed as a tracially complete algebra $(\cM,X_K)$. Moreover, the compact compact set $X_K$ induced by the base space of a $\mathrm{W}^*$-bundle will always be a Bauer simplex, with $\partial_eX_K = K$. 
	
	A tracially complete algebra is said to be \emph{factorial} if $\partial_eX\subseteq \partial_e T(\cM)$ (\cite[Definition 3.13]{CCEGSTW}). Recalling that a trace $\tau \in T(A)$ is extremal if and only if $\pi_\tau(A)''$ is a factor, we see that a $\mathrm{W}^*$-bundle $(\cM,K)$ is factorial precisely when each fibre $\pi_\tau(\cM)$ is a factor in the von Neumann algebraic sense. The following theorem of Ozawa asserts that factorial $\mathrm{W}^*$-bundles are precisely those factorial tracially complete algebras with $X$ a Bauer simplex. In particular, whenever $T(A)$ is Bauer simplex, the tracial completion $\overline{A}^{T(A)}$ is a $\mathrm{W}^*$-bundle.

	\begin{theorem}[{Ozawa \cite{Ozawa2013}, reformulated in \cite[Section 3.6]{CCEGSTW}}]
		Let $A$ be a $\mathrm{C}^*$-algebra, and let $X$ be a convex compact set of traces on $A$.  Suppose that $\partial_e X$ is closed, and that every extreme point $\tau$ of $X$ is extreme in $T(A)$ (i.e., $\pi_\tau(A)''$ is a factor).  Then $A$ is isomorphic to a $\mathrm{W}^*$-bundle over $\partial_e X$ whose fibre at $\tau$ is $\pi_\tau(A)''$.
	\end{theorem}
	
	Morally, then, one may retrospectively choose to view  $\mathrm{W}^*$-bundles as those tracially complete algebras $(\cM,X)$ where $X$ is a Bauer simplex, though one must be more specific here in the non factorial case. This perspective of bundles $(\cM,K)$ as tracially complete algebras $(\cM, X_K)$ is useful when looking to employ more general results and frameworks, such as \emph{CPoU} for tracially complete algebras, or when looking to generalise known properties of $\mathrm{W}^*$-bundles. However, we also emphasise that this viewpoint is not always the most appropriate one, since many important aspects of the structure of $\mathrm{W}^*$-bundles, which permit one to work exclusively with the extreme traces $K$, begin to break down outside of the Bauer setting. We will go on to see that selflessness is one such property.
	
	In fact, there is another natural way to obtain $\mathrm{W}^*$-bundles corresponding to arbitrary closed sets $K \subseteq T(A)$, without assuming we have a Bauer simplex.  We simply have to modify the construction to insert $C(K)$ as a subalgebra by hand.  This construction was carried out in the case where $A$ is a universal free product $C([-R,R])^{*m}$ in the first author's thesis \cite[Section 13]{JekelThesis}; see \cite[Section 2, especially Remark 2.5]{HJNS2021}.

	\begin{proposition} \label{prop: W*-bundle completion}
		Let $A$ be a $\mathrm{C}^*$-algebra, let $K$ be a compact Hausdorff space, and let $\Sigma: K \to T(A)$ be continuous.  For $\tau \in K$, let $\delta_\tau \in T(C(K))$ be the point evaluation at $\tau$, and let
		\begin{equation}
			\Lambda: K \to T(C(K) \otimes A), \qquad \Lambda(\tau) = \delta_{\tau} \otimes \Sigma(\tau).
		\end{equation}
		Note that $\Lambda$ is a homeomorphism onto its image since $\Lambda(\tau)|_{C(K)} = \delta_k$.  Let $\mathcal{M}$ be the tracial quotient-completion of $C(K) \otimes A$ with respect to $\Lambda(K)$, and let $\pi: C(K) \otimes A \to \mathcal{M}$ the corresponding map.
		
		Then $(\mathcal{M},K)$ is a $\mathrm{W}^*$-bundle where the embedding of $C(K)$ is given by $\pi|_{C(K)}$, and the conditional expectation $E: \mathcal{M} \to C(K)$ is given by $E \circ \pi(f \otimes a)(\tau) = \Sigma(\tau)(a) f(\tau)$.  Moreover, the fibre of $\mathcal{M}$ at $\tau \in K$ is isomorphic to $\pi_{\Sigma(\tau)}(A)''$.
	\end{proposition}
	
	\begin{proof}
		For $a \in A$, let $\varphi_a \in C(K)$ be given by $\varphi_a(\tau) = \Sigma(\tau)(a)$, which is a continuous function by definition of the weak-$*$ topology on $T(A)$, and our assumption that $\Sigma: K \to T(A)$ is continuous.  Define a map $E_0$ from the algebraic tensor product $C(K) \odot A$ to $C(K)$ by the linear extension of $E_0(f \otimes a) = f \varphi_a$, or $E_0(f \otimes a)(\tau) = \Sigma(\tau)(a) f(\tau) = (\delta_\tau \otimes \Sigma(\tau))(f \otimes a)$.  From the last expression, it is clear that $\delta_\tau \circ E_0 = \delta_\tau \otimes \Sigma(\tau)$ is completely positive and tracial and satisfies $|\delta_\tau \circ E_0(x)| \leq \norm{x}_{2,\Lambda(K)}$.  Since this is true for every $\tau$, we have that $\norm{E_0(x)}_{C(K)} \leq \norm{x}_{2,\Lambda(K)}$ for all $x \in C(K) \cdot A$, and therefore, $E_0$ extends continuously to the $\mathrm{C}^*$-tensor product $C(K) \otimes A$ as well as passing to a well-defined map $E$ on the quotient-completion $\mathcal{M}$; the properties of complete positivity and traciality also pass from $C(K) \odot A$ to $C(K) \otimes A$ and hence to $\mathcal{M}$.  Since $E_0(f \otimes 1) = f$, we have $E \circ \pi(f \otimes 1) = f$.  This implies that $\pi|_{C(K)}$ is injective and $E$ is a tracial conditional expectation.
		
		We also note that $\norm{a}_{2,\Lambda(K)}^2 = \norm{E(a^*a)}$ by construction.  Because the unit ball of $\mathcal{M}$ is already complete with respect to (the quotient norm induced by) $\norm{\cdot}_{2,\Lambda(K)}$, we see that $(\mathcal{M},K)$ is a $\mathrm{W}^*$-bundle over $K$.
		
		For each $\tau \in K$, the corresponding trace on $\mathcal{M}$ is the one given by $\delta_\tau \otimes \Sigma(\tau)$.  The GNS representation of $C(K) \otimes A$ with respect to $\delta_\tau \otimes \Sigma(\tau)$ restricted to $A$ gives the GNS representation of $\Sigma(\tau)$, that is, $\pi_{\delta_\tau \otimes \Sigma(\tau)}|_A = \pi_{\Sigma(\tau)}$.  Moreover, since $\pi_{\delta_\tau \otimes \Sigma(\tau)}(C(K)) \subseteq \C$, we have $\pi_{\delta_\tau \otimes \Sigma(\tau)}(C(K) \otimes A) = \pi_{\Sigma(\tau)}(A)$, whence the fibre $\pi_{\delta_\tau \otimes \Sigma(\tau)}(C(K) \otimes A)'' = \pi_{\Sigma(\tau)}(A)''$.
	\end{proof}
	
	\begin{remark}
		In fact, the construction of Proposition \ref{prop: W*-bundle completion} is universal in the sense that all $\mathrm{W}^*$-bundles can be realised in this way.  Indeed, suppose that $\mathcal{M}$ is a $\mathrm{W}^*$-bundle and $A$ is a $\mathrm{C}^*$-subalgebra such that $\Span(C(K)A)$ is dense in $\cM$ with respect to $\norm{\cdot}_{2,K}$.  Define the map $\Sigma: K \to T(A)$ by $\Sigma(\tau) = \delta_\tau \circ E|_A$.  Since $E(a) \in C(K)$, we see that $\Sigma$ is continuous.  We also note that for $f \in C(K)$ and $a \in A$, we have
		\begin{equation}
			\delta_\tau \circ E(f \cdot a) = f(\tau) \Sigma(\tau)(a) = \Lambda(\tau)(f \otimes a).
		\end{equation}
		Thus, letting $\rho: C(K) \otimes A \to \mathcal{M}$ be the map $f \otimes a \mapsto f \cdot a$, we have $\delta_\tau \circ E \circ \rho  = \Lambda(\tau)$.  We thus obtain
		\begin{equation}
			\norm{x}_{2,\Lambda(K)} = \norm{\rho(x)}_{2,K} \text{ for } x \in C(K) \otimes A.
		\end{equation}
		This leads to an isomorphism $\overline{C(K) \otimes A}^{\Lambda(K)} \cong \cM$ since $\Span(C(K) A)$ is dense in $\mathcal{M}$.
	\end{remark}

	\section{Free products and selflessness} \label{sec: selflessness}
	In this section we introduce a notion of selflessness for $\mathrm{W}^*$-bundles, as well as a definition for the free product of $\mathrm{W}^*$-bundles which we will utilise to do so. At the root of this selflessness definition, and of the majority of subsequent examples, is a fundamental theorem of Popa.
	\subsection{Popa's asymptotic freeness theorem}\label{S3.1}
	Let $\iota: (M,\tau) \hookrightarrow (M,\tau)* (L^\infty[0,1], \leb )$ denote the first factor embedding, and $\Delta : (M,\tau)\hookrightarrow (M^\omega,\tau^\omega)$ the diagonal embedding.
	
	\begin{theorem}[Popa's Asymptotic Freeness Theorem, {\cite{Popa95}}]\label{thm: popas thm}
		Let $(M,\tau)$ be a $\mathrm{II}_1$ factor. There exists a free ultrafilter $\omega$ on some indexing set $I$ and an embedding
		\begin{equation}
			\psi: (M,\tau)*(L^\infty[0,1],\leb)\hookrightarrow (M^\omega,\tau^\omega)
		\end{equation}
		such that $\Delta = \psi \circ \iota$, i.e. such that the following diagram commutes
		
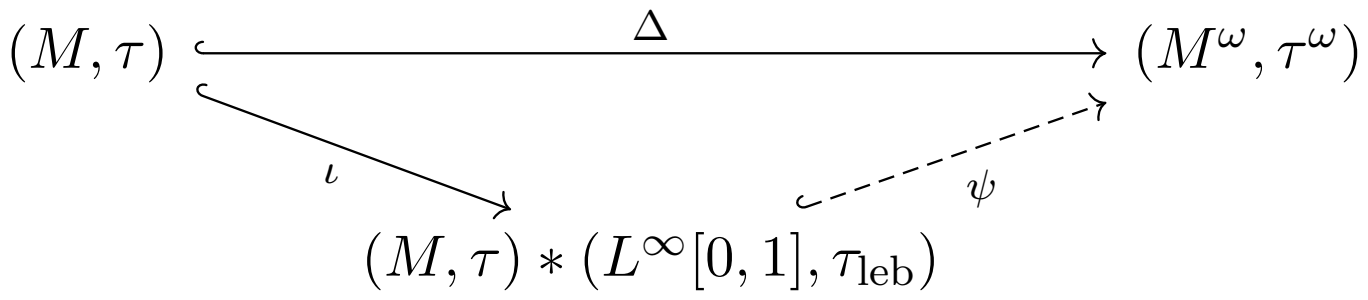
\begin{equation}
			\begin{tikzcd}
				{(M,\tau)} \arrow[rd, "\iota"', hook] \arrow[rr, "\Delta", hook] &   & {(M^\omega,\tau^\omega)} \\
				& {(M,\tau)*(L^\infty[0,1],\leb )} \arrow[ru, "\psi"', dashed, hook] &                                
			\end{tikzcd}.
		\end{equation}
		Conversely, any tracial von Neumann algebra $(M,\tau)$ with this property must be a $\mathrm{II}_1$ factor.
	\end{theorem}
	
	We remark that the hard direction of the theorem is the existence of such an embedding for every $\mathrm{II}_1$ factor.  The converse claim is easy to see.  Indeed, let $a \in M$ and let $x$ be the canonical generator of $L^\infty[0,1]$.  Let $a^\circ = a - \tau(a)$ and $x^\circ = x - \leb(x) = x - 1/2$, and view these both as elements of $M^\omega$.  Then by free independence,
	\begin{equation}\begin{split}
			\norm{[a,x]}_{2,\tau}^2 &= \norm{[a^\circ,x^\circ]}_{2,\tau}^2 \\
			&= \tau((x^\circ)^*(a^\circ)^*a^\circ x^\circ) - \tau( (x^\circ)^*(a^\circ)^* x^\circ a^\circ) - \tau((a^\circ)^* (x^\circ)^* a^\circ x^\circ) + \tau((a^\circ)^* (x^\circ)^* x^\circ a^\circ) \\
			&=  \tau((a^\circ)^*a^\circ x^\circ(x^\circ)^*) - 0 - 0 + \tau(a^\circ(a^\circ)^* (x^\circ)^* x^\circ) \\
			&= 2 \norm{a^\circ}_{2,\tau}^2 \norm{x^\circ}_{2,\tau}^2.
	\end{split}\end{equation}
	Note that $\norm{x^\circ}_{2,\tau}^2 = \frac{1}{12}$.  Now if $a \in Z(M)$, then $a \in Z(M^\omega)$ and so $[a,y] = 0$, which implies that $a^\circ = 0$, so $a \in \C 1$, and hence $M$ has trivial center.  And clearly $M$ cannot be finite-dimensional since then $M^\omega$ would be equal to $M$ and it could not contain a copy of $L^\infty[0,1]$.
	
	\subsection{Free products of $\mathrm{W}^*$-bundles} \label{subsec: free products of bundles}
	
	Free products of $\mathrm{W}^*$-bundles have not yet been defined in the literature.  The notion of free product, in the special case where one of the bundles is a tracial von Neumann algebra, will be essential to our definition of selflessness in Section \ref{sec: selflessness}.
	
	The free product of $(\cM,K)$ and $(\cN,L)$ constructed here will be a $\mathrm{W}^*$-bundle over $K \times L$ such that the fibre at $(\tau,\sigma) \in K\times L$ will be the von Neumann algebraic free product of $\pi_\tau(\cM) * \pi_\sigma(\cN)$.  For example, in the case of trivial $\mathrm{W}^*$-bundles $C_\sigma(K,M)$ and $C_\sigma(L,N)$, our $\mathrm{W}^*$-bundle free product construction yields the trivial $\mathrm{W}^*$-bundle 
	\begin{equation}
		C_\sigma(K \times L, M * N ).
	\end{equation}
	More generally, given sub-bundles $(\cM,K)\subseteq C_\sigma(K, M)$ and  $(\cN,L)\subseteq C_\sigma(L, N)$ with fibres $\{M_\tau\}_{\tau \in K}$ and $\{N_\sigma\}_{\sigma\in L}$ respectively, their free product will be
	\begin{equation}
		\{f\in C_\sigma(K \times L, M * N )  :  f(\tau,\sigma) \in M_\tau * N_\sigma  \text{ for all } (\tau,\sigma)\in K \times L \}.
	\end{equation}
	This is analogous to the behaviour of the fibres of tensor product $\mathrm{W}^*$-bundles defined in \cite[Section 4.2.1]{Evington2018}.  However, we caution that, in contrast to the tensor product case, the free product of $\mathrm{W}^*$-bundles will not be isomorphic to any reduced free product of $\cM$ and $\cN$ as $\mathrm{C}^*$-algebras.  This is related to the fact that, unlike tensor products, reduced free products do not distribute over direct sums.
	
	We define the free product of $\mathrm{W}^*$-bundles $(\cM,K)$ and $(\cN,L)$ by taking the family of traces $\{ \tau * \sigma: \tau \in K, \sigma \in L\}$ on the universal free product $\cM *_\mathrm{u} \cN$ and forming the tracial quotient-completion via Definition \ref{def: tracial completion}.  Note that this is analogous to the construction of the von Neumann algebraic free product $(M,\tau) * (N,\sigma)$ described in Section \ref{subsec: operator algebra basics}; indeed, taking the free product trace $\tau * \sigma$ on the universal free product $M *_\mathrm{u} N$, the quotient given as the GNS representation gives the $\mathrm{C}^*$-algebraic reduced free product, and the completion with respect to the trace yields the von Neumann algebraic free product.  One could build the free product bundle using the construction of Proposition \ref{prop: W*-bundle completion}, but this turns out to be unnecessary because $\cM$ and $\cN$ already have copies of $C(K)$ and $C(L)$ which will eventually yield the copy of $C(K \times L)$ in the free product.  In the next proposition, we verify that this free product construction actually produces a $\mathrm{W}^*$-bundle.
	
	\begin{proposition} \label{prop: free product bundle}
		Let $(\cM,K)$ and $(\cN,L)$ be $\mathrm{W}^*$-bundles.
		\begin{enumerate}[(i)]
			\item The map $G: K \times L \to T(\cM *_\mathrm{u} \cN)$ given by $(\tau,\sigma) \mapsto \tau * \sigma$ is a homeomorphism onto its image.
			\item Let $\mathcal{Q} = \overline{\cM *_\mathrm{u} \cN}^{K \times L}$ be the quotient completion of $\cM *_\mathrm{u} \cN$ with respect to $G(K \times L)$ and $\pi: \cM *_\mathrm{u} \to \cN \to \mathcal{Q}$ the natural map.  The map $C(K) *_\mathrm{u} C(L) \to \mathcal{Q}$ given by $\pi$ descends to an inclusion $\iota: C(K,L) \cong C(K) \otimes C(L) \to \mathcal{Q}$ whose image is contained in $Z(\mathcal{Q})$.
			\item There is a conditional expectation $E: \mathcal{Q} \to C(K \times L)$ given by $E(\pi(f))(\tau,\sigma) = (\tau * \sigma)(f)$. 
			\item For $\tau \in K$ and $\sigma \in L$, the fibre $\pi_{G(\tau,\sigma)}(\mathcal{Q})$ is isomorphic to the von Neumann algebraic free product $\pi_\tau(\cM) * \pi_\sigma(\cN)$.
			\item The natural maps $\cM \to \mathcal{Q}$ and $\mathcal{N} \to \mathcal{Q}$ are embeddings of $\mathrm{W}^*$-bundles.
		\end{enumerate}
	\end{proposition}
	
	\begin{proof}
		\emph{(i):} To show that the map $G$ is continuous with respect to the weak-$*$ topology, it suffices to show that $(\tau,\sigma) \mapsto (\tau * \sigma)(y)$ is continuous for every $f \in \cM *_\mathrm{u} \cN$.  Since the algebraic free product is dense in $\cM *_\mathrm{u} \cN$, it suffices to consider the case where $f$ is a polynomial in self-adjoint elements $\underline{a} = (a_1,\dots ,a_m)$ of $\cM$ and $\underline{b} = (b_1,\dots ,b_n)$ in $\cN$.  By Lemma \ref{lem: polynomial dependence of moments}, there exist polynomials $q_1, \dots  ,g_k$ and $r_1, \dots  ,r_\ell$ and $p: \C^{k+\ell}\to \C$ such that
		\begin{equation}
			\tau * \sigma(f(\underline{a}),\underline{b})) = p(\tau(q_1(\underline{a})),\dots  ,\tau(q_k(\underline{a})),\sigma(r_1(\underline{b}),\dots  ,r_\ell(\underline{b}))),
		\end{equation}
		which is clearly a continuous function of $(\tau,\sigma)$.  Hence, $G$ is continuous.  $G$ is also injective because $\tau * \sigma|_{\cM} = \tau$ and $\tau * \sigma|_{\cN} = \sigma$.  Therefore, since the domain is compact and the target space is Hausdorff, $G$ is a homeomorphism onto its image.
		
		\emph{(ii):} We claim that $\pi(C(K) *_\mathrm{u} C(L)) \subseteq Z(\mathcal{Q})$, or equivalently $\pi(C(K)) \subseteq Z(\mathcal{Q})$ and $\pi(C(L)) \subseteq Z(\mathcal{Q})$.  Let $f\in C(K)\subseteq Z(\cM)$. Then for each $\tau \in K$, one has $\pi_\tau(f)\in \C1_{\pi_\tau (\cM)}\subseteq Z(\pi_\tau(\cM))$, or $\norm{f - \tau(f)1}_{2,\tau} = 0$.  For $\sigma \in L$, viewing $f$ as an element of $\cM *_\mathrm{u} \cN$, we have
		\begin{equation}
			\norm{f - (\tau * \sigma)(f)}_{2,\tau* \sigma} = \norm{f - \tau(f)}_{2,\tau} = 0.
		\end{equation}
		Thus, for any $\sigma \in L$, we have $\pi_{\tau*\sigma}(f) \in \C1$.  In particular, for all $y\in \cM*_\mathrm{u}\cN$ it holds that $\|fy -yf\|_{2,\tau * \sigma}=0$.  Hence, $\norm{fy - yf}_{2,G(K \times L)} = 0$, or $\pi(f) \pi(y) = \pi(y) \pi(f)$ for $f \in \cM *_\mathrm{u} \cN$.  Since $\pi(\cM *_\mathrm{u} \cN)$ is dense in $\mathcal{Q}$ with respect to the uniform $2$-norm, we have $\pi(f) \in Z(\mathcal{Q})$.  Thus, $\pi(C(K)) \subseteq \mathcal{Z}(\mathcal{Q})$ and by the same token $\pi(C(L)) \subseteq \mathcal{Z}(\mathcal{Q})$.
		
		In particular, this implies that $\pi(C(K))$ and $\pi(C(L))$ commute, and so $\pi$ descends to a map $\iota: C(K) \otimes_{\max} C(L) \to \mathcal{Q}$ on the maximal $\mathrm{C}^*$-tensor product.  Recall that the maximal and minimal tensor products of commutative $\mathrm{C}^*$-algebras agree and $C(K \times L) \cong C(K) \otimes C(L)$.  So $\iota$ is well-defined on $C(K \times L)$.
		
		Finally, we show that $\iota$ is injective.  Recall that for each $\tau \in K$ and $\sigma \in L$, the trace $\tau * \sigma$ on $\cM *_\mathrm{u} \cN$ descends to a trace $(\tau * \sigma)'$ on $\mathcal{Q}$.  For $f \in C(K)$ and $g \in C(L)$, we have $\pi_{\tau * \sigma}(f) = \tau(f) 1$ and $\pi_{\tau * \sigma}(g) = \sigma(g)$, and thus $\pi_{\tau * \sigma}(f g) = \tau(f) \sigma(g) 1$, and so
		\begin{equation}
			(\tau * \sigma)' \circ \iota(f \otimes g) = (\tau * \sigma)(f g) = \tau(f) \sigma(g) = (\tau \otimes \sigma)(f \otimes g).
		\end{equation}
		Since simple tensors span a dense subspace of $C(K,L)$, we obtain $(\tau * \sigma') \circ \iota(h) = h(\tau,\sigma)$ for $h \in C(K,L)$.  Thus, $\iota$ is injective.
		
		\emph{(iii):} For $z \in \mathcal{Q}$, let $E(z)(\tau,\sigma) = (\tau * \sigma)'(z)$, so that for $f \in \cM *_\mathrm{u} \cN$, we have $E(\pi(f))(\tau,\sigma) = (\tau * \sigma)(f)$.  To show that the outputs of $E$ are actually in $C(K \times L)$, note that by continuity of the map $G$ in part (i), the map $(\tau,\sigma) \to (\tau * \sigma)(f)$ is continuous for $f \in \cM *_\mathrm{u} \cN$; clearly $\norm{E(\pi(f))}_{C(K \times L)} \leq \norm{f}_{2,G(K \times L)}$, and hence the continuity claim passes to the quotient-completion.
		
		Next, we claim that $E$ is completely positive.  Since the codomain is commutative, it suffices to check that $E$ is positive, or that $E(z^*z)$ is a nonnegative function for each $z \in \mathcal{Q}$, which is true because $E(z^*z)(\tau, \sigma) = (\tau * \sigma')(z^*z) \geq 0$.
		
		Finally, as we showed in part (2), $E(\iota(h))(\tau,\sigma) = (\tau * \sigma') \circ \iota(h) = h(\tau,\sigma)$ for $h \in C(K \times L)$.  Thus, $E \circ \iota = \id$, so that $E$ is a conditional expectation onto the image of $C(K \times L)$, which we identify with $C(K \times L)$.
		
		\emph{(iv):} By construction, the representation $\pi_{G(\tau,\sigma)} = \pi_{\tau * \sigma}$ of $\cM *_\mathrm{u} \cN$ is given by the free product trace $\tau * \sigma$.  Thus, $\pi_{\tau * \sigma}$ restricts to the representations $\pi_\tau$ on $\cM$ and $\pi_\sigma$ on $\cN$.  So $\pi_{G(\tau,\sigma)}(\cM _* \cN)$ is the reduced free product of $\pi_\tau(\cM)$ and $\pi_\sigma(\cN)$.  Since $\mathcal{Q}$ is the quotient-completion with respect to $G(\sigma,\tau)$, the image of $\pi_{(\tau * \sigma)'}(\mathcal{Q})$ is contained in the $2$-norm completion of $\pi_\tau(\cM) *_r \pi_\sigma(\cN)$, which is the von Neumann algebraic free product.  Since the fibre $\pi_{(\tau * \sigma)'}(\mathcal{Q})$ is a von Neumann algebra, it must be equal to the reduced free product.
		
		\emph{(v):} Note that for $a \in \mathcal{M}$, for $\tau \in K$ and $\sigma \in L$, we have $\norm{a}_{2,\tau * \sigma} = \norm{a}_{2,\tau}$.  Thus, the map $\mathcal{M} \to \mathcal{Q}$ is isometric with respect to the respective uniform $2$-norms. In particular, it is injective.  Moreover, $C(K) \subseteq \mathcal{M}$ is mapped into $C(K \times L)$ by construction of $\iota$.  Hence, we have an embedding of $\mathrm{W}^*$-bundles $\mathcal{M} \to \mathcal{Q}$, and by the same token, an embedding $\mathcal{N} \to \mathcal{Q}$.
	\end{proof}
	
	\begin{definition}[Free product of $\mathrm{W}^*$-bundles]
		Given $\mathrm{W}^*$-bundles $(\cM,K)$ and $(\cN,L)$, the \emph{free product} $(\cM,K) * (\cN,L) = (\cM * \cN, K \times L)$ is the $\mathrm{W}^*$-bundle $(\mathcal{Q},G(K \times L))$ given in Proposition \ref{prop: free product bundle} after identification of $K \times L$ with $G(K \times L)$.
	\end{definition}
	Where it is clear from context, we may write $\cM * \cN$ for the section algebra $\mathcal{Q}$ of the free product $(\cM,K) * (\cN,L)$.
	
	\begin{remark} \label{rem: free product extreme traces}
		While most of the constructions of $\mathrm{W}^*$-bundles in the literature (such as tensor products and ultraproducts)  extend easily to the setting of tracially complete $\mathrm{C}^*$-algebras by working with the closed convex hull of $K$, this not so much the case for free products of $\mathrm{W}^*$-bundles.  The reason for this is that for $\mathrm{C}^*$-algebras $A$ and $B$, the map $T(A) \times T(B) \to T(A *_\mathrm{u} B)$, given by $(\tau,\sigma) \to \tau * \sigma$ is not affine, as free products do not distribute over direct sums.  In fact, $\tau * \sigma$ is often an extreme trace, i.e. factorial.  Indeed, a free product of tracial von Neumann algebras $(M,\tau)$ and $(N,\sigma)$ is a factor unless they have minimal projections satisfying certain conditions (see \cite[Theorem 4.1]{Ueda2011freeproduct}).  The lack of natural convex structure for free products is the underlying reason why it is unclear how to generalise our results to the tracially complete setting (see Lemma \ref{Lem3.22} and the preceding remarks for a more detailed account of this).
	\end{remark}
	
	\begin{remark}\label{Rem3.5} In their work on selfless $\mathrm{C}^*$-algebras with respect to a family of traces (\cite{FHMS2026}), Flores, Hayes, Manzoor, and Schafhauser define a reduced free product of two $\mathrm{C}^*$-algebras $A_1$ and $A_2$ with respect to faithful compact families of traces $K_1$ and $K_2$, as the completion of the algebraic free product with respect to the supremum of the operator norms in the GNS representations for $\tau_1 * \tau_2$ for $\tau_1 \in K_1$ and $\tau_2 \in K_2$ (see \cite[Definition 4.1]{FHMS2026}. Letting $\mathcal{M}_j$ be the $\mathrm{W}^*$-bundle associated to $(A_j,K_j)$ via Proposition \ref{prop: W*-bundle completion}, the $\mathrm{W}^*$-bundle free product of $(\mathcal{M}_1,K_1)$ and $(\mathcal{M}_2,K_2)$ will be exactly the $\mathrm{W}^*$-bundle associated to the free product $(A_1,K_1) * (A_2,K_2)$ of \cite{FHMS2026}.  The case of most interest in \cite{FHMS2026} is when $T(A_j)$ is a Bauer simplex with extreme boundary $K_j$. In that case the $\mathrm{W}^*$-bundle $\mathcal{M}_j$ reduces to the tracial completion of $A_j$ with respect to $K_j$ using Ozawa's results, as explained in \S \ref{subsec: tracial completion and bundle}.
	\end{remark}
	
	\begin{proposition}[Functoriality of free products] \label{prop: free product functoriality}
		Let $\varphi: (\cM_1,K_1) \to (\cM_2,K_2)$ and $\psi: (\cN_1,L_1) \to (\cN_2,L_2)$ be $\mathrm{W}^*$-bundle morphisms.  Then there exists a unique $\mathrm{W}^*$-bundle morphism $\varphi * \psi: (\cM_1 * \cN_1, K_1 \times L_1) \to (\cM_2 * \cN_2,K_2 \times L_2)$ whose restriction to $\cM_1$ is $\varphi$ and whose restriction to $\cN_1$ is $\psi$.  Moreover, if we identify $C(K_1 \times L_1)$ with $C(K_1) \otimes C(L_1)$, we have $\varphi * \psi|_{C(K_1) \otimes C(L_1)} = \varphi|_{C(K_1)} \otimes \psi|_{C(L_1)}$.
	\end{proposition}
	
	\begin{proof}
		Let $\cQ_j$ be the $\mathrm{C}^*$-algebra for the free product bundle for $\cM_j$ and $\cN_j$ and let $\pi_j: \cM_j *_\mathrm{u} \cN_j \to \cQ_j$ be the quotient map as in Proposition \ref{prop: free product bundle}.  The functoriality of the universal free product yields a $*$-homomorphism $\varphi *_\mathrm{u} \psi: \cM_1 *_\mathrm{u} \cN_1 \to \cM_2 *_\mathrm{u} \cN_2$.  We claim that $\varphi *_\mathrm{u} \psi$ is contractive with respect to the associated uniform $2$-seminorms.  For each $\tau \in K_2$ and $\sigma \in L_2$, we have that $\tau \circ \varphi \in K_1$ and $\sigma \circ \psi \in L_1$.  Moreover, $\cM_1$ and $\cN_1$ are freely independent with respect to $(\tau * \sigma) \circ (\varphi *_\mathrm{u} \psi)$.  Therefore, $(\tau * \sigma) \circ (\varphi *_\mathrm{u} \psi)$.  It follows that for $y \in \cM_1 *_\mathrm{u} \cN_1$, we have $\norm{y}_{2,(\tau \circ \varphi) * (\sigma \circ \psi)} = \norm{(\varphi *_\mathrm{u} \psi)(y)}_{\tau * \sigma}$.  Since $\tau$ and $\sigma$ were arbitrary, we have $\norm{(\varphi *_\mathrm{u} \psi)(y)}_{2,K_2 \times L_2} \leq \norm{y}_{2,K_1 \times L_1}$.  Thus, $\varphi *_\mathrm{u} \psi$ is contractive with respect to the uniform $2$-norm as desired.  It follows that $\psi(\ker \pi_1) \subseteq \ker \pi_2$, and therefore $\varphi *_\mathrm{u} \psi$ descends to a map $\varphi * \psi: \cQ_1 \to \cQ_2$ on the quotient-completions.  This map sends $C(K_1)$ into $C(K_2)$ and $C(L_1)$ into $C(L_2)$, and thus sends $C(K_1 \times K_2)$ into $C(L_1 \times L_2)$.  We also have for $(\tau,\sigma) \in K_2 \times L_2$
		\begin{equation} \label{eq: free product expectation functoriality}
			E_{\cM_2 * \cN_2}[\varphi * \psi(y)](\tau, \sigma) = (\tau * \sigma) \circ (\varphi * \psi)(y) = (\tau \circ \varphi) * (\sigma \circ \psi)(y) = E_{\cM_1 * \cN_1}[y](\tau \circ \varphi,\sigma \circ \psi).
		\end{equation}
		In particular, for $f \in C(K_1 \times L_1)$, we have
		\begin{equation} \label{eq: free product expectation functoriality 2}
			(\varphi * \psi)[f](\tau,\sigma) = f(\tau \circ \varphi,\sigma \circ \psi),
		\end{equation}
		and combining this with \eqref{eq: free product expectation functoriality} again, we obtain that $E_{\cM_2 * \N_2} \circ (\varphi * \psi) = (\varphi * \psi) \circ E_{\cM_1 * \cN_1}$.  Thus, $\varphi * \psi$ is a $\mathrm{W}^*$-bundle morphism as desired.  The last claim that $\varphi * \psi|_{C(K_1) \otimes C(L_1)} = \varphi|_{C(K_1)} \otimes \psi|_{C(L_1)}$ is immediate from \eqref{eq: free product expectation functoriality 2}.
	\end{proof}
	
	Just like most other notions of free products of operator algebras, the free product operation on $\mathrm{W}^*$-bundles is commutative and associative.
	
	\begin{proposition}[Commutativity and associativity of free products] \label{prop: free product associative}
		Let $(\cM_1,K_1)$, $(\cM_2,K_2)$, and $(\cM_3,K_3)$ be $\mathrm{W}^*$-bundles.  Then we have canonical isomorphisms:
		\begin{equation} \label{eq: free product commutativity}
			(\cM_1,K_1) * (\cM_2,K_2) \cong (\cM_2,K_2) * (\cM_1,K_1)
		\end{equation}
		and
		\begin{equation} \label{eq: free product associativity}
			[(\cM_1,K_1) * (\cM_2,K_2)] * (\cM_3,K_3) \cong (\cM_1,K_1) * [(\cM_2,K_2) * (\cM_3,K_3)].
		\end{equation}
	\end{proposition}
	
	\begin{proof}
		We focus on the slightly harder case \eqref{eq: free product associativity}, omitting the similar argument for \eqref{eq: free product commutativity}.  The construction of the free product as a quotient completion from the universal free product yields maps as follows:
		\begin{equation}
			\begin{tikzcd}
				(\cM_1 * \cM_2) *_u \cM_3 \arrow{d} & \cM_1 *_u \cM_2 *_u \cM_3 \arrow{l} \arrow{r} & \cM_1 *_u (\cM_2 * \cM_3) \arrow{d} \\
				(\cM_1 * \cM_2) * \cM_3 & &   \cM_1 * (\cM_2 * \cM_3).
			\end{tikzcd}
		\end{equation}
		Here the plain $*$ denotes the section algebra for a $\mathrm{W}^*$-bundle free product, while $*_u$ denotes the universal unital free product, and the maps on the top row are given by the functoriality of the universal free product.  We write $\cM_1 *_u \cM_2 *_u \cM_3$ without use of parentheses because of the associativity of the universal free product.
		
		Observe the following fact:  If $\pi: A \to B$ is a surjective unital $*$-homomorphism and $K$ is a set of traces on $B$, then the quotient completion of $B$ with respect to $K$ is naturally isomorphic to the quotient completion of $A$ with respect to the traces $K \circ \pi$ on $A$.  Therefore, the algebra $(\cM_1 * \cM_2) * \cM_3$, obtained as the tracial quotient completion of $(\cM_1 * \cM_2) *_u \cM_3$ with respect to the free product traces from $(K_1 \times K_2) \times K_3$, is also isomorphic to the tracial quotient completion of $\cM_1 *_u \cM_2 *_u \cM_3$ with respect to the free product traces from $K_1 \times K_2 \times K_3$.  Note that the free product operation on states of $\cM_1 *_u \cM_2 *_u \cM_3$ is associative by the usual associativity of free independence or reduced free product \cite[Proposition 2.5.5]{VoiculescuDykemaNica1992}; thus, for $\tau_1 \in K_1$, $\tau_2 \in K_2$, and $\tau_3 \in K_3$, we have $\tau_1 * \tau_2 * \tau_3 = (\tau_1 * \tau_2) * \tau_3 = \tau_1 * (\tau_2 * \tau_3)$ as traces on $\cM_1 *_u \cM_2 *_u \cM_3$.  The analogous isomorphism, of course, holds for $(\cM_1 * \cM_2) * \cM_3$.  Thus, both algebras are isomorphic to the same tracial quotient completion of $\cM_1 *_u \cM_2 *_u \cM_3$.  It is straightforward to verify that this isomorphism respects the inclusion and conditional expectation associated to $C(K_1 \times K_2 \times K_3)$, and that the isomorphism is natural.
	\end{proof}
	
	To show that selflessness is preserved under matrix amplification below, it will be useful to discuss the relationship between free products and matrix amplification for $\mathrm{W}^*$-bundles.
	
	\begin{definition}[{cf. \cite[Section 4.2.1]{Evington2018}}]
		Let $(\cM,K)$ be a $\mathrm{W}^*$-bundle.  Let $\mathbb{M}_n$ be the matrix algebra with its canonical normalised trace $\tr_n$.  Define $\mathbb{M}_n \otimes (\cM,K)$ as the $\mathrm{W}^*$-bundle with the inclusion $\iota_n: C(K) \to \mathbb{M}_n \otimes \cM$ given by $\iota_n = 1_{\mathbb{M}_n} \otimes \iota$ and the conditional expectation $\tr_n \otimes E: \cM \to C(K)$.  It is an exercise to check that $\mathbb{M}_n \otimes \cM$ is a $\mathrm{W}^*$-bundle over $K$, and its fibre at some point $\tau$ is $\mathbb{M}_n$ tensored with the fibre of $\cM$ at $\tau$.
	\end{definition}
	
	The reverse operation is given by compression by a projection.  For simplicity, we focus on the case where $p$ has constant trace.
	
	\begin{definition}
		Let $(\cM,K)$ be a $\mathrm{W}^*$-bundle and let $t \in (0,1)$.  Suppose that $p \in \cM$ is a projection with $E(p) = t$.  Define a $\mathrm{W}^*$-bundle structure on $p \cM p$ as follows.  Let $\iota_p: C(K) \to p \cM p$ be given by $(\iota_p)(\varphi) = p \iota(\varphi)$.  Let $E_p: \cM \to C(K)$ be given by $E_p(a) = t^{-1} E(pap)$.  It is not hard to show that $p\cM p$ is a $\mathrm{W}^*$-bundle over $K$ and its fibre at a point $\tau$ is the $p$-compression of the fibre of $\cM$ at $t$.
	\end{definition}
	
	We have the following relationship between matrix amplifications and free products, which is a direct adaptation of Dykema's free compression trick from \cite[Theorem 1.2]{Dykema1993freedimension}.
	
	\begin{proposition} \label{prop: free product amplification}
		Let $(\cM,K)$ and $(\cN,L)$ be $\mathrm{W}^*$-bundles.  Let $\mathbb{M}_n$ be the matrix algebra with matrix units $(e_{i,j})_{i,j=1}^n$.  Then
		\begin{equation}
			[\mathbb{M}_n \otimes (\cM,K)] * (\cN,L) \cong \mathbb{M}_n \otimes [(\cM,K) * e_{1,1}[(\mathbb{M}_n,\tr_n) * (\cN,L)]e_{1,1}],
		\end{equation}
		where $e_{1,1}[(\mathbb{M}_n,\tr_n) * (\cN,L)]e_{1,1}$ is the compression of the free product $(\mathbb{M}_n,\tr_n) * (\cN,L)$ by the projection $e_{1,1}$ from $(\mathbb{M}_n,\tr_n)$.  The isomorphism respects the natural inclusions of $(\cM,K)$ and $\mathbb{M}_n$ into both sides, and the natural inclusions of $e_{1,1}[(\mathbb{M}_n,\tr_n) * (\cN,L)]e_{1,1}$ as a corner.
	\end{proposition}
	
	\begin{proof}
		We will establish an isomorphism of the universal free products
		\begin{equation}
			[\mathbb{M}_n \otimes \cM] *_u \cN \cong \mathbb{M}_n \otimes [\cM *_u e_{1,1}(\mathbb{M}_n *_u \cN)e_{1,1}],
		\end{equation}
		and then show that the separation-completion takes place with respect to the ``same'' set of traces on both sides.  Consider the free product inclusions
		\begin{equation}\begin{split}
				\alpha_1 \colon & [\mathbb{M}_n \otimes \cM] \to [\mathbb{M}_n \otimes \cM] *_u \cN \\
				\alpha_2 \colon & \cN \to [\mathbb{M}_n \otimes \cM] *_u \cN
		\end{split}\end{equation}
		and
		\begin{equation}\begin{split}
				\beta_1 \colon & \mathbb{M}_n \to \mathbb{M}_n *_u \cN \\
				\beta_2 \colon & \cN \to \mathbb{M}_n *_u \cN
		\end{split}\end{equation}
		and
		\begin{equation}\begin{split}
				\gamma_1 \colon & \cM \to \cM *_u e_{1,1} (\mathbb{M}_n *_u \cN) e_{1,1} \\
				\gamma_2 \colon & e_{1,1} (\mathbb{M}_n *_u \cN) e_{1,1} \to \cM *_u e_{1,1} (\mathbb{M}_n *_u \cN) e_{1,1}.
		\end{split}\end{equation}
		Let
		\begin{equation}
			\delta: e_{1,1}[\mathbb{M}_n *_u \cN]e_{1,1} \to e_{1,1}[(\mathbb{M}_n \otimes \cM) *_u \cN]e_{1,1}
		\end{equation}
		be the natural map induced by the inclusion of $\mathbb{M}_n \to \mathbb{M}_n * \cM$ through the functoriality of the free product, follows by the compression by the projection $e_{1,1}$.  Furthermore, note that there is a canonical isomorphism
		\begin{equation}\begin{split}
				\varepsilon_1: & (\mathbb{M}_n *_u \cN) \to \mathbb{M}_n \otimes [e_{1,1} (\mathbb{M}_n *_u \cN) e_{1,1}] \\
				\varepsilon_2: & ([\mathbb{M}_n \otimes \cM] *_u \cN) \to \mathbb{M}_n \otimes [e_{1,1} ([\mathbb{M}_n \otimes \cM] *_u \cN) e_{1,1}]
		\end{split}\end{equation}
		since the compression by $e_{1,1}$ inverts the matrix amplification up to natural isomorphism.  Now consider the maps
		\begin{equation}
			\varphi = [\id_{\mathbb{M}_n} \otimes \gamma_1] *_u [(\id_{\mathbb{M}_n} \otimes \gamma_2) \circ \varepsilon_1 \circ \beta_2]: [\mathbb{M}_n \otimes \cM] *_u \cN \to \mathbb{M}_n \otimes [\cM * e_{1,1}(\mathbb{M}_n *_u \cN)e_{1,1}]
		\end{equation}
		and
		\begin{equation}
			\psi_0 = [\alpha_1 \circ (e_{1,1} \otimes \id_{\cM})] *_u \delta: \cM *_u e_{1,1}(\mathbb{M}_n *_u \cN)e_{1,1} \to e_{1,1}([\mathbb{M}_n \otimes \cM] *_u \cN) e_{1,1},
		\end{equation}
		where
		\begin{equation}
			e_{1,1} \otimes \id_{\cM}: \cM \to \mathbb{M}_n \otimes \cM, x \mapsto e_{1,1} \otimes x.
		\end{equation}
		and finally
		\begin{equation}
			\psi = \varepsilon_2^{-1} \circ (\id_{\mathbb{M}_n} \otimes \psi_0): \mathbb{M}_n \otimes [\cM *_u e_{1,1}(\mathbb{M}_n *_u \cN)e_{1,1}] \to [\mathbb{M}_n \otimes \cM] *_u \cN.
		\end{equation}
		Then one can show that $\varphi$ and $\psi$ are inverse to each other.  Indeed, it suffices to check that $\psi \circ \varphi$ restricts to the identity on the canonical copies of $\mathbb{M}_n$, $\cM$, and $\cN$, and likewise $\varphi \circ \psi$ restricts to the identity on the canonical copies of $\mathbb{M}_n$, $\cM$, and $e_{1,1}(\mathbb{M}_n *_u \cN) e_{1,1}$, which follows after sufficient diagram chasing.
		
		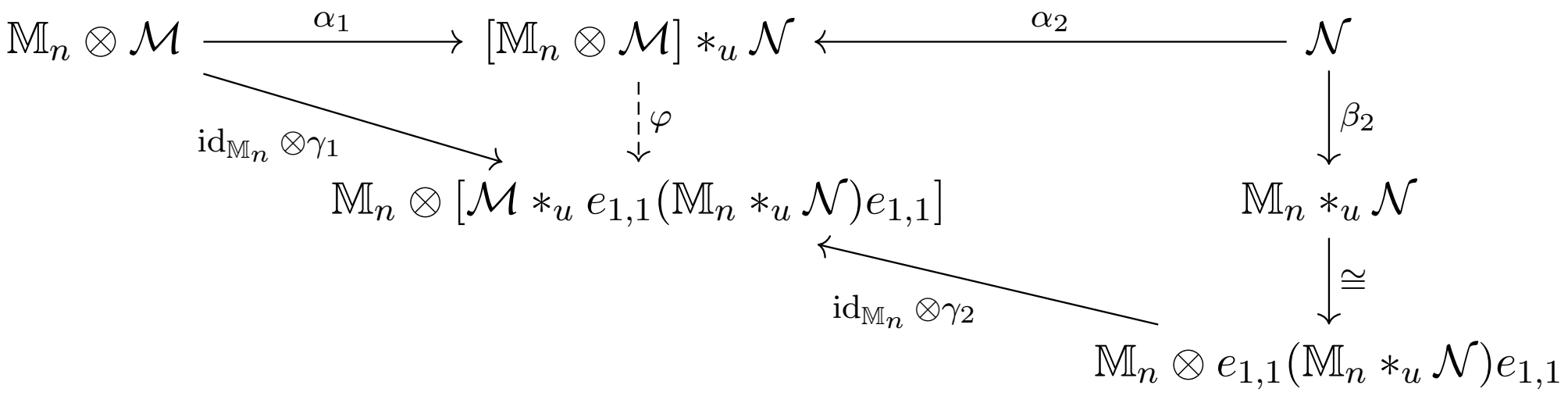
\begin{figure}
			\centering
			
			\begin{tikzcd}
				{\mathbb{M}_n \otimes \cM} \arrow{r}{\alpha_1} \arrow[swap]{dr}{\id_{\mathbb{M}_n} \otimes \gamma_1} & {[\mathbb{M}_n \otimes \cM]} *_u \cN \arrow[dashed]{d}{\varphi} & \cN \arrow[swap]{l}{\alpha_2} \arrow{d}{\beta_2} \\
				& \mathbb{M}_n \otimes [\cM *_u e_{1,1}(\mathbb{M}_n *_u \cN)e_{1,1}]  & \mathbb{M}_n *_u \cN \arrow{d}{\cong} \\
				& & \mathbb{M}_n \otimes e_{1,1}(\mathbb{M}_n *_u \cN) e_{1,1} \arrow{ul}{\id_{\mathbb{M}_n} \otimes \gamma_2}
			\end{tikzcd}
			
			\caption{Construction of the map $\varphi$}
			\label{fig: construction of phi}
		\end{figure}
		
		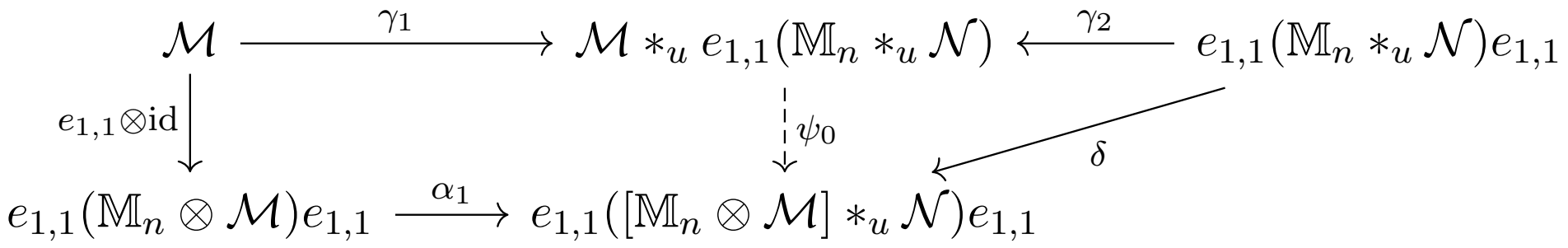
\begin{figure}
			\centering
			
			\begin{tikzcd}
				\cM \arrow{r}{\gamma_1} \arrow[swap]{d}{e_{1,1} \otimes \id} & \cM *_u e_{1,1}(\mathbb{M}_n *_u \cN) \arrow[dashed]{d}{\psi_0} & e_{1,1}(\mathbb{M}_n *_u \cN) e_{1,1} \arrow[swap]{l}{\gamma_2} \arrow{dl}{\delta} \\
				e_{1,1} (\mathbb{M}_n \otimes \cM) e_{1,1} \arrow{r}{\alpha_1} & e_{1,1} ([\mathbb{M}_n \otimes \cM] *_u \cN)e_{1,1} & 
			\end{tikzcd}
			
			\caption{Construction of the map $\psi_0$}
			\label{fig: construction of psi nought}
		\end{figure}
		
		Now let $\tau \in K$ and $\sigma \in L$, and consider the induced traces
		\begin{equation}\begin{split}
				(\tr_n \otimes \tau) * \sigma \colon & [\mathbb{M}_n \otimes \cM] *_u \cN \to \C \\
				\tr_n \otimes [\tau * e_{1,1}(\tr_n * \sigma)e_{1,1}]\colon & \mathbb{M}_n \otimes [\cM *_u e_{1,1}(\mathbb{M}_n *_u \cN)e_{1,1}] \to \C;
		\end{split}\end{equation}
		we will show that these traces agree under the isomorphism $\varphi$.  Applying the work of Dykema \cite[Theorem 1.2]{Dykema1993freedimension} to the GNS von Neumann algebra associated to $(\tr_n \otimes \tau) * \sigma$, we see that $e_{1,1} \otimes \cM$ and $e_{1,1}(\mathbb{M}_n *_u \cN) e_{1,1}$ are freely independent with respect to the compressed trace $e_{1,1}[(\tr_n \otimes \tau) * \sigma]e_{1,1}$ on $e_{1,1}[(\mathbb{M}_n \otimes \cM) *_u \cN] e_{1,1}$.  Hence, this trace agrees with the trace $\tau * e_{1,1}(\tr_n * \sigma)e_{1,1}$ on $\cM *_u e_{1,1}(\mathbb{M}_n *_u \cN)e_{1,1}$ under the map $\psi_0$ in the sense that
		\begin{equation}
			e_{1,1}[(\tr_n \otimes \tau) * \sigma]e_{1,1} \circ \psi_0 = \tau * e_{1,1}(\tr_n * \sigma)e_{1,1}.
		\end{equation}
		The original trace $(\tr_n \otimes \tau) * \sigma$ can be reassembled from the compressed trace $e_{1,1}[(\tr_n \otimes \tau) * \sigma]e_{1,1}$ by summing over the matrix units, namely,
		\begin{equation}
			[(\tr_n \otimes \tau) * \sigma](a) = \frac{1}{n} \sum_{j=1}^n [e_{1,1}[(\tr_n \otimes \tau) * \sigma]e_{1,1}](e_{1,j}ae_{j,1}).
		\end{equation}
		This results in 
		\begin{equation}
			[(\tr_n \otimes \tau) * \sigma] \circ \psi = \tr_n \otimes [\tau * e_{1,1}(\tr_n * \sigma)e_{1,1}],
		\end{equation}
		which shows the asserted correspondence of traces.  Recall that a free product bundle is defined as the tracial quotient completion of the corresponding universal free product with respect to the specified set of traces.  It is also not hard to see that the quotient completion process can be exchanged with the operation of tensoring with $\mathbb{M}_n$.  In the case of $(\cM,K) * e_{1,1}[(\mathbb{M}_n,\tr_n) * (\cN,L)]e_{1,1}]$, there are in fact two free product operations, so one must additionally observe that taking the universal free product and quotient completion in a single stage rather than in two stages yields the same result, which follows from the same reasoning as in the proof of Proposition \ref{prop: free product associative}.  Since we have an isomorphism of the universal free products that preserves the specified family of traces, the tracial separation-completions are isomorphic, so we have the asserted isomorphism of free product bundles.
	\end{proof}

	\subsection{Selflessness for $\mathrm{W}^*$-Bundles}\label{subsec: selfless definitions}
	
	With the definition of the $\mathrm{W}^*$-bundle free product in place, we can now formalise the notion of selflessness for $\mathrm{W}^*$-bundles sketched in the introduction.
	Let $(\cM,K)$ be a $\mathrm{W}^*$-bundle and $\omega$ be a free ultrafilter. We again denote by $\iota: (\cM,K) \hookrightarrow (\cM,K)* (L^\infty[0,1], \leb)$ the first factor inclusion  of $(\cM,K)$ into its free product with $(L^\infty[0,1], \leb)$, and by $\Delta : (\cM,K)\hookrightarrow (\cM^\omega, K^\omega)$ the diagonal embedding into the ultrapower. 
	
	\begin{definition}\label{def: selflessness}
		A $\mathrm{W}^*$-bundle $(\cM,K)$ is \emph{selfless} if there exists a free ultrafilter $\omega$ on some indexing set $I$ and an embedding of $\mathrm{W}^*$-bundles
		\begin{equation}
			\psi: (\cM,K)*(L^\infty[0,1],\leb)\hookrightarrow (\cM^\omega,K^\omega)
		\end{equation}
		such that $\Delta = \psi \circ \iota$, i.e. such that  the following diagram commutes:
		
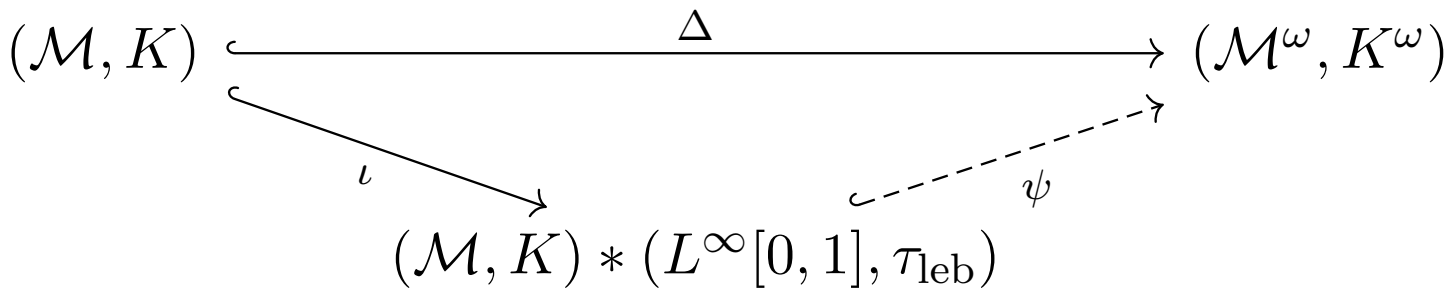
\begin{equation}
			\begin{tikzcd}
				{(\mathcal{M},K)} \arrow[rd, "\iota"', hook] \arrow[rr, "\Delta", hook] &   & {(\mathcal{M}^\omega,K^\omega)} \\
				& {(\mathcal{M},K)*(L^\infty[0,1],\leb )} \arrow[ru, "\psi"', dashed, hook] &                                
			\end{tikzcd}.
		\end{equation}
	\end{definition}

	Just as with selfless $\mathrm{C}^*$-algebras, there are a number of possible reformulations (cf. \cite[Theorem 2.6]{Rob24}). For example, once one has a copy of $L^\infty[0,1]$ in an ultrapower which is free from the diagonal embedding, reindexing gives infinitely many free copies of $L^\infty[0,1]$ and so selflessness can be characterised using $L(\mathbb{F}_\infty)$ or $\mathcal R$ in place of $L^\infty[0,1]$. This property may be described as the first factor embedding of a bundle into its free product with a tracial von Neumann algebra being \emph{existential}, terminology similarly used by Robert in \cite{Rob24} for embeddings of $\mathrm{C}^*$-algebras and which stems originally from model theory.
	
	
	\begin{definition}[Existential embedding of $\mathrm{W}^*$-bundles] \label{def: existential embedding}
		An embedding of $\mathrm{W}^*$-bundles $\varphi: (\cM,K) \hookrightarrow  (\cN,L)$ is called an \emph{existential embedding} if there exists a free ultrafilter $\omega$ on some indexing set $I$ and an embedding $\psi: (\cN,L)\hookrightarrow (\cM^\omega,K^\omega)$ such that the following diagram commutes:
		
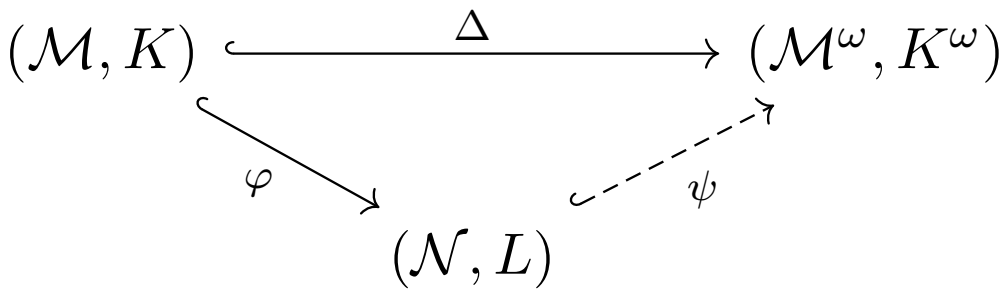
\begin{equation}
			\begin{tikzcd}
				{(\mathcal{M},K)} \arrow[rd, "\varphi"', hook] \arrow[rr, "\Delta", hook] &   & {(\mathcal{M}^\omega,K^\omega)} \\
				& {(\cN,L)} \arrow[ru, "\psi"', dashed, hook] & 
			\end{tikzcd}.
		\end{equation}
	\end{definition}
	
	Using this terminology, a $\mathrm{W}^*$-bundle $(\cM,K)$ is selfless precisely when the first factor embedding $\iota: (\cM,K) \hookrightarrow (\cM,K)* (L^\infty[0,1], \leb)$ is existential.
	
	In Appendix \ref{app: existential embeddings}, we provide an overview of some reformulations and general properties of existential $\mathrm{W}^*$-bundle embeddings, many of which are analogous to properties of $\mathrm{C}^*$-algebraic existential embeddings. In this section, however, we will only require the case where $(\cN,L)$ is given by $(\cM,K)*(N,\tau_N)$, a free product of $(\cM,K)$ with some tracial von Neumann algebra. In particular, here the base spaces $K$ and $L = K \times \{\tau\}$ are isomorphic, which simplifies a number of statements. We extract in the following proposition the facts from the appendix which we will utilise directly, corresponding to Lemmas \ref{lem: composition of existential embeddings}, \ref{lem: existential inductive limit}, \ref{lem: free product of existential}, and \ref{lem: existential characterisation same base space}, respectively. 
	
	\begin{proposition}\label{prop: appendix facts}
		Let $(\cM,K)$ and $(\cM_i,K_i)$, $i \geq 1$, be $\mathrm{W}^*$-bundles, and let $(N,\tau_N)$ and $(N_i,\tau_i)$, $i \geq 1$, be tracial von Neumann algebras.
		\begin{enumerate}[(i)]
			
			\item\label{item: compositions are existential} \emph{(Compositions)} If $\varphi_1: (\cM_1,K_1) \hookrightarrow (\cM_2,K_2)$ and $\varphi_2: (\cM_2,K_2) \hookrightarrow (\cM_3,K_3)$ are existential embeddings of $\mathrm{W}^*$-bundles, then $\varphi_2 \circ \varphi_1$ is also existential. Conversely, if $\varphi_2 \circ \varphi_1$ is existential, then $\varphi_1$ must also have been existential.

			\item\label{item: inductive limits are existential} \emph{(Inductive Limits)} If $((N_i,\tau_i),\psi_i)$ is an inductive system of tracial von Neumann algebras with limit $(N, \tau)$, and each of the first factor embeddings $(\cM,K)\hookrightarrow (\cM, K) * (N_i,\tau_i)$ is existential, then so too is $(\cM,K)\hookrightarrow (\cM, K) * (N,\tau)$.
			
			\item\label{item: free products are existential} \emph{(Free Products)} If $\varphi_1: (\cM_1,K_1) \to (\cN_1,L_1)$ and $\varphi_2: (\cM_2,K_2) \to (\cN_2,L_2)$ are existential embeddings of $\mathrm{W}^*$-bundles, then so too is the induced free product map\footnote{Recall this induced map was defined in Proposition \ref{prop: free product functoriality}.}
			\begin{equation}
				\varphi_1 * \varphi_2: (\cM_1,K_1) * (\cM_2,K_2) \to (\cN_1,L_1) * (\cN_2,L_2).
			\end{equation}

			\item\label{item: free product existential finatary reformulation} \emph{(Finitary Reformulation)} The first factor embedding $(\cM, K) \hookrightarrow (\cM,K)* (N,\tau_N)$ is existential if and only if the following holds: for any tuple $\underline{x} = (x_j)_{j \in J} \subseteq N$, there exists a corresponding net of tuples $\underline{x}^{(i)} = (x_j^{(i)})_{j \in J} \subseteq \cM$ on some directed indexing set $I$ such that $\|x^{(i)}_{j}\| \leq \norm{x_{j}}$, and for all $*$-polynomials $q$ and finite sets $\underline{a} = (a_1,\dots , a_n) \subseteq \cM$, we have
			\begin{equation}
				\lim_{i\in I} \sup_{\tau \in K} |\tau(q(\underline{a},\underline{x}^{(i)})) - \tau * \tau_N (q(\underline{a},\underline{x}))| = 0.
			\end{equation}
			Moreover, it suffices to assume this holds only for some tuple $\underline{x}\subseteq N$ and with $(a_1,\dots ,a_n)$ only belonging to a some larger tuple $\underline{a}\subseteq \cM$, provided that $\underline{a}$ generates a $\|\cdot\|_{2,K}$-dense $*$-subalgebra of $\cM$ and $(\underline{a},\underline{x})$ generates a $\|\cdot\|_{2,K}$-dense $*$-subalgebra of $\cM * N$.
		\end{enumerate}
	\end{proposition}
	
	
	With these in place, we may now justify the aforementioned reformulations for selflessness.\footnote{These reformulations could also be verified by hand using the finitary reformulation, but follow more naturally from the general facts from the appendix/Proposition \ref{prop: appendix facts}.}
	
	
	\begin{proposition} \label{prop: existential embedding reformulations}
		Let $(\cM,K)$ be a $\mathrm{W}^*$-bundle. The following are equivalent:
		
		\begin{enumerate}[(i)]
			\item\label{item: M is selfless} $(\cM,K)$ is selfless,
			
			\item\label{item: M is lebesgue selfless} the first factor embedding $(\cM,K) \hookrightarrow (\cM,K)* (L^\infty[0,1], \leb)$ is existential,
			
			\item\label{item: M is F n selfless} the first factor embedding $(\cM,K) \hookrightarrow (\cM,K)* (L(\mathbb{F}_n), \tau)$ is existential,\footnote{During the preparation of this paper, an isomorphism between the free free group factors $L(\mathbb{F}_n)$, $n\geq 2$, was reported in \cite{OpenAIFGF}. Nevertheless, utilising this fact here would only complicate the proof.}
			
			\item\label{item: M is F infty selfelss} the first factor embedding $(\cM,K) \hookrightarrow (\cM,K)* (L(\mathbb{F}_\infty), \tau)$ is existential,
			
			\item\label{item: M is R selfless} the first factor embedding $(\cM,K) \hookrightarrow (\cM,K)* (\cR, \tau)$ is existential.
		\end{enumerate}
		
	\end{proposition}
	
	
	\begin{proof}
		\emph{\ref{item: M is selfless} $\Leftrightarrow$ \ref{item: M is lebesgue selfless}:} This holds by definition.
		
		\emph{\ref{item: M is lebesgue selfless} $\Rightarrow$ \ref{item: M is F n selfless}:} This follows inductively from parts  \ref{item: compositions are existential} and  \ref{item: free products are existential} of Proposition \ref{prop: appendix facts}, using that $L(\mathbb{F}_{2}) \cong L^\infty[0,1] * L^\infty[0,1]$, and $L(\mathbb{F}_{n+1}) \cong L(\mathbb{F}_{n}) * L^\infty[0,1]$. To be clear, combining these with the fact that any identity map is clearly existential, we see that if both of the first factor embeddings $\iota_1: (\cM, K) \hookrightarrow (\cM,K)* (N_1,\tau_1)$ and $\iota_2: (\cM, K) \hookrightarrow (\cM,K)* (N_2,\tau_2)$ are existential for some tracial von Neumann algebras $(N_1, \tau_1)$ and $(N_1, \tau_1)$, then so too is the first factor embedding
		\begin{equation}
			\iota = \iota_2 \circ (\iota_1 * \id_{N_2}):(\cM, K) \hookrightarrow (\cM,K) * \big[(N_1,\tau_1) * (N_2, \tau_2)\big].
		\end{equation}
		Therefore, if $(\cM,K) \hookrightarrow (\cM,K)* (L^\infty[0,1], \leb)$ is existential, so too is
		\begin{equation}
			(\cM,K) \hookrightarrow (\cM,K)* [(L^\infty[0,1], \leb)* (L^\infty[0,1], \leb) ] \cong (\cM,K)* (L(\mathbb{F}_2), \tau).
		\end{equation} 
		Using this, we then also find similarly that
		\begin{equation}
			(\cM,K) \hookrightarrow (\cM,K)* [(L^\infty[0,1], \leb)* (L(\mathbb{F}_2), \tau) ] \cong (\cM,K)* (L(\mathbb{F}_3), \tau)
		\end{equation}
		is also then existential, and inductively conclude the same for every $L(\mathbb{F}_n)$, $n \geq 2$.
		
		\emph{\ref{item: M is F n selfless} $\Rightarrow$ \ref{item: M is F infty selfelss}:} This is a direct consequence of Proposition \ref{prop: appendix facts} \ref{item: inductive limits are existential}, which passes existentiality of the first factor embedding to inductive limits.
		
		\emph{\ref{item: M is F infty selfelss} $\Rightarrow$ \ref{item: M is lebesgue selfless}:} This follows from the second part of Proposition \ref{prop: appendix facts} \ref{item: compositions are existential}, by expressing the first factor embedding $\iota : (\cM,K) \hookrightarrow(\cM,K) * (L(\mathbb{F}_\infty), \tau)$ as the composition
		\begin{equation}
			(\cM,K) \hookrightarrow(\cM,K) * (L^\infty[0,1], \leb) \hookrightarrow(\cM,K) * (L(\mathbb{F}_\infty), \tau).
		\end{equation}
		
		\emph{\ref{item: M is R selfless} $\Leftrightarrow$ \ref{item: M is F infty selfelss}:} One obtains that \ref{item: M is R selfless} is equivalent to \ref{item: M is F infty selfelss} in precisely the same way as we have showed that \ref{item: M is lebesgue selfless} is equivalent to \ref{item: M is F infty selfelss}, using now that $L(\mathbb{F_\infty})$ may be viewed as an infinite free product of $(\cR, \tau)$, rather than an infinite free product of $L^\infty[0,1]$.
	\end{proof}
	
	\begin{remark}\label{rem: isomporphim of choices for existential embeddings} We emphasise that the tracial von Neumann algebras appearing in Proposition \ref{prop: existential embedding reformulations} may of course be replaced by any $(N,\tau)$ isomorphic to one of them. In particular, we will shortly consider the case that
		\begin{equation}
			(N,\tau) = *_{j \in J} L^\infty([\alpha_j,\beta_j],\mu_j),
		\end{equation}
		where $J$ is some finite or countably infinite indexing set, and each $\mu_j$ is a probability measure on some interval $[\alpha_j,\beta_j]$.
	\end{remark}
	
	\begin{proposition}[Free product bundles] \label{prop: free products preserve selflessness}
		Let $(\cM,K)$ be a selfless $\mathrm{W}^*$-bundle, and $(\cN,L)$ be any $\mathrm{W}^*$-bundle. Then $(\cM,K)*(\cN,L)$ is selfless.
	\end{proposition}
	
	\begin{proof}
		Since $(\cM,K)$ is selfless, the map $(\cM,K) \hookrightarrow (\cM,K) * (L^\infty[0,1],\tau_{\operatorname{Leb}})$ is existential.  The identity map on $(\cN,L)$ is clearly existential.  So by Proposition \ref{prop: appendix facts} \ref{item: free products are existential}, the free product map
		\begin{equation}
			(\cM,K) * (\cN,L) \hookrightarrow [(\cM,K) * (L^\infty[0,1],\tau_{\operatorname{Leb}})] * (\cN,L) \cong [(\cM,K) * (\cN,L)] * (L^\infty[0,1],\tau_{\operatorname{Leb}})
		\end{equation}
		is existential, where the last isomorphism is given by commutativity and associativity of the free product (Proposition \ref{prop: free product associative}).
	\end{proof}
	
	\begin{proposition}[Selflessness preserved by matrix amplification] \label{prop: selfless amplification}
		If $(\cM,K)$ is selfless, then $(\mathbb{M}_n,\tr_n) \otimes (\cM,K)$ is selfless.
	\end{proposition}
	
	\begin{proof}
		By Proposition \ref{prop: free product amplification}, the free product embedding
		\begin{equation}
			\mathbb{M}_n \otimes (\cM,K) \to [\mathbb{M}_n \otimes (\cM,K)] * (L(F_\infty),\tau)
		\end{equation}
		is isomorphic to matrix-amplified free product embedding
		\begin{equation}
			\mathbb{M}_n \otimes (\cM,K) \to \mathbb{M}_n \otimes [(\cM,K) * e_{1,1}[(\mathbb{M}_n,\tr_n) * (L(F_\infty),\tau)]e_{1,1}].
		\end{equation}
		By the work of Dykema \cite{Dykema1993freedimension} and R{\u a}dulescu, any matrix amplification or compression of $L(F_\infty)$ is isomorphic to $L(F_\infty)$, and also $(\mathbb{M}_n,\tr_n) * (L(F_\infty),\tau) \cong L(F_\infty)$.  It follows that
		\begin{equation}
			e_{1,1}[(\mathbb{M}_n,\tr_n) * (L(F_\infty,\tau))]e_{1,1} \cong (L(F_\infty),\tau).
		\end{equation}
		Thus, it suffices to show that the embedding
		\begin{equation}
			\mathbb{M}_n \otimes (\cM,K) \to \mathbb{M}_n \otimes [(\cM,K) * (L(F_\infty),\tau)]
		\end{equation}
		is existential.  This holds because existential embeddings are preserved by matrix amplification, and the original embedding $(\cM,K) \to (\cM,K) * (L(F_\infty),\tau)$ is existential as $(\cM,K)$ is assumed to be selfless.
	\end{proof}
	
	To use selflessness in practise, the formalisms of the $\mathrm{W}^*$-bundle free product and of the $\mathrm{W}^*$-bundle ultrapower from Sections \ref{subsec: free products of bundles} and \ref{subsec: transformations of bundles} are not required. Instead, one can use a quantified formulation amounting to the existence of a positive contraction $x'\in \cM$ which is sufficiently approximately free from finite subsets of $\mathcal M$ (which will necessarily approximately have Lebesgue spectral distribution) as in Corollary \ref{cor: original defn, lebesgue} below. We will often utilise these descriptions of selfless $\mathrm{W}^*$-bundles in the sequel.
	
	We use the following notation within these formulations.
	
	\begin{notation} \label{not: map from universal free product}
		
		
		Let $(\cM,K)$ be a $\mathrm{W}^*$-bundle and let $J$ be a non-empty finite or countable index. For $j \in J$, let $\mu_j$ be an atomless probability measure on an interval $[\alpha_j,\beta_j]$, and let $x_j$ be the canonical generator of $C([\alpha_j,\beta_j])$ given as the identity function on $[\alpha_j,\beta_j]$. Let $(N,\tau_N)$ be a von Neumann algebraic free product
		\begin{equation}
			(N,\tau_N) = *_{j \in J} L^\infty([\alpha_j,\beta_j],\mu_j),
		\end{equation}
		and let $C$ be the universal free product 
		\begin{equation}
			C = *_{j \in J} C[\alpha_j,\beta_j].
		\end{equation}
		Given a tuple $\underline{y}=(y_j)_{j \in J} \subseteq \cM$ of self-adjoint elements with $\operatorname{Spec}(a_j) \subseteq [\alpha_j,\beta_j]$, we denote by
		\begin{equation}    
			\theta_{\underline{y}}: \cM *_\mathrm{u} C \to \cM
		\end{equation}
		the map which is the identity on $\cM$ and satisfies $\theta_{\underline{y}}(x_j) = y_j$.
		
		Intuitively, this notation simply says that $\theta_{\underline{y}}:\cM *_{\mathrm{u}} C \to \cM$ is the map induced by taking the canonical generators $\underline{x}=(x_j)$ of $C$ and mapping them to the corresponding prescribed elements $\underline{y}=(y_j)$ in $\cM$.
	\end{notation}
	
	The proposition below provides a finitary reformulation for the existentiality of the embedding $(\cM,K) \to (\cM,K) * (N,\tau)$, and thus by Proposition \ref{prop: existential embedding reformulations} a reformulation of selflessness, for any $(N,\tau) = *_{j \in J} L^\infty([\alpha_j,\beta_j],\mu_j)$. The equivalence of the first three statements we have seen already, while conditions \ref{item: original defn any vna} and \ref{item: monic monomials defn} respectively  provide the conditions for selflessness which most useful to invoke and to verify in practice. We will most frequently utilise the case where $(N,\tau) = (L^\infty[0,1],\leb )$, with the corresponding $\mathrm{C}^*$-algebra $C=C[0,1]$. This case is isolated as Corollary \ref{cor: original defn, lebesgue} \ref{item: original definition, lebesgue}, and was our original working definition of selflessness. The case where $(N,\tau)$ is a free product of two copies of $L^\infty[-2,2]$ with the semicircular measure will also be of use.

	
	
	\begin{proposition} \label{prop: characterisations of selflessness}
		Let $(\cM,K)$ be a $\mathrm{W}^*$-bundle, $J=\{j_1,j_2, \dots  \}$ be a non-empty finite or countable index, and $[\alpha_j,\beta_j]$, $\mu_j$, $(N,\tau_N)$, and $C$ be given as above, with $\underline{x}=(x_j)_{j \in J}\subseteq N$ the canonical . tuple. The following are equivalent:
		\begin{enumerate}[(i)]
			\item\label{item: selfless} $(\cM,K)$ is selfless,
			
			\item\label{item: existential embedding} the embedding $(\cM,K) \to (\cM,K) * (N,\tau_N)$ is existential, 
			
			
			\item\label{item: original defn any vna, polynomials} there exists a net of tuples 
			\begin{equation*}
				\underline{x}^{(i)} = (x_j^{(i)})_{j \in J} \subseteq \cM
			\end{equation*}
			on some directed indexing set $I$ such that $\operatorname{Spec}(x_{j}^{(i)}) \subseteq [\alpha_j,\beta_j]$, and for all $*$-polynomials $q$ and all finite sets $\underline{a} = (a_1, \dots ,a_n)\subseteq\cM$, we have  
			\begin{equation}
				\lim_{i \in I } \sup_{\tau \in K} |\tau\big( q(\underline{a}, \underline{x}^{(i)})\big) - \tau * \tau_N(q(\underline{a}, \underline{x})| = 0,
			\end{equation}
			
			\item\label{item: original defn any vna} there exists a net of tuples 
			\begin{equation*}
				\underline{x}^{(i)} = (x_j^{(i)})_{j \in J} \subseteq \cM
			\end{equation*}
			on some directed indexing set $I$ such that $\operatorname{Spec}(x^{(i)}_{j}) \subseteq [\alpha_j,\beta_j]$, and for all elements $f \in \cM *_\mathrm{u} C$ we have
			\begin{equation}
				\lim_{i \in I} \sup_{\tau \in K} |\tau\big(\theta_{\underline{x}^{(i)}}(f)\big) - \tau * \tau_N(f)| = 0,
			\end{equation}
			where $\theta_{\underline{x}^{(i)}}$ is as in Notation \ref{not: map from universal free product}.
			
			\item\label{item: monic monomials defn} for every $\varepsilon>0$, finite set $\underline{a} =(a_1,\dots ,a_n)\subseteq\cM$, and $d\in \N$, there exists 
			a single tuple 
			\begin{equation*}
				\underline{x}' = \underline{x}^{(\varepsilon, \underline{a}, d)} = (x_{j}^{(\varepsilon, \underline{a}, d)})_{j\in J} \subseteq \cM
			\end{equation*}
			such that $\operatorname{Spec}(x_{j}^{(\varepsilon, \underline{a}, d)}) \subseteq [\alpha_j,\beta_j]$,
			and for all words $w=w(\underline{a},\underline{x}) = w(a_1,\dots ,a_n, x_{j_1}, \dots  ,x_{j_d})$ of length at most $d$,  we have
			\begin{equation}
				\sup_{\tau \in K} |\tau(w(\underline{a},\underline{x}') - \tau * \tau_N(w(\underline{a},\underline{x})| < \varepsilon.
			\end{equation}
		\end{enumerate}
		Moreover, it suffices to assume that the finite sets $(a_1,\dots ,a_n)$ in \ref{item: original defn any vna, polynomials} and \ref{item: monic monomials defn}  instead belong to some larger tuple $\underline{a}\subseteq \cM$ which generates a $\|\cdot\|_{2,K}$-dense $*$-subalgebra of $\cM$. Conversely, in place of having \ref{item: original defn any vna, polynomials}, \ref{item: original defn any vna}, and \ref{item: monic monomials defn} hold for the specified canonical generating tuple $\underline{x}$, one may instead ask that the conditions hold for every bounded self-adjoint tuple $\underline{{x}}\subseteq N$.
	\end{proposition}
	
	\begin{proof}
		\emph{\ref{item: selfless} $\Leftrightarrow$ \ref{item: existential embedding}:} This equivalence is the contents of Proposition \ref{prop: existential embedding reformulations}, up to isomorphism of the von Neumann algebras appearing in the free product as described in Remark \ref{rem: isomporphim of choices for existential embeddings}.
		
		\emph{\ref{item: existential embedding} $\Leftrightarrow$ \ref{item: original defn any vna, polynomials}:} This is the  finitary reformulation given in Proposition \ref{prop: appendix facts} \ref{item: free product existential finatary reformulation}.
		
		\emph{\ref{item: original defn any vna, polynomials} $\Leftrightarrow$ \ref{item: original defn any vna}:} 
		Condition \ref{item: original defn any vna} certainly implies condition \ref{item: original defn any vna, polynomials}, noting $\theta_{\underline{x}^{(i)}}(q(\underline{a}, \underline{x})) = q(\underline{a}, \underline{x}^{(i)})$ by construction of the ``$\theta_{\underline{x}^{(i)}}$'' notation. For the converse implication, one
		employs density
		of such polynomial expressions within $\cM *_\mathrm{u} C$, using that $\underline{x}$ is a generating tuple for $C$.
		
		
		
		
		\emph{\ref{item: original defn any vna} $\Rightarrow$  \ref{item: monic monomials defn}:} This implication is immediate. 
		
		\emph{\ref{item: monic monomials defn} $\Rightarrow$ \ref{item: original defn any vna}:} 
		This follows by taking $I$ to be the directed system comprising of all triples $i=(\varepsilon, \underline{a}, d)$ where $\varepsilon >0$, $\underline{a}\subseteq \cM$ is a finite set, and $d \in \N$,\footnote{The partial order here is given by having $(\varepsilon, \underline{a}, d) \leq (\tilde{\varepsilon}, \tilde{\underline{a}}, \tilde{d})$ if and only if $\varepsilon \geq \tilde{\varepsilon}$, $\underline{a} \subseteq \tilde{\underline{a}}$, and $d \leq \tilde{d}$.} noting this changes the role played by the triple from being quantified over to now being the indexing set itself. We then simply define for each $i = (\varepsilon,\underline{a},d) \in I$ the tuples to be
		\begin{equation}
			(x_{j}^{(i)})_{j\in J}=(x_{j}^{\big((\varepsilon,\underline{a},d)\big)})_{j\in J}:= (x_{j}^{(\varepsilon,\underline{a},d)})_{j \in J}.
		\end{equation}
		By density
		of the span of such $q = q(a_1,\dots ,a_n,x_{j_1},\dots ,x_{j_d})$ within $\cM *_\mathrm{u} C$, and by construction of our indexing set, any co-finite ultrafilter on $I$ has the desired property.
	\end{proof}
	
	\begin{corollary}\label{cor: original defn, lebesgue}
		Let $(\cM,K)$ be a $\mathrm{W}^*$-bundle, and let $x$ denote the canonical generator of $(L^\infty[0,1], \leb)$. Then $(\cM, K)$ is selfless if and only if one/both of the following conditions holds:
		
		\begin{enumerate}[(i)]
			\item\label{item: original definition, lebesgue} there a net of positive contractions 
			\begin{equation*}
				x^{(i)} \in \cM
			\end{equation*}
			on some directed indexing set $I$ such that for all $f \in \cM *_\mathrm{u} C[0,1]$,
			\begin{equation}\label{eq: original defn, lebesgue}
				\lim_{i \in I} \sup_{\tau \in K} |\tau(\theta_{x_i}(f)) - \tau * \leb(f)| = 0.
			\end{equation}
			
			\item\label{item: monic monomials defn, lebesgue} for every $\varepsilon>0$, finite set $\underline{a} =(a_1,\dots ,a_n)\subseteq\cM$, and $d\in \N$, there exists 
			a single positive contraction
			\begin{equation*}
				x' = x^{(\varepsilon, \underline{a}, d)}  \subseteq \cM
			\end{equation*}
			such that for all words $w=w(\underline{a},x) = w(a_1,\dots ,a_n,x)$ of length at most $d$, we have
			\begin{equation}
				\sup_{\tau \in K} |\tau(w(\underline{a}, x') - \tau * \tau_N(w(\underline{a},x)| < \varepsilon.
			\end{equation}
		\end{enumerate}
	\end{corollary}

	\begin{remark}
		It is clear at this point that any selfless $\mathrm{W}^*$-bundle must be a $\mathrm{II}_1$-factor bundle, since the condition from the equation (\ref{eq: original defn, lebesgue}) certainly passes to each fixed $\tau \in K$, giving that the fibre is a selfless von Neumann algebra, and thus a $\mathrm{II}_1$ factor by the easy direction of Popa's theorem.
	\end{remark}
	
	\begin{proposition}[Trivial bundles] \label{prop: trivial implies selfless}
		Let $(\cM,K)$ be a trivial $\mathrm{II}_1$-factor bundle. Then $(\cM,K)$ is selfless.
	\end{proposition}
	
	
	\begin{proof} We verify condition \ref{item: monic monomials defn, lebesgue} of Corollary \ref{cor: original defn, lebesgue}. Fix $\varepsilon >0$, $\underline{a} = (a_1, \dots  , a_N) \subseteq \cM$, and $d \in \N$. We wish to show that there exists $x' \in \cM$ a positive contraction such that for all words $w = w(\underline{a}, x)$ of length $d$, 
		\begin{equation}
			\sup_{\tau \in K} | \tau[w(\underline{a},x')] - \tau * \leb [w(\underline{a},x')]| < \varepsilon.
		\end{equation}
		Such an element $x' \in \cM$ will be found by finding an appropriate element $x'\in M$ of the $\mathrm{II}_1$-factorial fibre, and viewing it as a constant function within the trivial bundle.
		
		Firstly, note that the joint uniform continuity of the words $w$ on a  bounded set implies that at each point $\tau \in K$, there exists an open neighbourhood $\tau \in U_\tau\subseteq K$ such that for all such $w$, every $\sigma \in U_\tau$ has 
		\begin{equation}
			|\sigma(w(\underline{a},z)) - \tau(w(\underline{a},z))| < \frac{\varepsilon}{3}
		\end{equation}
		for every $z \in M$ with $\|z\|\leq 1$, as well as having
		\begin{equation}
			|\sigma * \leb (w(\underline{a},x)) - \tau * \leb (w(\underline{a},x))| < \frac{\varepsilon}{3}.
		\end{equation}
		To be clear, this neighbourhood $U_{\tau}$ may be obtained from the joint uniform continuity of the words 
		\begin{equation}
			w(\, \underline{\cdot}\, , \cdot) : (M_{\|\cdot\| \leq \max_n \|a_n\|})^{\times n} \times M_{\|\cdot \|\leq 1} \to M
		\end{equation}
		on this $\|\cdot\|$-bounded set with respect to the topologies induced on each space by $\|\cdot\|_{2,\tau_M}$, by first taking $\delta>0$ such that 
		\begin{equation}
			\max_{n} \| b_n - \tilde{b}_n\|_{2,\tau_M}<\delta,  \; \|z - \tilde{z}\|_{2,\tau_M}<\delta \implies
			\|w(\underline{b}, z) - w(\underline{\tilde{b}} ,\tilde{z})  \|_{2,\tau_M} < \frac{\varepsilon}{3},
		\end{equation}
		and then taking $\tau \in U_{\tau} \subseteq K$ such that $\|\underline{a}(\sigma) - \underline{a}(\tau) \|_{2,\tau_M} < \delta$ for all $\sigma \in U_{\tau}$, as permitted by the definition of a trivial bundle. This then means that for all $\sigma \in U_\tau$ and $z \in M_{\|\cdot \| \leq 1}$, we have that
		\begin{equation}
			\|w(\underline{a}(\tau), z) - w(\underline{a}(\sigma) ,z)  \|_{2,\tau_M} < \frac{\varepsilon}{3},
		\end{equation}
		and thus, using the general fact that $|\tau(a)|\leq \|a\|_{2,\tau}$, also have
		\begin{equation}
			|\tau[w(\underline{a}, z)] - \sigma[w(\underline{a}, z)]| = |\tau_{M}[w(\underline{a}(\tau), z) - w(\underline{a}(\sigma) ,z)]| < \frac{\varepsilon}{3}.
		\end{equation}
		Performing an analogous argument for $\tau * \leb$, instead using uniform continuity of 
		\begin{equation}
			w(\, \underline{\cdot}\, , x) : (M_{\| \cdot \| \leq \max_n \|a_n\|})^{\times n}\subseteq (M * L^\infty[0,1])^{\times n} \to M * L^\infty[0,1],
		\end{equation}
		and taking an intersection of these neighbourhoods within $K \cong K \times \{\leb \} $ if necessary, one may also assume that each $\sigma \in U_\tau$ satisfies
		\begin{equation}
			|\sigma * \leb [w(\underline{a},x)] - \tau * \leb [w(\underline{a},x)]| < \frac{\varepsilon}{3},
		\end{equation}
		as claimed. 
		
		With this in place, it now suffices to invoke selflessness of $M$ (i.e. Popa's Theorem) at only finitely many fibres, which may therefore be performed simultaneously. Indeed, by compactness, we may take a finite subcover $U_{\tau_1},\dots ,U_{\tau_k}$ of $K$. Now, by Popa's theorem there is a net $x^{(i)}$ of positive contractions in the $\mathrm{II}_1$ factor $M$ such that for all $f \in M * L^\infty[0,1]$,
		\begin{equation}
			\lim_{i \in I} | \tau_M( \theta_{x^{(i)}}(f) ) - \tau_M * \leb (f)) | = 0.
		\end{equation}
		In particular, utilising this within the fibre at $\tau_j$ for each $j=1,\dots , k$, with $f$ taken to be $w(\underline{a}(\tau_j), x^{(i)})$ for each $w$ in consideration, one may find a tail $I_{\tau_j} \in I$ such that for all $i \in I_{\tau_j}$ 
		\begin{equation}
			| \tau_j[w(\underline{a}, x^{(i)})] - \tau_j * \leb [w(\underline{a}, x)] | \; = \;  | \tau_M[\theta_{x^{(i)}}(w(\underline{a}(\tau_j), x))] - \tau_M * \leb [w(\underline{a}(\tau_j), x)] | \; < \; \frac{\varepsilon}{3}.
		\end{equation}
		
		To conclude, take $i \in \bigcap_{j=1}^k I_{\tau_j}$, and set $x' := x^{(i)}$. Then by the triangle inequality we have for all $\tau \in K$ that
		\begin{equation}
			| \tau[w(\underline{a}, x')] - \tau * \leb [w(\underline{a}, x)] | < \varepsilon
		\end{equation}
		and hence arrive at the inequality
		\begin{equation}
			\sup_{\tau\in K}| \tau[w(\underline{a}, x')] - \tau * \leb [w(\underline{a}, x)] | < \varepsilon,
		\end{equation}
		as required.
	\end{proof}
	
	Before turning to more complicated examples of selfless bundles, we conclude the subsection with an observation on the possibility of extending our notion of selflessness beyond the setting of bundles.
	Indeed, it is natural to ask whether our of selflessness for $\mathrm{W}^*$-bundles might be viewed relative to a broader notion of selflessness for tracially complete $\mathrm{C}^*$-algebras. For instance, in the condition for selflessness found in Corollary \ref{cor: original defn, lebesgue}  \ref{item: original definition, lebesgue}, one could replace the supremum taken over base space $K$ of our bundle with a supremum taken over $\partial_e X$ for the designated traces $X$ of any tracially complete algebra\footnote{It is certainly necessary that this is taken only over the extreme traces, since it is impossible for this condition to hold at any non-extreme trace, since the corresponding fibres are not factors, and so by the easy direction of Popa's theorem cannot be selfless.} as in the equation (\ref{eq: tracially complete selfless condition}) below, obtaining a plausible generalisation.
	However, the easy direction in Popa's theorem -- the only selfless tracial von Neumann algebras are $\mathrm{II}_1$ factors -- also shows that a tracially complete $\mathrm{C}^*$-algebra satisfying such a conditions is already a $\mathrm{II}_1$-factorial $\mathrm{W}^*$-bundle, as seen by by noting that the asymptotic freeness condition passes to limits of extreme traces. The following lemma details this discussion.

	\begin{lemma}\label{Lem3.22}
		Let $(\cM,X)$ be a tracially complete algebra. Suppose there exists a net of positive contractions $(x^{(i)})\subseteq \cM$ on some directed indexing set $I$ such that for all $f \in \cM *_\mathrm{u} C[0,1]$,
		\begin{equation}\label{eq: tracially complete selfless condition}  
			\lim_{i \in I} \sup_{\tau \in \partial_e X} |\tau(\theta_{x^{(i)}}(f)) - \tau * \leb(f)| = 0.
		\end{equation}
		Then $X$ is a Bauer simplex and $(\cM,X)$ is factorial (i.e. $\partial_e X \subseteq \partial_e T(\cM)$). In particular, $(\cM,X)$ arises as a $\mathrm{W}^*$-bundle $(\cM, \partial_eX)$.
	\end{lemma}
	
	\begin{proof}
		For each $f \in \cM *_\mathrm{u} C([0,1])$ and $\varepsilon > 0$, choose a tail $I_{f,\varepsilon} \in I$ such that for all $i \in I_{f,\varepsilon}$,
		\begin{equation}
			\sup_{\tau \in \partial_e X} |\tau(\theta_{x^{(i)}}(f)) - \tau * \leb(f)| \leq \varepsilon,
		\end{equation}
		as permitted by Proposition \ref{prop: characterisations of selflessness}(iv). Now let
		\begin{equation}
			K = \bigcap_{f \in A *_\mathrm{u} C[0,1]} \bigcap_{\varepsilon > 0} \bigcap_{i \in I_{f,\varepsilon}} \{\tau \in T(\cM): |\tau(\theta_{x^{(i)}}(f)) - \tau * \leb(f)| \leq \varepsilon \}.
		\end{equation}
		By assumption, $\partial_e X \subseteq K$.  Moreover, $K$ is closed because it is an intersection of closed sets.
		
		Next, observe that $K \subseteq \partial_e T(\cM)$, since having $\tau \in K$ then implies that the fibre $\pi_\tau(\cM)''$ is selfless, and so by the easy direction of Popa's theorem must be factorial, which holds if and only if $\tau \in \partial_e T(\cM)$. Indeed, fix $\tau \in K$. For any finite set $\underline{a} \subseteq \pi_\tau(\cM)$ and $d \in \N$ there exists $x' \in \pi_\tau(\cM)$
		\begin{equation}
			| \tau(w(\underline{a},x')) - \tau * \leb (w(\underline{a},x))| < \varepsilon
		\end{equation}
		for all words $w(\underline{a}, x)$ of length at most $d$. This may be seen by taking $f \in \cM *_u C[0,1]$ to be each of the finitely many words $w(\underline{a},\underline{x})$, and taking $x':=\pi_\tau(x^{(i)})$ for $i \in \bigcap I_{f,\varepsilon}$. Proposition \ref{prop: characterisations of selflessness} (v), in particular the final sentence which permits working over dense subalgebras, then gives that $\pi_\tau(\cM)''$ is selfless, as required.

		Overall, we have
		\begin{equation}
			\partial_e X \subseteq X \cap K \subseteq X \cap \partial_e T(\cM) \subseteq \partial_e X.
		\end{equation}
		Hence, all the sets above are equal, so in particular $\partial_e X = X \cap K$ is closed, thus $X$ is Bauer.  Moreover, $\partial_e X \subseteq \partial_e T(\cM)$, i.e. the tracially complete algebra $(\cM, X)$ is factorial, as asserted.
		
		That $(\cM,X)$ arises from a $\mathrm{W}^*$-bundle $(\cM,\partial_eX)$ then follows from \cite[Theorem 3.37]{CCEGSTW} (see also \cite[Theorem 3]{Ozawa2013}), which asserts that this holds for any factorial tracially complete algebra over a Bauer simplex.
	\end{proof}
	
	\section{Examples of selfless $\mathrm{W}^*$-bundles} \label{sec: examples}
	
	\subsection{Local-to-global Examples}
	
	The examples of selfless $\mathrm{W}^*$-bundles given thus far were immediate from Popa's theorem and basic properties of free products.  In this subsection, we move on to less obvious examples, which are proved using local-to-global or gluing arguments.  In particular, we will show that any $\mathrm{II}_1$ factor bundle with uniform property $\Gamma$ is selfless using an analogue of \emph{CPoU} specific to the setting of $\mathrm{W}^*$-bundles, and that any locally trivial $\mathrm{II}_1$-factor bundle is selfless using a more hands-on gluing technique.
	
	\begin{definition} \label{def: uniform Gamma}
		A $\mathrm{W}^*$-bundle $(\cM, K)$ is said to have \emph{(uniform) property $\Gamma$} if for any $\|\cdot\|_{2,K}$-separable subset $S\subseteq \cM^\omega$, there exists, for all $k \geq 1$, a collection of orthogonal projections $p_1, \dots , p_k \in \cM^\omega \cap S$ summing to $1_{\cM^\omega}$ and such that\footnote{In fact, this definition for property $\Gamma$ is that for a general tracially complete algebra. In the setting of $\mathrm{W}^*$-bundles specifically, this can be somewhat simplified thanks to a property known as tracial factorisation, which reduces the definition of property $\Gamma$ to require only a projection with $\tau_\omega(p)=\frac{1}{2}$, see e.g. \cite[Section 4.3]{Evington2018}.} 
		\begin{equation}
			\tau_\omega (ap_j) = \frac{1}{k} \tau_\omega(a) \foralltext \tau_\omega \in T_\omega (K), \; j=1,\dots ,k, \; a \in S.
		\end{equation}
	\end{definition}
	
	Uniform property $\Gamma$ is fundamental for applications of $\mathrm{W}^*$-bundles and more general tracially complete theory to the classification programme, being a consequence of $\mathcal{Z}$-stability (\cite[Proposition 2.3]{CETWW21}) and granting the existence of \emph{complemented partitions of unity}, or \emph{CPoU} (\cite[Theorem 1.4, Definition 6.1]{CCEGSTW}, see also \cite[Definition 3.1]{CETWW21}), the crucial tool which permits local-to-global gluing arguments for tracially complete algebras. For $\mathrm{W}^*$-bundles, uniform property $\Gamma$ in fact implies a stronger gluing property, which enables the approximation of any partition of unity across the base space $K$ as the trace of central orthogonal projections. Crucially, this allows us to perform a gluing argument over only the extreme fibres, where the selflessness condition holds.
	
	More concretely, a $\mathrm{W}^*$ bundle $(\cM, K)$ with uniform property $\Gamma$ satisfies the following (see \cite[Theorem 4.3.8, Corollary 4.3.9]{Evington2018}): for any partition of unity $g_1 \dotdotdot g_k\in C(K)$ over the base space $K$, and any $\|\cdot\|_{2,K}$-separable subset $S\subseteq \cM^\omega$, there exist orthogonal projections $p_1 \dotdotdot p_k\in \cM^\omega\cap S'$ such that
	\begin{equation}
		\tau_\omega(p_ja)=g_j(\tau_\omega)\tau_\omega(a) \foralltext \tau_\omega \in T_\omega (K), \; j=1,\dots ,k, \; a \in S,
	\end{equation}
	where $g_i(\tau_\omega)$ is given by $\lim_{i\to \omega} g(\tau_{i})$, or equivalently via the identifications $g_i\in C(K) \subseteq C(K)_\omega \cong C(\Sigma_\omega K)$ with $T_\omega (K) \subseteq \Sigma_\omega K$.
	
	This ability within a $\mathrm{W}^*$-bundle to witness partitions of unity via orthogonal projections in the ultrapower, granted to us by uniform property $\Gamma$, implies the CPoU property for tracially complete algebras (cf. \cite[Proposition 6.7]{CCEGSTW}), which is also a consequence of uniform property $\Gamma$. While this property for partitions of unity in $\mathrm{W}^*$-bundles is closely related to the more general CPoU framework, it should be emphasised that these are not equivalent, i.e. a $\mathrm{W}^*$-bundle may have CPoU as a tracially complete algebra, but fail to witness a given partition of unity on the boundary. In fact, this property is equivalent to uniform property $\Gamma$ for bundles, as seen by taking $g_1 = g_2 = \frac{1}{2}\in C(K)$, and appealing to the formulation of uniform property $\Gamma$ found in \cite[Proposition 4.3.7]{Evington2018}, while the CPoU for bundles is a strictly weaker property than this.
	
	\begin{proposition}\label{prop: property gamma gives selfless}
		Let $(\cM,K)$ be a $\mathrm{II}_1$-factor bundle with uniform property $\Gamma$. Then $(\cM,K)$ is selfless.
	\end{proposition}
	
	\begin{proof}
		We will verify the condition Corollary \ref{cor: original defn, lebesgue} \ref{item: monic monomials defn, lebesgue}. Let $x$ denote the canonical generator of $C[0,1]$, and take $\varepsilon>0$, $\underline{a} =(a_1,\dots ,a_n)\subseteq \cM$, and $d\in \N$. We require the existence of a positive contraction $x' = x^{(\varepsilon, \underline{a},d)}\in \cM$ such that for all words $w=w(\underline{a},x)$ of length at most $d$,..
		\begin{equation}
			\sup_{\tau \in K} | \tau [w(\underline{a},x')]- (\tau * \leb) [w(\underline{a},x)] | < \varepsilon.
		\end{equation}
		We build such an element $x'$ via a CPoU-like argument, gluing together the selflessness condition across the base space $K$, i.e. gluing across only the extreme fibres of the corresponding tracially complete algebra $(\cM, X_K)$.
		
		Fix $\tau\in K$, and consider the fibre $\pi_\tau(\cM)=\pi_\tau(\cM)''$, which by assumption is a $\mathrm{II}_1$ factor. By Popa's asymptotic freeness theorem, $\pi_\tau(\cM)$ is selfless, and so by Corollary \ref{cor: original defn, lebesgue} \ref{item: monic monomials defn, lebesgue}, there exists a positive contraction $\tilde{x}'_\tau\in \pi_\tau(\cM)$ such that.
		\begin{equation}
			|\tau(w\big(\pi_\tau(a_1),\dots ,\pi_\tau(a_n), \tilde{x}'_\tau\big)) - \tau * \leb (w\big(\pi_\tau(a_1),\dots ,\pi_\tau(a_n), x\big))|<\varepsilon
		\end{equation}
		for all words $w=w(\underline{a},x)$ in consideration. Take $x'_\tau\in \cM$ to be a positive contractive lift of $\tilde{x}'_\tau \in \pi_\tau(\cM)$, which then similarly satisfies 
		\begin{equation}
			|\tau(w(\underline{a}, x'_\tau)) - \tau * \leb (w(\underline{a} , x))| =  |\tau(w(a_1,\dots ,a_n, x'_\tau)) - \tau * \leb (w(a_1,\dots ,a_n, x))| <\varepsilon, 
		\end{equation}
		using that the trace $\tau (\pi_\tau(a))$ taken in the fibre $\pi_\tau(\cM)$ agrees with the trace $\tau(a)$ in the original algebra, along with the free cumulant expression for $\tau * \leb$.
		
		By definition of the weak$^*$ topology on $K$ (and on $K\times \{\leb\} \cong K$), there is an open neighbourhood $\tau \in U_\tau\subseteq K$ such that for all $\sigma \in U_\tau$,
		\begin{equation}
			|\sigma(w\big(\underline{a}, x'_\tau\big)) - \sigma * \leb (w\big(\underline{a}, x\big))|<\varepsilon.
		\end{equation}
		By compactness, we may take a finite subcover $U_{\tau_1}\dotdotdot U_{\tau_k}$. Let $g_1 \dotdotdot g_k \in C(K)$ to be a partition of unity subordinate to this cover. Let $S \subseteq \cM^\omega$ be the subalgebra generated by $\{a_1, \dots  , a_n, x'_{\tau_1},\dots , x'_{\tau_k}\}$. From the uniform property $\Gamma$ hypothesis, and the consequence discussed above, there exists with orthogonal projections $p_1 \dotdotdot p_k\in \cM^\omega \cap S'$ such that
		\begin{equation} 
			\tau_\omega(p_ja)=g_j(\tau_\omega)\tau_\omega(a) \foralltext \tau_\omega \in T_\omega (K), \; j=1,\dots ,k, \;  a \in S.
		\end{equation}
		From this, we define a net of positive contractions in the ultrapower
		\begin{equation}
			x'^{(\omega)} = (x'^{(i)})_{i\in I}:= \sum_{j=1}^k p_j x'_{\tau_j} = \sum_{j=1}^k p_j x'_{\tau_j}p_j = (\sum_{j=1}^k p_j^{(i)} x'_{\tau_j} p_j^{(i)})_{i \in I} \in \cM^\omega,
		\end{equation}
		and by assuming that $p_j^{(i)} \in \cM$ is represented by a sequence of projections, we have without loss of generality that $x'^{(i)}\in \cM$ is represented by a sequence of positive contractions. Using that $p_j \in \cM^\omega$ are orthogonal projections lying in the relative commutant of $S$, we observe that 
		\begin{equation}
			w(\underline{a},x'^{(\omega)})= w(\underline{a},\sum_{j=1}^k p_j x'_{\tau_j}) =  \sum_{j=1}^k p_j w(\underline{a},x'_{\tau_j}) \in \cM^\omega,
		\end{equation}
		and thus compute that, for all limit traces $\tau_\omega = (\tau_{i})_{i\in I} \in T_\omega (K) \subseteq \Sigma_\omega K$,
		
		\begin{equation}\begin{split}
				\lim_{i \to \omega} \bigl|\tau_{i}[w(\underline{a},x'^{(i)})] -& \tau_{i} * \leb [w(\underline{a},x)] \bigr| \\
				&= \left|\tau_\omega[w(\underline{a},x'^{(\omega)})] - \lim_{i \to \omega} \tau_{i} * \leb [w(\underline{a},x)] \right|\\
				&= \left|\tau_\omega[\sum_{j=1}^k p_j w(\underline{a},x'_{\tau_j})] - \lim_{i \to \omega} \tau_{i} * \leb [w(\underline{a},x)] \right|\\
				&= \left|\sum_{j=1}^k\tau_\omega[p_j w(\underline{a},x'_{\tau_j})] - \lim_{i \to \omega} \tau_{i} * \leb [w(\underline{a},x)] \right|\\
				&= \left|\sum_{j=1}^kg_j(\tau_\omega)\tau_\omega[w(\underline{a},x'_{\tau_j})] - \lim_{i \to \omega} \tau_{i} * \leb [w(\underline{a},x)] \right|\\
				&= \lim_{i \to \omega} \left|\sum_{j=1}^kg_j(\tau_{i})\tau_{i}[w(\underline{a},x'_{\tau_j})] - \tau_{i} * \leb [w(\underline{a},x)]\right| \\
				&= \lim_{i \to \omega} \left|\sum_{j=1}^k g_j(\tau_{i})\tau_{i}[w(\underline{a},x'_{\tau_j})] - \sum_{j=1}^kg_j(\tau_{i})\big(\tau_{i} * \leb [w(\underline{a},x)]\big) \right|\\
				&\leq \lim_{i \to \omega}\sum_{j=1}^kg_j(\tau_{i}) \left|\tau_{i}[w(\underline{a},x'_{\tau_j})] - \tau_{i} * \leb [w(\underline{a},x)] \right|\\
				&\leq \lim_{i \to \omega} \sum_{j=1}^kg_j(\tau_{i}) \varepsilon\\
				&= \varepsilon.
		\end{split}\end{equation}
		Therefore, taking a supremum over all such limit traces $\tau_\omega$ and exchanging with the limit as in the equation (\ref{eq: ultrapower lim sup exchange}), we find that
		\begin{equation}
			\lim_{i \to \omega} \sup_{\tau
				\in K} |\tau[w(\underline{a},x'^{(i)})] - \tau * \leb [w(\underline{a},x)]| = \sup_{\tau_\omega\in T_\omega (K)}\lim_{i \to \omega}|\tau_{i}[w(\underline{a},x'^{(i)})] - \tau_{i} * \leb [w(\underline{a},x)]| \leq \varepsilon.
		\end{equation}
		Taking $i \in I$ to be sufficiently large, we see that $x' := x'^{(i)}$ satisfies 
		\begin{equation}
			\sup_{\tau\in K}|\tau_{i}[w(\underline{a},x'] - \tau * \leb [w(\underline{a},x)]| \leq \varepsilon,
		\end{equation}
		and hence $(\cM,K)$ is selfless.
	\end{proof}

	While Proposition \ref{prop: property gamma gives selfless} is useful for recording that these arguemnts using property $\Gamma$ and approximately commuting partitions of unity give access to selflessness, the real power of selflessness lies in its ability to operate beyond this setting. For instance, Proposition \ref{prop: property gamma gives selfless} does not apply to any $\mathrm{W}^*$-bundle whose fibres are $L(\mathbb{F}_\infty)$.  Therefore, our next goal is to prove some local-to-global principle that does not require any asymptotic commutation.  We will show that all locally trivial $\mathrm{W}^*$-bundles are selfless.
	
	First, we recall that a property is said to hold \emph{locally} for a $\mathrm{W}^*$-bundle $(\cM,K)$, if for every point $\tau \in K$, there is an open neighbourhood $O$ such that $\cM|_{\overline{O}}$ has this property (recall that $\cM|_{\overline{O}}$ is the restriction of $\cM$ to $\overline{O}$ defined in Example \ref{ex: restrictions}).  Here we restrict to $\overline{O}$ because we want $\mathrm{W}^*$-bundles to be defined over compact sets. 
	A bundle is therefore said to be \emph{locally trivial} if each point has a neighbourhood to which the restriction is isomorphic to a trivial bundle. From compactness, it is immediate that if a property holds locally, then there exist finitely many closed sets $K_1,\dots , K_m$ which cover $K$ such that $\cM|_{K_j}$ has this property.
	
	Locally trivial $\mathrm{W}^*$-bundles were studied by Evington and Pennig in \cite{EvingtonPennig2016}.  In particular, they showed that there are locally trivial $\mathrm{W}^*$-bundles which are not globally trivial.  For instance, a bundle can be constructed over the circle $S^1$ which is locally trivial with fibres isomorphic to some $\mathrm{II}_1$ factor $M$, but such that going around the circle results in a twist by an outer automorphism of the given $\mathrm{II}_1$ factor $M$.
	
	Our next goal is to show that locally trivial $\mathrm{II}_1$-factor bundles are selfless.  More generally, we will show that selflessness is a local property in the following sense:  If $K$ is covered by finitely many closed sets $K_1, \dots  ,K_m$, then $\cM$ is selfless if and only if $\cM|_{K_j}$ is selfless for each $j$ (Corollary \ref{cor: selflessness patching}).  Here $\cM|_{K_j}$ is the restriction given by Example \ref{ex: restrictions}.  We begin with more general results about restrictions and selflessness.
	
	\begin{lemma} \label{lem: restriction is selfless}
		Let $(\cM,K)$ be a $\mathrm{W}^*$-bundle, and let $L$ be a closed subset of $K$. If $(\cM,K)$ is selfless, then $(\cM|_L,L)$ is selfless.
	\end{lemma}
	
	\begin{proof}
		By Corollary \ref{cor: original defn, lebesgue}, there exists ultrafilter $\omega$ on an indexing set $I$ with a net of positive contractions $x^{(i)} \in M$ such that for all $f \in \cM *_\mathrm{u} C[0,1]$,
		\begin{equation}
			\lim_{i \to \omega} \sup_{\tau \in K} |\tau(\theta_{x_i}(f)) - \tau * \leb(f)| = 0.
		\end{equation}
		This equation remains true with the supremum over $K$ replaced by the supremum over $L$, which means that $\cM|_L$ is selfless by another application of Corollary \ref{cor: original defn, lebesgue}.
	\end{proof}
	
	The next proposition is the technical heart of our local-to-global principle, and will be used in Corollary \ref{cor: selflessness patching} and for studying certain subtrivial bundles given by restrictions on the fibres.    The aim is to show that if $L$ is a closed subset of the base space of $\cM$ such that the restriction $\cM|_L$ is selfless, and the restrictions $\cM|_{K\setminus U}$ are selfless for all neighbourhoods $U$ of $L$, then $\cM$ is selfless. This is achieved by first finding a standard semicircular $s_1$ in $\cM$ which is approximately free from a finite subset $\mathcal F$ of $\cM$ uniformly over $L$ and hence some neighbourhood $U_0$ of $L$. We then find a standard semicircular $s_2$ approximately free from $\mathcal F$ \emph{and} $s_1$ on the complement of a smaller neighbourhood $U_1$ (with $\overline{U_1}\subset U_0$. Taking a gluing function $g:K\to[0,1]$ which is $1$ on $\overline{U_1}$, and $0$ on $K\setminus U_0$, the element $g^{1/2}s_1+(1-g)^{1/2}s_2$ witnesses selflessness of $\cM$. The point is that on all traces $\tau$ where $s_1$ behaves badly, $g(\tau)=0$, and likewise on those traces where $s_2$ behaves badly $g(\tau)=1$. On $U_0\setminus U_1$ (where $g(\tau)$ can lie in $(0,1)$) both $s_1$ and $s_2$ behave well, and in particularly are sufficiently approximately free (so that $g^{1/2}s_1+(1-g)^{1/2}s_2$ is approximately a standard semicircular).

	\begin{proposition} \label{prop: general restriction}
		Let $(\cM,K)$ be a $\mathrm{W}^*$-bundle, and $L \subseteq K$ be a closed subset.  Assume that $(\cM|_L,L)$ is selfless and that for every open neighbourhood $U$ of $L$, $(\cM|_{K \setminus U}, K \setminus U)$ is selfless.  Then $(\cM,K)$ is selfless.
	\end{proposition}

	\begin{proof}
		Let $\gamma_0$ be the trace associated to the semicircular measure on $[-2,2]$, and consider the tracial von Neumann algebra  $(L^\infty[-2,2],\gamma_0)$, with $s_0\in L^\infty[-2,2]$ the semicircular element. Fix $\varepsilon > 0$, $\underline{a} = (a_1,\dots ,a_n) \subseteq \cM$, and $d \in \N$. We claim that there exists a $s' \in (\cM,K)$ with $\mathrm{Spec}(s')\subseteq [-2,2]$ such that 
		\begin{equation}
			\sup_{\tau \in K} | \tau( w(\underline{a},s') -  \tau * \gamma_0 (w(\underline{a},s_0))| \leq \varepsilon
		\end{equation}
		for each of the finitely many words $w = w(\underline{a},s_0)$ in $n+1$ variables of length at most $d$, which enumerate as $(w_i)_{i \in I}$ for convenience. By Proposition \ref{prop: characterisations of selflessness}\ref{item: monic monomials defn}, selflessness of $(\cM,K)$ will then follow immediately from the claim.
		
		Rather than directly approximating the fixed semicircular element $s_0 \in L^\infty [-2,2] \subseteq \cM * L^\infty[-2,2]$, our approach will be to consider $(\cM,K) * (L^\infty[-2,2],\gamma_1) * (L^\infty[-2,2],\gamma_2)$, with fixed semicircular elements $s_1 \in (L^\infty[-2,2],\gamma_1)$ in the first copy of $L^\infty[-2,2]$, and $s_2 \in (L^\infty[-2,2],\gamma_2)$ in the second, and construct $s_0$ as a linear combination of $s_1$ and $s_2$ over $C(K)$.  Consider a continuous $g: K \to [0,1]$ (which we will later take as a continuous approximation to the indicator function of $K$ via Urysohn's lemma), and set
		\begin{equation}
			s := g^{1/2}s_1 + (1-g)^{1/2}s_2 \in (\cM,K) * (L^\infty[-2,2],\gamma_1) * (L^\infty[-2,2],\gamma_2).
		\end{equation}
		Note that with respect to each $\tau \in K$, the element $s$ is a free semicircular freely independent of the elements in $\cM$; indeed, it is semicircular by a standard computation in free probability \cite[Example 3.4.4]{VoiculescuDykemaNica1992} and it is freely independent because $s$ in the algebra $s_1$ and $s_2$ which is freely independent of $\cM$ by the associativity of free products \cite[Proposition 2.5.5]{VoiculescuDykemaNica1992}.  Approximating this element will then suffice, since it holds for each fixed $\tau \in K$ that
		\begin{equation}
			\tau * \gamma_0(w(\underline{a},s_0)) = \tau * \gamma_1 * \gamma_2 (w(\underline{a},s_g))
		\end{equation}
		since the trace on each word is uniquely determined by free independence of $\underline{a}$ and $s_0$ (resp.\ $s_g)$ by \cite[Proposition 2.5.5(i)]{VoiculescuDykemaNica1992}.
		Hence, the claim will hold provided that there exists such $s'\in \cM$ with
		\begin{equation}
			\max_{i \in I}\sup_{\tau \in K} | \tau(w_i(\underline{a},s')) - \tau * \gamma_1 * \gamma_2 (w_i(\underline{a},s_g))| < \varepsilon.
		\end{equation}
		
		Using our selflessness hypotheses, we will first choose $s_1' \in \cM$ that is approximately semicircular free from $\cM$ in the fibres over $L$ and then choose $s_2'$ that is approximately semicircular from both $\cM$ and $s_1'$ in the fibres over an appropriate closed subset of $K \setminus U$ for some neighbourhood $U$ of $L$.  The choice of the neighbourhood as well as the cutoff function $g$ must be done carefully since they depend on the choice of $s_1'$ and our specified error tolerance for approximate freeness.
		
		Enumerate also the words $w=w(\underline{a},s_1,s_2)$ in $n+2$ variables of length at most $d$ as $(w_j)_{j \in J}$. By Lemma \ref{lem: polynomial dependence of moments}, for each word $w_j = w_j(\underline{a},s_1,s_2)$, there exist polynomials\footnote{
			It would be easiest to think of $q_1,\dots ,q_k$ and $r_1,\dots ,r_\ell$ as also depending on $j\in J$. However, to avoid an over-abundance of indices to keep track of, this dependency can be absorbed into $p_j: \C^{k +\ell}\to \C$ by letting $q_1,\dots ,q_k$ and $r_1,\dots ,r_\ell$ be the full list of polynomials appearing in the free cumulant expression for \emph{any} of the $w_j$, $j\in J$, and then having each $p_j$ ignore those which are not needed.
		} $q_1,\dots ,q_k$ and $r_1,\dots ,r_\ell$
		and a polynomial function $p_j: \C^{k+\ell} \to \C$ such that for all $\tau \in K$ and $y \in (\cM,K) * (L^\infty[-2,2], \gamma_1)$,
		\begin{equation}
			(\tau * \gamma_1) * \gamma_2 [w(\underline{a},y,s_2)]
			\; = \;  p_j\big((\tau * \gamma_1) [q_1(\underline{a},y)], \dots  , (\tau * \gamma_1) [q_k(\underline{a},y)], \gamma_2 [r_1(s_2)], \dots  ,\gamma_2[r_\ell(s_2)]\big).
		\end{equation}
		In particular, for all $y' \in (\cM,K) \subseteq (\cM,K) * (L^\infty[-2,2], \gamma_1)$,
		\begin{equation}
			(\tau) * \gamma_2 [w(\underline{a},y',s_2)]
			\; = \; p_j\big((\tau) [q_1(\underline{a},y')], \dots  , (\tau) [q_k(\underline{a},y')], \gamma_2 [r_1(s_2)], \dots  ,\gamma_2[r_\ell(s_2)]\big).
		\end{equation}
		
		Let $\pi_L: \cM \to \cM|_L$ be the quotient map.  Using selflessness of $(\cM|_L,L)$, for any $\delta >0$ there exists some self-adjoint element $\tilde{s}_1' \in \cM|_L$ with $\norm{\tilde{s}_1'} \leq 2$ such that for every $q = q_1,\dots ,q_k$, we have
		\begin{equation}
			\sup_{\tau \in L}
			| 
			\tau[q (\pi_L(\underline{a}, \tilde{s}_1')] - \tau* \gamma_1[q (\pi_L(\underline{a}, s_1)]
			|
			<\delta.
		\end{equation}
		Therefore, by continuity of $p_j$, choosing $\delta >0$ appropriately and plugging the above into the free cumulant expressions, we find that 
		\begin{multline*}
			\max_{j\in J} \sup_{\tau \in L} \biggl|p_j\Bigl(\tau(q_1(\pi_L(\underline{a}),\tilde{s}_1')), \dots  , \tau(q_k(\pi_L(\underline{a}),\tilde{s}_1')), \gamma_2(r_1(s_2)),\dots  ,\gamma_2(r_\ell(s_2))\Bigr) \\ 
			- p_j\Bigl(\tau * \gamma_1(q_1(\pi_L(\underline{a}),s_1)), \dots  , \tau * \gamma_1(q_k(\pi(\underline{a}),s_1)), \gamma_2(r_1(s_2)),\dots  ,\gamma_2(r_\ell(s_2))\Bigr) \biggr| < \frac{\varepsilon}{2^{d+1}}.
		\end{multline*}
		In other words,
		\begin{equation}
			\max_{j\in J}  \sup_{\tau \in L}|(\tau) * \gamma_2(w_j(\pi_L(\underline{a}),\tilde{s}_1',s_2)) - (\tau * \gamma_1) * \gamma_2(w_j(\pi_L(\underline{a}),s_1,s_2))| < \frac{\varepsilon}{2^{d+1}}.
		\end{equation}
		By surjectivity of $\pi|_L$, let $s_1' \in \cM$ with $\pi_1(s_1') = \tilde{s}_1'$ and $\norm{s_1'} \leq 2$, and thus
		\begin{equation} \label{eq: closeness on L}
			\max_{j\in J}  \sup_{\tau \in L}\Bigl|(\tau) * \gamma_2(w_j(\underline{a},s_1',s_2)) - (\tau * \gamma_1) * \gamma_2(w_j(\underline{a},s_1,s_2)) \Bigr| < \frac{\varepsilon}{2^{d+1}}.
		\end{equation}
		Because of the continuous dependence of the traces from Lemma \ref{lem: polynomial dependence of moments}, there is a neighbourhood $U_0$ of $L$ such that the same inequality holds, namely,
		\begin{equation} \label{eq: closeness on U}
			\max_{j\in J}\sup_{\tau \in U} \Bigl|\tau * \gamma_2(w_j(\underline{a},s_1',s_2)) - \tau * \gamma_1 * \gamma_2(w_j(\underline{a},s_1,s_2)) \Bigr| < \frac{\varepsilon}{2^{d+1}}.
		\end{equation}
		
		Let $U_1$ be another neighbourhood of $L$ such that $\overline{U}_1 \subseteq U_0$.  Let $g: K \to [0,1]$ be a continuous function such that $g|_{\overline{U}_1} = 1$ and $g|_{K \setminus U_0} = 0$.  By hypothesis, $(\cM|_{K \setminus U_1},K \setminus U_1)$ is selfless, so by applying the same argument to $K \setminus U_1$ as we applied to $L$, there exists some $s_2' \in \cM$ with $\norm{s_2'} \leq 2$ and
		\begin{equation} \label{eq: closeness on K minus U}
			\max_{j\in J} \sup_{\tau \in K \setminus U_1} \Bigl|\tau(w_j(\underline{a},s_1',s_2')) - \tau * \gamma_2(w_j(\underline{a},s_1',s_2)) \Bigr| \leq \frac{\varepsilon}{2^{d+1}}.
		\end{equation}
		Let
		\begin{equation}\begin{split}
				s' &= g^{1/2} s_1' + (1 - g)^{1/2} s_2' \in (\cM,K) \\
				s &= g^{1/2} s_1 + (1 - g)^{1/2} s_2 \in (\cM,K) * (L^\infty[-2,2],\gamma_1) * (L^\infty [-2,2],\gamma_2).
		\end{split}\end{equation}
		As noted above, $s$ is a standard semicircular freely independent from $\cM$ in all fibres. Recall that $(w_i)_{i \in I}$ was an enumeration of the words $w=w(\underline{a},s)$ in $n+1$ variables with of length at most $d$, and that we seek to prove the claim that 
		\begin{equation} \label{eq: patching claim}
			\max_{i \in I} \sup_{\tau \in K}\Bigl|\tau(w_i(\underline{a},s'))) - (\tau * \gamma_1 * \gamma_2)(w_i(\underline{a},s_g)) \Bigr| \leq \varepsilon. 
		\end{equation}
		We handle the traces $\tau\in K$ in 3 cases.
		\begin{itemize}
			\item Suppose that $\tau \in \overline{U}_1$.  Since $g = 1$ on $L$, we have
			\begin{equation}\begin{split}
					\tau(w_i(\underline{a},z))) &= \tau(w_i(\underline{a},s_1')) \\
					\tau * \gamma * \gamma(w_i(\underline{a},s)) &= \tau * \gamma * \gamma(w_i(\underline{a},s_1))
			\end{split}\end{equation}
			Note that $w_i(\underline{a},s_1')$ agrees with some word $w_j(\underline{a},s_1',s_2')$ that does not have any $s_2'$ terms.  Because $\overline{U}_1 \subseteq U_0$, we have by \eqref{eq: closeness on U} that
			\begin{equation}
				|\tau(w_i(\underline{a},s_1')) - \tau * \gamma * \gamma(w_i(\underline{a},s_1))| < \frac{\varepsilon}{2^d} \leq \varepsilon.
			\end{equation}
			\item Suppose that $\tau \in K \setminus U_0$.  Then
			\begin{equation}\begin{split}
					\tau(w_i(\underline{a},z))) &= \tau(w_i(\underline{a},s_2')) \\
					\tau * \gamma * \gamma(w_i(\underline{a},s)) &= \tau * \gamma * \gamma(w_i(\underline{a},s_2)).
			\end{split}\end{equation}
			Thus, since $K \setminus U_0 \subseteq K \setminus U_1$, the claim follows in the same way using \eqref{eq: closeness on K minus U} instead of \eqref{eq: closeness on U} 
			\item Suppose that $\tau \in U_0 \setminus \overline{U}_1$.  Using multilinear expansion, we can write $w_i(\underline{a},g^{1/2} s_1' + (1-g) s_2')$ as a linear combination of words in $s_1'$ and $s_2'$ multiplied by powers of $g^{1/2}$ and $(1-g)^{1/2}$, namely,
			\begin{equation}
				w_i(\underline{a}, g^{1/2} s_1' + (1 - g)^{1/2} s_2') = \sum_{j \in J} e_j g^{b_j/2} (1 - g)^{c_j/2} w_j(\underline{a},s_1',s_2'),
			\end{equation}
			where each $e_j$ is either zero or one, $b_j + c_j \leq d$, and there are at most $2^d$ non-zero terms.  Analogously,
			\begin{equation}
				w_i(\underline{a}, g^{1/2} s_1 + (1 - g)^{1/2} s_2) = \sum_{j \in J} e_j g^{b_j/2} (1 - g)^{c_j/2} w_j(\underline{a},s_1,s_2).
			\end{equation}
			Since $\tau \in U_0$ and $\tau \in K \setminus U_1$, both \eqref{eq: closeness on U} and \eqref{eq: closeness on K minus U} apply, and so
			\begin{multline*}
				\left| \tau(w_i(\underline{a}, g^{1/2} s_1' + (1 - g)^{1/2} s_2')) - \tau * \gamma * \gamma(w_i(\underline{a}, g^{1/2} s_1 + (1 - g)^{1/2} s_2)) \right| \\
				\leq \sum_{j \in J} e_j g^{b_j/2} (1 - g)^{c_j/2} \frac{\varepsilon}{2^d} \leq \varepsilon,
			\end{multline*}
		\end{itemize}
		This completes \eqref{eq: patching claim}, and hence shows that there exists an element $s'$ such that the traces of words in $(\underline{a},s')$ approximate those of $(\underline{a},s)$, as desired.
	\end{proof}
	
	
	
	\begin{corollary} \label{cor: selflessness patching}
		Let $(\cM,K)$ be a $\mathrm{W}^*$-bundle.  Suppose that $K = \bigcup_{j=1}^m K_j$ where $K_j$ is closed.  If $(\cM|_{K_j},K_j)$ is selfless for each $j$, then $(\cM,K)$ is selfless.
	\end{corollary}
	
	\begin{proof}
		By induction, it suffices to consider the case where $m = 2$.  We then apply Proposition \ref{prop: general restriction} with $L = K_1$.  Note that if $U$ is a neighbourhood of $K_1$, then $K \subseteq U \subseteq K_2$.  Since $(\cM|_{K_2},K_2)$ is assumed to be selfless, $(\cM|_{K \setminus U}, K \setminus U)$ is selfless by Lemma \ref{lem: restriction is selfless}, hence the hypotheses of Proposition \ref{prop: general restriction} are satisfied.
	\end{proof}
	

	

	\begin{corollary} \label{cor: locally trivial implies selfless}
		Let $(\cM,K)$ be a locally selfless bundle.  Then $(\cM,K)$ is selfless.
	\end{corollary}
	
	\begin{proof}
		Since $(\cM,K)$ is locally selfless, for each $\tau \in K$, there is a closed neighbourhood $K_\tau$ such that $(\cM|_{K_\tau}, K_\tau)$ is selfless.  By compactness of $K$, choose $\tau_1, \dots  ,\tau_m$ such that $K_{\tau_1}, \dots  ,K_{\tau_m}$ cover $K$. Hence, by Corollary \ref{cor: selflessness patching}, $(\cM,K)$ is selfless.
	\end{proof}
	
	\begin{corollary}
		Let $(\cM,K)$ be a locally trivial bundle of $\mathrm{II}_1$ factors.  Then $(\cM,K)$ is selfless.
	\end{corollary}
	

	\begin{example}[Finite step subtrivial bundles] \label{ex: finite step subtrivial}
		It is easy to build a subtrivial bundle which need not be locally trivial, by having the fibre jump down to a subalgebra at a point, or on some closed set.
		Indeed, given a trivial bundle $(\cM,K)=C_\sigma(K,M)$, one may take some closed subset $L \subseteq K$ and subfactor $N \subseteq M$, and define
		\begin{equation}\label{eq: finite step subtrivial}
			(\cN,K)= \{a\in C_\sigma(K,M) : a(\tau) \in N \text{ for all } \tau \in L\}.
		\end{equation}
		An immediate application of Proposition \ref{prop: general restriction} tells us that such $\mathrm{II}_1$-factor bundles are still selfless. Likewise, the same is true for any finite step subtrivial bundle $(\cN,K) \subseteq C_\sigma(K,M)$, i.e. any bundle defined analogously to (\ref{eq: finite step subtrivial})  via some finite collection of closed subsets $L_j\subseteq$ and subfactors $N_j \subseteq M$.
	\end{example}
	
	The argument used for finite-step subtrivial bundles naturally leads to the following more general application of Proposition \ref{prop: general restriction} to subtrivial $\mathrm{W}^*$-bundles.
	
	\begin{corollary} \label{cor: restriction example}
		Let $C_\sigma(K,M)$ be a trivial $\mathrm{II}_1$-factor bundle.  Let $L$ be a closed subset of $K$, and let $(\mathcal{N},L)$ be a sub-bundle of $C_\sigma(L,M)$.  Let $(\mathcal{M},K)$ be the bundle given by
		\begin{equation}
			\mathcal{M} = \{a \in C_\sigma(K,M): a|_L \in \mathcal{N} \}.
		\end{equation}
		If $(\mathcal{N},L)$ is selfless, then $(\mathcal{M},K)$ is selfless.
	\end{corollary}
	
	\begin{proof}
		By assumption $(\cM|_L,L) = (\mathcal{N},L)$ is selfless.  By construction, if $U$ is a neighbourhood of $L$, then $(\cM|_{K \setminus U}, K \setminus U)$ is a trivial $\mathrm{II}_1$-factor bundle, hence selfless.  Thus, by Proposition \ref{prop: general restriction}, $(\cM,K)$ is selfless.
	\end{proof}
	
	\subsection{Non-subtrivial examples} \label{subsec: non subtrivial example}
	
	In this section, we describe examples of $\mathrm{II}_1$-factor bundles that do not embed into any trivial $\mathrm{W}^*$-bundle, and also are selfless.  We remark that this furthermore implies that the bundles are not locally trivial, since every locally trivial bundle embeds into a trivial bundle.  Indeed, suppose $(\cM,K)$ is locally trivial and let $(K_j)_{j=1}^m$ be closed sets that cover $K$ such that $\cM|_{K_j}$ is trivial.  Write $(\cM_j,K_j) \cong C_\sigma(K_j,M_j)$ for some tracial von Neumann algebra $M_j$, and let $\alpha_j$ be an embedding of $M_j$ into a common tracial von Neumann algebra $M$ (for instance, the free product of the $M_j$'s).  Let
	\begin{equation}
		\iota: (\cM,K) \to \bigoplus_{j=1}^m (\cM_j,K_j) \to \bigoplus_{j=1}^m C_\sigma(K_j,M) \cong C_\sigma\left(\bigsqcup_{j=1}^m K_j, M \right)
	\end{equation}
	be the direct sum of the restriction maps $(\cM_j,K_j)$ composed with the pointwise application of $\alpha_j$ on each summand.
	
	Our construction of bundles that do not embed into trivial bundles is based on property (T) groups.  For a group $G$, and $K$ a closed subset of $T(\mathrm{C}_u^*(G))$, we consider a $\mathrm{W}^*$-bundle over $K$ defined as the separation-completion of $\mathrm{C}_u^*(G)$ with respect to $\norm{\cdot}_{2,K}$.  We first note the following facts.
	
	\begin{lemma} \label{lem: property T trace set}
		Let $G$ be a group with property (T) and Kahzdan set $S \subseteq G$ and Kazhdan constant $C$.  Let $K_0$ be the set of traces on $\mathrm{C}_u^*(G)$ such that
		\begin{enumerate}[(i)]
			\item $\tau(g) \in \{0,1\}$ for all $g \in G$.
			\item $\min_{s \in S} |\tau(s)| = 0$.
			\item $\norm{y - \tau(y)}_{2,\tau}^2 \leq C^2 \sum_{s \in G} \norm{sg - gs}_{2,\tau}^2$ for all $y \in \mathrm{C}_u^*(G)$.
		\end{enumerate}
		Then $K_0$ is weak-$*$ closed, and a trace $\tau$ is in $K_0$ if and only if $\pi_\tau(\mathrm{C}_u^*(G))''$ is a $\mathrm{II}_1$ factor.
	\end{lemma}
	
	\begin{proof}
		It is straightforward to check that each of the conditions (i) - (iii) is closed in the weak-$*$ topology.
		
		We observe that condition (i) is equivalent to $\tau$ being induced by the group trace associated to some quotient group $\pi: G \to H$ (that is, $\tau = \tau_H \circ \pi$).  It is clear that every quotient group trace satisfies (i).  Conversely, if (i) holds, then $\{g \in G: \tau(g) = 1\}$ is a subgroup since $\tau(g) = 1$ is equivalent to $\norm{\pi_\tau(g) - 1}_{2,\tau} = 0$ or $\pi_\tau(g) = 1$.  Hence, $\{g \in G: \tau(g) = 1\}$ is a normal subgroup, and the trace is induced by the corresponding quotient.
		
		Given condition (i), condition (ii) is equivalent to the quotient group $H$ being nontrivial, since (ii) states that at least one of the generators is mapped to a non-identity element in $H$.
		
		Given conditions (i) and (ii), we claim that condition (iii) is equivalent to $L(H)$ being a $\mathrm{II}_1$ factor.  For this, we recall that for a nontrivial group $H$, $L(H)$ is a factor if and only if every nontrivial conjugacy class of $H$ is infinite if and only if the only if the fixed space of the conjugation action on $\ell^2(H) \cong L^2(L(H),\tau_H)$ is equal to $\C \delta_e$ (see \cite[Lemma 5.3.4]{MvN1943ROO4} or \cite[Proposition 1.4.1]{JonesSunder1997}).  In particular, if $L(H)$ is a factor, then $H$ must be infinite and $L(H)$ must be a $\mathrm{II}_1$ factor.  Now, assuming that condition (iii) holds, the fixed point space of the conjugation action on $\ell^2(H)$ is equal to $\C \delta_e$, so $L(H)$ is a factor.  Conversely, if the fixed point space of the conjugation action is $\C \delta_e$, then we can consider the $G$-action on $\ell^2(H)$ given by conjugation by $\pi(g)$, and apply property (T), and hence conclude that (iii) holds.
		
		Thus, overall the combination of (i) - (iii) is equivalent to $\pi_\tau(\mathrm{C}_u^*(G))$ being a $\mathrm{II}_1$ factor $L(H)$ associated to a quotient group $H$ with its group trace.
	\end{proof}
	
	\begin{lemma} \label{lem: property T non subtrivial}
		Let $K_0$ be as in the previous lemma, and let $K \subseteq K_0$ be closed.  Let $\mathcal{M}$ be the quotient-completion of $C(K) \otimes \mathrm{C}_u^*(G)$ with respect to the set of traces $\{\delta_\tau \otimes \tau: \tau \in K\}$, which by Proposition \ref{prop: W*-bundle completion} is a $\mathrm{W}^*$-bundle with fibres given by $\pi_\tau(\mathrm{C}_u^*(G))$ for $\tau \in K$.  Then $(\mathcal{M},K)$ embeds into a trivial $\mathrm{W}^*$-bundle if and only if $K$ is finite.
	\end{lemma}
	
	\begin{proof}
		Clearly, if $K$ is finite, then $(\mathcal{M},K)$ is subtrivial since every $\mathrm{W}^*$-bundle over a finite space is subtrivial.
		
		On the other hand, suppose there is an embedding $\iota: (\mathcal{M},K) \to C_\sigma(K';N)$, which restricts to a map $C(K) \to C(K')$.  Recall that every $*$-homomorphism $C(K) \to C(K')$ is given by precomposition with a continuous function $F: K' \to K$, and since the map $C(K) \to C(K')$ is injective, the map $K \to K'$ must be surjective.  For $\kappa \in K'$, let $\iota(y)(\kappa)$ be the value of $\iota(y)$ at the point $\kappa \in K'$.  For $\kappa, \kappa' \in K'$, consider the representation $\pi_{\kappa,\kappa'}$ of $G$ on $L^2(N,\tau_N)$ given by
		\begin{equation}
			\pi_{\tau,\tau'}(g)h = \iota(g)(\kappa) h \iota(g^{-1})(\kappa').
		\end{equation}
		Thus,
		\begin{equation}
			\norm{\pi_{\kappa,\kappa'}(g)h - h}_2 = \norm{\iota(g)(\kappa)h - h \iota(g)(\kappa')}_{2,\tau_N}.
		\end{equation}
		By property (T), there exists an $\pi_{\kappa,\kappa'}$-invariant vector $h \in L^2(N,\tau_N)$ with
		\begin{equation}
			\norm{h - 1}_{2,\tau_N}^2 \leq C^2 \sum_{s \in S} \norm{\pi_{\kappa,\kappa'}(s)1 - 1}_{2,\tau_N} = C^2 \sum_{s \in S} \norm{\iota(s)(\kappa) - \iota(s)(\kappa')}_{2,\tau_N}^2.
		\end{equation}
		We also have for $g \in G$, the traces $F(\kappa)$ and $F(\kappa') \in K$ satisfy
		\begin{equation}\begin{split}
				|F(\kappa)(g) - F(\kappa')(g)| &= |\langle \iota(g)(\kappa)1 - 1 \iota(g)(\kappa'), 1 \rangle| \\
				&\leq |\langle \iota(g)(\kappa)h - h \iota(g)(\kappa'), 1 \rangle | + 2 \norm{h - 1}_2 \\
				&\leq 0 + 2C \left( \sum_{s \in S} \norm{\iota(s)(\kappa) - \iota(s)(\kappa')}_2^2 \right)^{1/2},
		\end{split}\end{equation}
		so that
		\begin{equation}
			\sup_{g \in G} |F(\kappa)(g) - F(\kappa')(g)| \leq 2 C \left( \sum_{s \in S} \norm{\iota(s)(\kappa) - \iota(s)(\kappa')}_2^2 \right)^{1/2}.
		\end{equation}
		Since $\iota(s)$ is a continuous function $K' \to L^2(N,\tau_N)$, we see that the map
		\begin{equation}
			K' \to \ell^\infty(G), \quad \kappa \mapsto (F(\kappa)(g))_{g \in G}
		\end{equation}
		is continuous.  But since $F(\kappa)$ and $F(\kappa')$ are traces which take values $0$ or $1$ on group elements, we have $\sup_{g \in G} |F(\kappa)(g) - F(\kappa')(g)| = 1$ whenever $F(\kappa) \neq F(\kappa')$.  In other words, $F: K' \to K$ is continuous when $K$ is equipped with the discrete topology, and so $F$ is locally constant.  Since $K'$ is compact, a locally constant function can only take finitely many values, so $K$ must be finite.
	\end{proof}
	
	\begin{example}
		Let $G = SL_3(\mathbb{Z})$, which has property (T) by the work of Kazhdan \cite{Kazhdan1967propertyT} (see \cite[Theorem 1.4.15]{BHV2008propertyT}).  For $n \in \N$, let $\tau_n$ be the trace induced by the quotient group $H_n = SL_3(\mathbb{Z} / n)$, and let $\tau_\infty$ be the group trace on $H_\infty = G$.  Note that $\lim_{n \to \infty} \tau_n = \tau_\infty$.  Hence, $K = \{\tau_n: n \in \N \cup \{\infty\} \}$ is closed in $K_0$.  This produces a $\mathrm{W}^*$-bundle $\mathcal{M}$ over the one-point compactification $\N \cup \{\infty\}$.  By Lemma \ref{lem: property T non subtrivial}, $(\mathcal{M},K)$ does not embed into a trivial $\mathrm{W}^*$-bundle.
		
		Now let $(N,\sigma)$ be the von Neumann algebraic free product $*_{n \in \N \cup \{\infty\}} (L(H_n),\tau_{H_n})^{* \infty}$.  Then $(\cM,K) * (N,\sigma)$ has all its fibres isomorphic to $(N,\sigma)$.  Moreover, $(\cM,K) * (N,\sigma)$ is selfless.  Thus, this is an example of a selfless $\mathrm{W}^*$-bundle with constant fibres which does not embed into a trivial $\mathrm{W}^*$-bundle.
	\end{example}
	
	\begin{remark}		
		By \cite[Theorem 1]{Ozawa2004}, there exist property (T) groups with uncountably many distinct ICC quotients.  Hence, the space $K_0$ in Lemma \ref{lem: property T trace set} can be extremely large.  This produces many examples of $\mathrm{W}^*$-bundles which cannot embed into trivial $\mathrm{W}^*$-bundles.  One can similarly arrange that they are selfless by taking a free product with a fixed tracial von Neumann algebra.
	\end{remark}
		
	\section{Approximating operators by finite spectrum operators} \label{sec: real rank zero}
	
	This section concerns the approximation of self-adjoint and unitary elements within a selfless $\mathrm{W}^*$-bundle by elements of finite spectrum. Both cases will be handed with the same technique, in which the key observation is that one may explicitly approximate an element using its spectral projections provided it has a sufficiently continuous spectral distribution (Lemma \ref{lem: spectral projections atomless}), and that free independence provides access to such elements (Theorems \ref{thm: atomless free convolution} and \ref{thm: atomless free convolution 2}). We will prove the following result, whose content appears as Theorem \ref{thm: RR0 and classification}(i) and Theorem \ref{thm: trivial K1}(i) in the introduction.
	
	\begin{theorem} \label{thm: RR0 and FU}
		Let $(\cM,K)$ be a $\mathrm{II}_1$ factor bundle which is selfless.  Then
		\begin{enumerate}[(i)]
			\item $\cM$ has real rank zero, meaning that every self-adjoint in $\cM$ can be approximated in operator norm by self-adjoints with finite spectrum.
			\item $\cM$ has the finite unitary property, meaning that every unitary in $\cM$ can be approximated in operator norm by unitaries with finite spectrum.
		\end{enumerate}
	\end{theorem}
	
	To prove Theorem \ref{thm: RR0 and FU}, we first give sufficient conditions for a spectral projection associated to some normal element $a$ to exist in $\cM$, in Section \ref{subsec: spectral projections}.  We show that $\mathbbm{1}_E(a) \in \cM$ for any $E\subseteq \mathrm{Spec}(a)$ such that $\partial E$ has measure zero with respect to the spectral measures $\mu_a^\tau$ of $a$ under all of the traces $\tau \in K$.  We are primarily interested in the case where $a$ is self-adjoint or unitary, and the set $E$ is an interval in the real line or unit circle.  Hence, to show the boundary has measure zero, it suffices to show that the measures $\mu_a^\tau$ are atomless.  We thus give another characterisation of atomlessness in Lemma \ref{lem: atomless}.
	
	In Section \ref{subsec: RR0 proof}, we show that the self-adjoint (resp. unitary) elements with atomless spectral measures are dense $G_\delta$ sets in $\cM$, which completes the proof of Theorem \ref{thm: RR0 and FU}.  We rely on results from free probability which show that if $a$ and $b$ are freely independent and self-adjoint elements, and if $\mu_b^\tau$ is atomless, then $\mu_{a+b}^\tau$ is atomless (and an analogous claim for unitaries).  The selflessness property allows us obtain approximately freely independent elements in $\cM$ itself.  The characterisation of atomless probability measures in Lemma \ref{lem: atomless} has the right topological properties to play well with the approximation and allow application of the Baire category theorem.
	
	\subsection{Spectral projections in $\mathrm{W}^*$-bundles} \label{subsec: spectral projections}
	
	\begin{definition} \label{def: spectral measure}
		Let $a$ be a normal element in a $\mathrm{W}^*$-bundle $(\cM,K)$, and let $\tau \in K$.  Then the spectral measure of $a$ with respect to $\tau$ is the measure $\mu_a^\tau \in \mathcal{P}(\mathbb{C})$ such that $\tau(f(a)) = \int_{\mathbb{C}} f\,d\mu_a^\tau$ for $f \in C_0(\mathbb{C})$.
	\end{definition}
	
	\begin{lemma} \label{lem: existence of spectral projections}
		Let $(\cM,K)$ be $\mathrm{W}^*$-bundle and let $a \in \cM$ be a normal operator.  Let $E \subseteq \mathrm{Spec}(a)$, and let $\partial E$ denote the boundary of $E$ as a subspace of $\mathrm{Spec}(a)$.  Suppose that $\mu_a^\tau(\partial E) = 0$ for all $\tau \in K$.  Then there exists a projection $p \in \cM$ such that
		\begin{equation}
			\pi_\tau(p) = \mathbbm{1}_{\overline{E}}(\pi_\tau(a)) = \mathbbm{1}_{E^\circ}(\pi_\tau(a)) \text{ for all } \tau \in K.
		\end{equation}
	\end{lemma}
	
	\begin{proof}
		Let $f_k, g_k \in C(\mathrm{Spec}(a);[0,1])$ be given by
		\begin{equation}
			f_k(t) = 1 - \min(1, kd(t,\overline{E})).
		\end{equation}
		and
		\begin{equation}
			g_k(t) = \min(1, kd(t, \mathrm{Spec}(a) \setminus E^\circ).
		\end{equation}
		Observe that
		\begin{equation}
			g_k \leq g_{k+1} \leq f_{k+1} \leq f_k,
		\end{equation}
		and
		\begin{equation}
			\lim_{k \to \infty} g_k = \mathbbm{1}_{E^\circ}, \qquad \lim_{k \to \infty} f_k = \mathbbm{1}_{\overline{E}}
		\end{equation}
		pointwise.  By the dominated convergence theorem, for every $\tau \in K$, we have
		\begin{equation}
			\lim_{k \to \infty} \tau(f_k(a) - g_k(a)) = \lim_{k \to \infty} \int_{\mathrm{Spec}(a)} (f_k - g_k)\,d\mu_a^\tau = \int_{\mathrm{Spec}(a)} (\mathbbm{1}_{\overline{E}} - \mathbbm{1}_{E^\circ})\,d\mu_a^\tau = \mu_a^\tau(\partial E) = 0.
		\end{equation}
		The function $\varphi_k(\tau) = \tau(f_k(a) - g_k(a))$ is continuous on $K$, satisfies $\varphi_{k+1} \leq \varphi_k$, and converges to zero pointwise; hence, by compactness, it converges to zero uniformly.  Note for $k \leq \ell$, we have
		\begin{equation}
			0 \leq f_k - f_\ell \leq f_k - g_\ell \leq f_k - g_k.
		\end{equation}
		Therefore,
		\begin{equation}\begin{split}
				\norm{f_k(a) - f_\ell(a)}_{2,\tau} &= \norm{f_k - f_\ell}_{L^2(\mu_a^\tau)} \\
				&\leq \norm{f_k - f_\ell}_{L^\infty(\mu_a^\tau)}^{1/2} \norm{f_k - f_\ell}_{L^1(\mu_a^\tau)}^{1/2} \\
				&\leq \norm{f_k - f_\ell}_{L^1(\mu_a^\tau)}^{1/2} \\
				&\leq \norm{f_k - g_k}_{L^1(\mu_a^\tau)}^{1/2} \\
				&= \tau(f_k - g_k)^{1/2} \\
				&\leq \norm{\varphi_k}_{C(K)}^{1/2}.
		\end{split}\end{equation}
		Hence, $(f_k(a))_{k \in \N}$ is Cauchy in the uniform $2$-norm, and so by the tracial completeness property of $\mathrm{W}^*$-bundles it converges to some element $p$ in $\cM$.  For each $\tau \in K$, since $f_k \to \mathbbm{1}_{\overline{E}}$ in $L^2(\mu_a^\tau)$ by the dominated convergence theorem, we have that
		\begin{equation}
			\pi_\tau(p) = \lim_{k \to \infty} \pi_\tau(f_k(a)) = \lim_{k \to \infty} f_k(\pi_\tau(a)) = \mathbbm{1}_{\overline{E}}(\pi_\tau(a))
		\end{equation}
		where the limit occurs in $L^2(\pi_\tau(\cM),\tau)$.  In particular, this shows that $\pi_\tau(p)$ is a projection for all $\tau \in K$.  Since $K$ is faithful, $p$ is a projection in $\cM$.
		
		By applying a similar argument to $g_k$, we see that $g_k$ converges in the uniform $2$-norm to some element $q \in \cM$.  We also have $\pi_\tau(q) = \mathbbm{1}_{E^\circ}(\pi_\tau(a))$ for all $\tau \in K$.  Since $\mu_a^\tau(\partial E) = 0$, we have $\mathbbm{1}_{E^\circ}(\pi_\tau(a)) = \mathbbm{1}_{\overline{E}}(\pi_\tau(a))$.  Since this holds for all $\tau$, we conclude $p = q$.
	\end{proof}
	
	For self-adjoints and unitaries, we will take the set $E$ in Lemma \ref{lem: existence of spectral projections} to be an interval, and hence showing that the boundary is zero reduces to showing that $\mu_a^\tau$ is non-atomic for all $\tau \in K$.  We record this observation in the next lemma.
	
	\begin{lemma} \label{lem: spectral projections atomless}
		Let $(\cM,K)$ be a $\mathrm{W}^*$-bundle, and let $a \in \cM$ be self-adjoint (resp. unitary).  Suppose that $\mu_a^\tau$ is atomless for all $\tau \in K$.  Let $I$ be an interval in $\R$ (resp. the unit circle).  Then there exists a projection $p \in \cM$ such that for all $\tau$, we have
		\begin{equation}
			\pi_\tau(p) = \mathbbm{1}_{\overline{I}}(\pi_\tau(a)) = \mathbbm{1}_{I^\circ}(\pi_\tau(a)).
		\end{equation}
		In particular, if $\mu_a^\tau$ is atomless for all $\tau \in K$, then $a$ can be approximated in operator norm by self-adjoint (resp. unitary) elements of finite spectrum.
	\end{lemma}
	
	\begin{proof}
		By Lemma \ref{lem: existence of spectral projections}, it suffices to show that $\mu_a^\tau(\partial I) = 0$ for all $\tau \in K$, where $\partial I$ is computed in $\mathrm{Spec}(a)$.  Since $\partial I$ has zero, one, or two points, it has measure zero because $\mu_a^\tau$ is atomless.
		
		For the second claim, fix $\varepsilon > 0$, and let $(I_j)_{j=1}^m$ be a finite collection of disjoint intervals of diameter less than $\varepsilon$ which covers $\mathrm{Spec}(a)$.  Let $\lambda_j \in I_j$.  By the first claim, there exists a projection $p_j \in \cM$ with $\pi_\tau(p_j) = \mathbbm{1}_{\overline{I}_j}(\pi_\tau(a)) = \mathbbm{1}_{I_j^\circ}(\pi_\tau(a))$, which also implies that $\pi_\tau(p_j) = \mathbbm{1}_{I_j}(a)$.  Let $b = \sum_{j=1}^m \lambda_j p_j$, which is a self-adjoint (resp. unitary).  Since $\pi_\tau(b) = \sum_{j=1}^m \lambda_j \mathbbm{1}_{I_j}(a)$ for all $\tau \in K$, we have that $\norm{\pi_\tau(b) - \pi_\tau(a)} \leq \varepsilon$ for all $\tau$, and hence $\norm{b - a} \leq \varepsilon$, as desired.
	\end{proof}
	
	In order to apply the previous lemma, we want a criterion to rule out atoms in the spectral measure at all points simultaneously.  We thus use the following lemma, which also holds for general normal elements.
	
	\begin{lemma} \label{lem: atomless}
		Let $a$ be a normal element in a $\mathrm{W}^*$-bundle $(\cM,K)$ with spectrum contained in a closed set $C \subseteq \C$.  Then the following are equivalent:
		\begin{enumerate}[(i)]
			\item For every $\tau \in K$, the spectral measure $\mu_a^\tau$ has no atoms.
			\item For every $\varepsilon > 0$, there exists $f \in C_0(\C;[0,1])$ with $f(0) = 1$ and
			\begin{equation}
				\sup_{c \in C} \sup_{\tau \in K} \tau(f(a-c)) < \varepsilon.
			\end{equation}
		\end{enumerate}
	\end{lemma}
	
	\begin{proof}
		\emph{(ii) $\Rightarrow$ (i):} This is immediate because for $c \in C$,
		\begin{equation}
			\mu_a^\tau(\{c\}) \leq \tau(f(a - c)).
		\end{equation}
		
		\emph{(i) $\Rightarrow$ (ii):}  Let $(f_k)_{k \in \N}$ be a sequence of functions in $C_0(\C;[0,1])$ with $f_k(0) = 1$ and $\lim_{k \to \infty} f_k(c) = 0$ for $c \neq 0$.  Assume also that $f_k$ vanishes outside the ball of radius $1$.  Let $C' = \{c \in C: d(c,\Spec(a)) \leq 1\}$, which is compact.  Define the map $\varphi_k: C' \times K \to [0,1]$ by
		\begin{equation}
			\varphi_k(c,\tau) = \tau(f_k(a - c)).
		\end{equation}
		Note that by Lemma \ref{lem: uniform continuity of functional calculus}, $c \mapsto f_k(a - c)$ is continuous with respect to $\norm{\cdot}_{1,K}$, and hence $\varphi_k(c,\tau)$ is uniformly continuous in $c$ with modulus of continuity independent of $\tau$.  It is also separately continuous in $\tau$ by the axioms of a $\mathrm{W}^*$-bundle.  Thus, $\varphi_k$ is continuous on $C' \times K$.  By our choice of $f_k$, we have $\varphi_{k+1} \leq \varphi_k$.  Moreover, by the dominated convergence theorem, we have $\lim_{k \to \infty} \varphi_k(c,\tau) = \mu_a^\tau(\{c\}) = 0$ for each $\tau$ and $c$.  Since $C' \times K$ is compact and the sequence $\varphi_k$ is decreasing, we have that $\varphi_k \to 0$ uniformly. Hence, given $\varepsilon > 0$, there exists $k$ such that
		\begin{equation}
			\sup_{c \in C'} \sup_{\tau \in K} \tau(f_k(a - c)) < \varepsilon.
		\end{equation}
		We also note that $\tau(f_k(a - c)) = 0$ when $d(c,\Spec(a)) > 1$ because we assumed that $f_k$ is supported in the ball of radius $1$.  Hence, (ii) holds.
	\end{proof}
	
	\subsection{Atomlessness via approximate freeness} \label{subsec: RR0 proof}
	
	We now complete the proof of Theorem \ref{thm: RR0 and FU}.  By Lemma \ref{lem: spectral projections atomless}, to show stable rank one (resp. FU property) it suffices to show that self-adjoint (resp. unitary) elements with atomless spectral distribution for all $\tau$ are dense in operator norm.  The property of selflessness gives us access to approximately freely independent elements with uniform spectral distribution on $[0,1]$.  We can then use the following results from free probability, which place strong restrictions on when atoms can occur for a sum or product of freely independent elements.
	
	\begin{theorem}[{Bercovici--Voiculescu \cite[Theorem 7.4]{BercoviciVoiculescu1998}}] \label{thm: atomless free convolution}
		Let $(M,\tau)$ be a tracial von Neumann algebra, with $a$ and $b$ be freely independent self-adjoint elements. Then $\mu_{a+b}^\tau$ has an atom at the point $t$ if and only if there exist $t_0$ and $t_1 \in \R$ such that $t_0 + t_1 = t$ and $\mu_a^\tau(\{t_0\}) + \mu_b^\tau(\{t_1\}) > 1$.  In particular, if $\mu_b^\tau$ is atomless, then $\mu_{a+b}^\tau$ is atomless.
	\end{theorem}
	
	\begin{theorem}[{Belinschi \cite[Theorem 3.1]{Belinschi2003}}] \label{thm: atomless free convolution 2}
		Let $(M,\tau)$ be a tracial von Neumann algebra, with $u$ and $v$ be freely independent unitary elements. Then $\mu_{uv}^\tau$ has an atom at the point $t \in S^1$ if and only if there exist $t_0$ and $t_1 \in S^1$ such that $t_0 t_1 = t$ and $\mu_u^\tau(\{t_0\}) + \mu_v^\tau(\{t_1\}) > 1$.  In particular, if $\mu_v^\tau$ is atomless, then $\mu_{uv}^\tau$ is atomless.
	\end{theorem}
	
	We use these results to prove that atomlessness is a dense $G_\delta$ property for self-adjoints and unitaries.
	
	\begin{proposition} \label{prop: generic equicontinuous distribution}
		Let $(\cM,K)$ be a selfless $\mathrm{W}^*$-bundle.  Let $G$ be the set of self-adjoint (resp. unitary) elements $a$ in $\cM$ such that $\mu_a^\tau$ is atomless for all $\tau$.  Then $G$ is generic in $\cM_{\mathrm{s.a.}}$ (resp. $U(\cM)$) both with respect to $\norm{\cdot}_{2,K}$ and with respect to $\norm{\cdot}$.
	\end{proposition}
	
	\begin{proof}
		We first consider the self-adjoint case.  Let $G_m$ be the set of self-adjoint elements $a$ such that there exists $f \in C_0(\C,[0,1])$ with $f(0) = 1$ and
		\begin{equation}
			\sup_{\tau \in K} \sup_{t \in \mathbb{R}} \tau(f(a-t)) < \frac{1}{m}.
		\end{equation}
		Observe that $G = \bigcap_{m \in \N} G_m$ as a consequence of Lemma \ref{lem: atomless} with $C = \R$.  We claim that $G_m$ is open with respect to $\norm{\cdot}_{2,K}$.  First, note that by Lemma \ref{lem: uniform continuity of functional calculus}, for every $\varepsilon > 0$, there exists $\delta > 0$ such that for all normal $a$ and $b$,
		\begin{equation} \label{eq: functional calculus continuity}
			\norm{a - b}_{2,K} < \delta \implies \sup_{\tau \in K} |\tau(f(a) - f(b))| \leq \norm{f(a) - f(b)}_{2,K} < \varepsilon.
		\end{equation}
		We also note that since \eqref{eq: functional calculus continuity} holds for all $a, b$, it can equally well be applied to $a-t$ and $b-t$ for any $t \in \R$, and so
		\begin{equation}
			\norm{a - b}_{2,K} < \delta \implies \sup_{\tau \in K}\sup_{t \in \mathbb{R}} |\tau(f(a-t) - f(b-t))| < \varepsilon,
		\end{equation}
		which in turn implies that
		\begin{equation}
			\left| \sup_{\tau \in K} \sup_{t \in \mathbb{R}} \tau(f(a-t)) - \sup_{\tau \in K} \sup_{t \in \mathbb{R}} \tau(f(b-t)) \right| < \varepsilon.
		\end{equation}
		In particular, this implies that $\sup_{\tau \in K} \sup_{t \in \mathbb{R}} \tau(f(a-t)) < \frac{1}{m}$ is an open condition with respect to $\norm{\cdot}_{2,K}$ as desired.  Thus, $G_m$ is open with respect to $\norm{\cdot}_{2,K}$ and hence \textit{a fortiori} with respect to $\norm{\cdot}$.
		
		Next, we claim that $G_m$ is dense in $A$ with respect to $\norm{\cdot}$.  Fix $a \in \cM_{\mathrm{s.a.}}$ and $\varepsilon \in (0,1]$.  Consider the free product bundle $(\cM,K) * (L^\infty[0,1],\leb)$.  Let $x$ denote the canonical generator of $L^\infty[0,1]$ (the identity function).  By Theorem \ref{thm: atomless free convolution}, the measure $\mu_{a+ \varepsilon x}^{\tau * \leb}$ is atomless for all $\tau \in K$.  Therefore, by Lemma \ref{lem: atomless}, there exists $f \in C_0(\C;[0,1])$ such that $f(0) = 1$ and
		\begin{equation} \label{eq: application of atomless free}
			\sup_{t \in \R} \sup_{\tau \in K} \tau * \leb(f(a + \varepsilon x - t)) < \frac{1}{4m}.
		\end{equation}
		Next, we will apply selflessness to replace $x \in L^\infty[0,1]$ with some approximating element $x'$ from $\cM$.  The only subtlety is to make sure that the approximation works uniformly for $t \in \R$.  To this end, we assume without loss of generality that $f$ is supported in the unit disk.  Let $R = \norm{a} + 1$.  Then for any self-adjoint $y\in \cM *_\mathrm{u} C[0,1]$ with $\norm{y} \leq 1$, we have $\norm{a + \varepsilon y} \leq R$, and so $\tau * \leb(f(a + \varepsilon y - t)) = 0$ when $|t| > R + 1$.  Moreover, by Lemma \ref{lem: uniform continuity of functional calculus}, there exists $\delta > 0$, depending only on $f$, such that
		\begin{multline} \label{eq: continuity of shift}
			|t - t'| < \delta \implies \\
			\sup_{\tau \in K} |\tau * \leb(f(a + \varepsilon y - t)) - \tau * \leb(f(a + \varepsilon y - t'))| \leq \norm{f(a + \varepsilon y - t) - f(a + \varepsilon y - t')}_{2,K*\leb} < \frac{1}{4m}.
		\end{multline}
		Let $F$ be a finite set of points which are $\delta$-dense in $[-(R+1),R+1]$.  By selflessless, in particular by applying Corollary \ref{cor: original defn, lebesgue} \ref{item: original definition, lebesgue} for each $f = f(a +\varepsilon x -t)$, $t\in F$, and taking $x'=x^{(i)}$ for sufficiently large $i \in I$, there exists $x' \in \cM$ a positive contraction such that
		\begin{equation}
			\max_{t \in F} \sup_{\tau \in K} |\tau (f(a + \varepsilon x' - t)) - \tau * \leb(f(a + \varepsilon x - t))| < \frac{1}{3m}.
		\end{equation}
		Hence, applying \eqref{eq: continuity of shift} with $y = x$ and $y = x'$ and using the triangle inequality,
		\begin{equation}
			\sup_{t \in [-(R+1),R+1]} |\tau (f(a + \varepsilon x' - t)) - \tau * \leb(f(a + \varepsilon x - t))| < \frac{3}{4m}.
		\end{equation}
		This also applies with $|t| > R+1$ because then the quantity inside the supremum is zero.  Then by \eqref{eq: application of atomless free} and the triangle inequality,
		\begin{equation}
			\sup_{t \in \R} \tau (f(a + \varepsilon x' - t)) < \frac{1}{m},
		\end{equation}
		hence $a + \varepsilon x' \in G_m$, as desired.  Thus, $G_m$ is dense in $\norm{\cdot}$ as desired, as so also dense in $\norm{\cdot}_{2,K}$.  Applying the Baire category theorem concludes the proof.
		
		For the unitary case, the argument is the same with the following modifications:
		\begin{itemize}
			\item We replace the self-adjoint $a$ with a unitary $a$.
			\item We replace $\sup_{t \in \R}$ with $\sup_{t \in S^1}$ where $S^1$ is the unit circle.
			\item We replace $a + \varepsilon x$ with $a e^{i\varepsilon x}$ where $x$ is again the canonical generator of $L^\infty[0,1]$ freely independent of $\cM$.
			\item We replace Theorem \ref{thm: atomless free convolution} with Theorem \ref{thm: atomless free convolution 2}.
			\item We omit the argument about the spectrum being contained in $[-(R+1),R+1]$ that was used in the real case, since the unit circle is already compact.
		\end{itemize}
	\end{proof}
	
	\begin{proof}[Proof of Theorem \ref{thm: RR0 and FU}]
		Let $a \in \cM$ be self-adjoint (resp. unitary), and let $\varepsilon > 0$.  By Proposition \ref{prop: generic equicontinuous distribution}, there exists a self-adjoint (resp. unitary) $b$ with $\norm{a - b} < \varepsilon/2$ such that $\mu_b^\tau$ is atomless for all $\tau \in K$.  By Lemma \ref{lem: spectral projections atomless}, there exists a self-adjoint (resp. unitary) $c$ with finite spectrum, such that $\norm{b - c}< \varepsilon / 2$, hence $\norm{a - c} < \varepsilon$.
	\end{proof}
	
	We end this section by showing that approximately constant projections exist in selfless $\mathrm{W}^*$-bundles. This will be one of the components needed to establish the classification of projections in Section \ref{sec: comparison of proj}.
	
	\begin{proposition}\label{prop approx constant projections}
		Let $(\cM,K)$ be a selfless $\mathrm{W}^*$-bundle. Then for any $t\in [0,1]$ and $\varepsilon>0$, there exists a projection $p\in\cM$ with $t\leq \tau(p)\leq t+\varepsilon$ for all $\tau\in K$.    
	\end{proposition}
	\begin{proof}
		Fix $t \in [0,1]$ and $\varepsilon > 0$.  In the case that $t = 1$, simply take $p = 1$.  So without loss of generality assume $t + \varepsilon \leq 1$.  Let $x$ be the canonical generator of $L^\infty[0,1]$ and let $x^{(i)}$ be approximations for it as in the condition for selflessness given in Corollary \ref{cor: original defn, lebesgue}\ref{item: original definition, lebesgue}.  Fix continuous functions $g$ and $h$ such that
		\begin{equation}
			\mathbbm{1}_{[0,t]} \leq g \leq \mathbbm{1}_{[0,t+\tfrac{1}{2} \varepsilon]} \leq h \leq \mathbbm{1}_{[0,t+\varepsilon]}
		\end{equation}
		and
		\begin{equation}
			t + \tfrac{1}{4} \varepsilon < \int_0^1 g < t + \tfrac{1}{2} \varepsilon < \int_0^1 h < t + \tfrac{3}{4} \varepsilon.
		\end{equation}
		Since $\int_0^1 g = \sigma(g(x))$ and $\int_0^1 h = \sigma(h(x))$, there exists some $i$ such that
		\begin{equation}
			\forall \tau \in K, \quad t + \tfrac{1}{4} \varepsilon < \tau(g(x^{(i)})) < t + \tfrac{1}{2} \varepsilon < \tau(h(x^{(i)})) < t + \tfrac{3}{4} \varepsilon.
		\end{equation}
		By Proposition \ref{prop: generic equicontinuous distribution} and the continuity of $C_0(\R)$ functional calculus, there exists some $z$ with equicontinuous spectral distribution which is also close enough to $x^{(i)}$ so that $\norm{g(x^{(i)}) - g(z)} < \varepsilon / 4$ and $\norm{h(x^{(i)}) - h(z)} < \varepsilon /4$.  Thus, $p = \mathbbm{1}_{[0,t + \tfrac{1}{2} \varepsilon]}(z) \in A$ and we have for all $\tau \in K$,
		\begin{equation}
			t + \tfrac{1}{4} \varepsilon - \tfrac{1}{4} \varepsilon \leq \tau(g(z)) \leq \tau(p) \leq \tau(h(z)) \leq t + \tfrac{3}{4} \varepsilon + \tfrac{1}{4} \varepsilon.
		\end{equation}
		Hence, $t \leq \tau(p) \leq t + \varepsilon$ for all $\tau \in K$.
		
	\end{proof}
	\begin{remark}
		In light of Theorem \ref{thm: RR0 and FU}, it is natural to ask whether every normal element can be approximated by one with discrete spectrum.  Our proof does not immediately apply the general normal elements for two reasons:
		\begin{enumerate}[(i)]
			\item The spectrum of a normal element $a$ may not be one-dimensional, and it would be harder to show that the boundary of a general set has measure zero.
			\item It is unclear how to make a free perturbation of $a$ so that the resulting operator is still normal.  For instance, the perturbation by adding a freely independent circular element, which we will use in the next section, always produces non-normal operators.
		\end{enumerate}
	\end{remark}
	
	\section{Stable rank one}\label{sec: sr1}
	
	This section concerns the density of invertible elements 
	in selfless $\mathrm{W}^*$-bundles, i.e. stable rank one. Rather than using freeness to approximate \emph{certain} elements with an entirely atomless spectral distribution, allowing us to take spectral projections, the crucial use of freeness in this section (and in Section \ref{sec: comparison of proj}) is to instead approximate \emph{any} element by one for which $a^*a$ has a distribution which atomless only at $\{0\}$ (Proposition \ref{prop: circular perturbation injective}), which will then permit us to take a polar decomposition (Lemmas \ref{lem: polar decomposition} and \ref{lem: polar decomposition 2}). One then appeals to the standard observation that if $a$ can be written as $u|a|$ where $u$ is unitary, then $a$ can be approximated by invertible elements. We will prove the following theorem, which appears as Theorem \ref{thm: trivial K1}(ii) in the introduction.
	
	\begin{theorem} \label{thm: SR1}
		Let $(\cM,K)$ be a selfless $\mathrm{II}_1$-factor bundle.  Then $\cM$ has stable rank one, meaning that invertible elements in dense in $\cM$ with respect to operator norm.
	\end{theorem}
	
	The proof is divided into three parts.  In Section \ref{subsec: polar decomposition}, we characterise when the polar decomposition of some $a \in \cM$ exists in the $\mathrm{W}^*$-bundle $\cM$.  In particular, we show that if $\mu_{a^*a}^\tau(\{0\}) = 0$ for all $\tau \in K$, then $a$ admits a unitary polar decomposition in $\cM$.  In Section \ref{subsec: free circular perturbation}, we recall the free probability ingredient that we need for the argument, showing that adding a free circular element to any given $a$ will produce something with trivial kernel.  In Section \ref{subsec: SR1 proof}, we use selflessness with the previous facts to show that elements with trivial kernel form a dense $G_\delta$ set.
	
	\subsection{Polar decomposition in $\mathrm{W}^*$-bundles} \label{subsec: polar decomposition}
	
	The following lemma characterises when $a \in \cM$ has a polar decomposition in $\cM$.  Although Section \ref{subsec: SR1 proof} will focus on the case where $a$ has trivial kernel, we will need the more general statement on polar decomposition later in Section \ref{subsec: MvN subequivalence} for the classification of projections, and besides, we believe it has general interest for the study of $\mathrm{W}^*$-bundles.
	
	\begin{lemma} \label{lem: polar decomposition}
		Let $a$ be an element in a $\mathrm{W}^*$-bundle $(\cM,K)$.  The following are equivalent:
		\begin{enumerate}[(i)]
			\item There exists a partial isometry $v \in \cM$ such that $a = v|a|$ and $\pi_\tau(v^*v) = 1 - \mathbbm{1}_{\{0\}}(\pi_\tau(a^*a))$ for all $\tau \in K$.
			\item The function $\tau \mapsto \tau(\mathbbm{1}_{\{0\}}(\pi_\tau(a^*a)))$ is continuous on $K$.
			\item There exists a continuous $\varphi: K \to [0,1]$ such that for every $\varepsilon > 0$, there exists $f \in C([0,\infty); [0,1])$ with $\mathbbm{1}_{\{0\}} \leq f \leq \mathbbm{1}_{[0,\varepsilon]}$ and
			\begin{equation}
				\varphi(\tau) \leq \tau(f(a^*a)) \leq \varphi(\tau) + \varepsilon \text{ for all } \tau \in K.
			\end{equation}
		\end{enumerate}
		Moreover, the only function $\varphi$ for which condition (iii) can hold is $\varphi(\tau)=\tau\big(\mathbbm{1}_{\{0\}}(\pi_\tau(a^*a))\big)$.
	\end{lemma}
	
	\begin{proof}
		\emph{(i) $\Rightarrow$ (ii):} This is immediate since $\tau(\mathbbm{1}_{\{0\}}(\pi_\tau(a^*a))) = 1 - \tau(v^*v)$, which is continuous on $K$.
		
		\emph{(ii) $\Rightarrow$ (iii):}  For $\tau \in K$, let $\varphi(\tau) = \tau(\mathbbm{1}_{\{0\}}(\pi_\tau(a^*a))$, which is continuous by assumption.  Let $R \geq \norm{a^*a}$.  Choose a sequence of functions $f_k \in C([0,R],[0,1])$ such that $f_{k+1} \leq f_k$ and $\lim_{k \to \infty} f_k = \mathbbm{1}_{\{0\}}$ pointwise, and let $\varphi_k(\tau) = \tau(f_k(a^*a))$.  We also have that $\varphi_k$ is continuous and $\varphi_{k+1} \leq \varphi_k$.  Let $\mu_{a^*a}^\tau$ be the spectral measure of $a^*a$ with respect to $\tau$.  Using the dominated convergence theorem, $f_k \to \mathbbm{1}_{\{0\}}$ in $L^2(\mu_{a^*a}^\tau)$, and hence $\varphi_k(\tau) \to \varphi(\tau)$.  As in the previous proof, since the sequence is decreasing, the limit is continuous, and the domain is compact, the convergence is automatically uniform by compactness.  Hence, for any $\varepsilon > 0$, there exists $k$ such that
		\begin{equation}
			\varphi(\tau) \leq \tau(f_k(a^*a)) \leq \varphi(\tau) + \varepsilon
		\end{equation}
		as desired.
		
		\emph{(iii) $\Rightarrow$ (i):}  Let $\varphi$ be as in (ii).  Choose $\varepsilon_k$ and $f_k$ inductively as follows.  Let $\varepsilon_0 = 1$ and $f_0(t) = (1 - t)^+$.  Once $f_{k-1}$ and $\varepsilon_{k-1}$ have been chosen, let $\delta_k = \min(\varepsilon_{k-1}, 1/k)$, and let $g_k$ be given such that $\mathbbm{1}_{\{0\}} \leq g_k \leq \mathbbm{1}_{[0,\delta_k]}$ and
		\begin{equation}
			\varphi(\tau) \leq \tau(g_k(a^*a)) \leq \varphi(\tau) + \delta_k.
		\end{equation}
		Let $f_{k} = \min(1, (1 + 1/k) g_{k})$, so that $f_k$ is identically $1$ in a neighbourhood of $0$.  Thus, there exists $\varepsilon_{k} \in (0,\delta_{k}]$ such that $\mathbbm{1}_{[0,\varepsilon_{k}]} \leq f_k \leq \mathbbm{1}_{[0,\delta_{k}]} \leq \mathbbm{1}_{[0,\varepsilon_{k-1}]}$.  We also have for $\tau \in K$ that
		\begin{equation}\begin{split}
				\varphi(\tau) \leq \tau(g_k(a^*a)) \leq \tau(f_k(a^*a)) &\leq \left(1 + \frac{1}{k} \right) \tau(g_k(a^*a)) \\
				&\leq \left(1 + \frac{1}{k} \right) (\varphi(\tau) + \delta_{k}) \\
				&\leq \varphi(\tau) + \frac{1}{k} + \left(1 + \frac{1}{k} \right) \frac{1}{k} \\
				&= \varphi(\tau) + \frac{1}{k} + \frac{1}{k^2}.
		\end{split}\end{equation}
		Note that by construction $f_k \geq \mathbbm{1}_{[0,\varepsilon_k]} \geq f_{k+1}$.  Let $\varphi_k(\tau) = \tau(f_k(a^*a))$ so that $\varphi_k \geq \varphi_{k+1}$ and $\varphi_k$ converges uniformly to $\varphi$ as $k \to \infty$.
		
		Now let $h_k(t) = (1 - f_k(t))^{1/2}t^{-1/2}$ which is well-defined at $0$ since $1 - f_k$ vanishes in a neighbourhood of $0$.  Let $v_k = a h_k(a^*a)$.  For $k \leq \ell$, observe that
		\begin{equation}
			(h_\ell(t) - h_k(t))^2 t = [(1 - f_\ell(t))^{1/2} - (1 - f_k(t))^{1/2}]^2 \leq (1 -f_\ell(t)) - (1 - f_k(t)) = f_k(t) - f_\ell(t),
		\end{equation}
		where the last the line follows from the fact that $|\sqrt{a} - \sqrt{y}| \leq \sqrt{|a-y|}$ for $a, y \in [0,\infty)$.  Therefore, for $k \leq \ell$,
		\begin{equation}\begin{split}
				\tau(|v_\ell - v_k|^2) &= \tau((h_\ell - h_k)(a^*a) a^*a (h_\ell - h_k)(a^*a)) \\
				&\leq \tau(f_k(a^*a) - f_\ell(a^*a)) \\
				&= \varphi_k(\tau) - \varphi_\ell(\tau) \\
				&\leq \norm{\varphi_k - \varphi_\ell}_{C(K)}.
		\end{split}\end{equation}
		Thus $\norm{v_\ell - v_k}_{2,K} < \norm{\varphi_k - \varphi_\ell}_{C(K)}^{1/2}$,and so $(v_k)_{k \in \N}$ is Cauchy in $\norm{\cdot}_{2,K}$ and by tracial completeness $v_k$ converges in $\norm{\cdot}_{2,K}$ to some element $v \in \cM$.
		
		We claim that $a = v|a|$.  Consider
		\begin{equation}
			a - v_k|a| = a - a h_k(a^*a) |a| = a(1 - h_k(a^*a)(a^*a)^{1/2}) = a f_k(a^*a).
		\end{equation}
		For each $\tau \in K$, we have $f_k \to \mathbbm{1}_{\{0\}}$ in $L^2(\mu_{a^*a}^\tau)$, and hence
		\begin{equation}\begin{split}
				\pi_\tau(a - v|a|) &= \lim_{k \to \infty} \pi_\tau(a - v_k|a|) \\
				&= \lim_{k \to \infty} \pi_\tau(a) \pi_\tau(f_k(a^*a)) \\
				&= \pi_\tau(a) \mathbbm{1}_{\{0\}}(\pi_\tau(a^*a))) \\
				&= 0.
		\end{split}\end{equation}
		Since this hold for all $\tau$, we have $a - v|a| = 0$.  For the last claim, note that by construction,
		\begin{equation}
			v_k^* v_k = h_k(a^*a) a^*a h_k(a^*a) = 1 - f_k(a^*a).
		\end{equation}
		For each $\tau \in K$, we have the following limit in $L^2(M,\tau)$:
		\begin{equation}
			\pi_\tau(v^*v) = \lim_{k \to \infty} \pi_\tau(v_k^*v_k) = 1 - \lim_{k \to \infty} f_k(\pi_\tau(a^*a)) = 1 - \mathbbm{1}_{\{0\}}(\pi_\tau(a^*a)),
		\end{equation}
		where the last line follows because $f_k \to \mathbbm{1}_{\{0\}}$ in $L^2(\mu_{a^*a}^\tau)$.
		
		The ``moreover'' claim is clear from the proof.
	\end{proof}

	For convenience, we first explicitly state the case of Lemma \ref{lem: polar decomposition} where $\varphi(\tau) = \tau(\mathbbm{1}_{\{0\}}(a^*a)) = 0$.  The proof is immediate from Lemma \ref{lem: polar decomposition}.
	
	\begin{lemma} \label{lem: polar decomposition 2}
		Let $(\cM,K)$ be a $\mathrm{W}^*$-bundle and $a \in \cM$.  The following are equivalent:
		\begin{enumerate}[(i)]
			\item $\mu_{a^*a}^\tau(\{0\}) = 0$ for all $\tau \in K$.
			\item For every $\varepsilon > 0$, there exists $f \in C([0,\infty),[0,1])$ such that $\mathbbm{1}_{\{0\}} \leq f \leq \mathbbm{1}_{[0,\varepsilon]}$ and
			\begin{equation}
				\sup_{\tau \in K} \tau(f(a^*a)) \leq \varepsilon.
			\end{equation}
		\end{enumerate}
		Moreover, in this case, there exists a unitary $u$ such that $a = u|a|$.
	\end{lemma}
	
	\begin{remark}
		Lemmas \ref{lem: polar decomposition} and \ref{lem: polar decomposition 2} also adapt to the setting of tracially complete $\mathrm{C}^*$-algebras.  We replace the compact set $K$ associated to the $\mathrm{W}^*$-bundle with the compact convex set $X$ of traces for the tracially complete $\mathrm{C}^*$-algebra.  Because compactness was essential to the proofs, we do not want to replace $K$ or $X$ in the proof with only the extreme boundary $\partial_e X$, which is not necessarily compact.  However, we point out that if the hypothesis $\mu_{a^*a}^\tau(\{0\}) = 0$ holds for all $\tau \in \partial_e X$, then it automatically holds for all $\tau \in X$.  This is because every element $\tau \in X$ of a Choquet simplex can be expressed as the barycentre of a probability measure on $\partial_e X$ (this is Choquet's Theorem, cf. the Choquet-Bishop-de Leeuw Theorem), and the property that $\mu_{a^*a}^\tau(\{0\}) = 0$ is affine.
	\end{remark}
	
	\subsection{Perturbation by freely independent circular elements} \label{subsec: free circular perturbation}
	
	The free probability ingredient we use here is a perturbation by a free circular element.  Here we recall the following terminology:
	\begin{itemize}
		\item In a tracial von Neumann algebra $(M,\tau)$, a \emph{standard semicircular operator} is a self-adjoint element $x$ with $d\mu_x^\tau(t) = (1/2\pi) \mathbbm{1}_{[-2,2]}(t) \sqrt{4 - t^2}\,dt$.
		\item A \emph{standard circular element} is an operator $(x + iy)/2$ where $x$ and $y$ are freely independent standard circular elements.
	\end{itemize}
	The claim we need to analyse the $\mathrm{II}_1$-factor bundle is the following:
	
	\begin{proposition} \label{prop: circular perturbation injective}
		Let $a$ be an element in a tracial von Neumann algebra, let $c$ be a  standard circular element freely independent from $a$, and let $t > 0$.  Then $a + t^{1/2} c$ has trivial kernel.
	\end{proposition}
	
	There are likely multiple ways to prove this, but we will deduce it from recent results on the Brown measure of circular perturbations \cite[Theorem 1.3]{BYZ2024}.  The \emph{Brown measure} is defined as follows.  For a tracial von Neumann algebra $(M,\tau)$ and $a \in M$, define
	\begin{equation}\begin{split}
			L(a) &= \int_{[0,\infty)} \log t\,d\mu_{|a|}^\tau(t) \in [-\infty,\infty); \\
			\Delta(a) &= \exp(L(a)).
	\end{split}\end{equation}
	Here $L$ is known as the \emph{log-determinant} function, and $\Delta$ is known as the \emph{Fuglede--Kadison determinant} (see \cite{FugledeKadisonDetermimant}).  For $\lambda \in \C$, the function $\lambda \mapsto L(a - \lambda)$ is subharmonic on $\C$ and harmonic on $\C \setminus \Spec(a)$.  The distributional Laplacian of $(1/2\pi) L(a - \lambda)$ is a probability measure on $\C$ called the \emph{Brown measure of $a$}, which we will denote by $\mu_{a}^{\operatorname{Brown}}$.
	
	Our next goal is to show that if $a$ has a non-trivial kernel, then the Brown measure has an atom at $0$.  Hence, we recall the following argument from \cite[p.\ 350]{HaagerupLarsen2000}.
	
	\begin{lemma} \label{lem: triangular determinant}
		Let $(M,\tau)$ be a tracial von Neumann algebra.  Let $p$ be a projection in $M$ that is neither $0$ nor $1$, and let $q = 1-p$.  Let $pMp$ be the corner of $M$ equipped with the trace $\tau_p(pxp) = \tau(pxp) / \tau(p)$.  Let $L_M$, $L_{pMp}$, and $L_{qMq}$ be the log-determinant functions associated to these respective tracial von Neumann algebras.  Let $a \in M$ be such that $qap = 0$.  Then
		\begin{equation}
			L_M(a) = \tau(p) L_{pMp}(pap) + \tau(q) L_{qMq}(qaq).
		\end{equation}
	\end{lemma}
	
	\begin{proof}
		First, note that $qap = 0$ means that $a$ is ``block triangular'' with respect to the decomposition $(p,q)$.  In particular, $a$ is invertible if and only if $pap$ and $qaq$ are invertible, and so $pap + qaq$ is invertible.  For $\lambda \in \C \setminus \{0\}$, let $s_\lambda = \lambda p + \lambda^{-1} q$.  Then
		\begin{equation}\begin{split}
				s_\lambda a s_\lambda^{-1} &= [\lambda p + \lambda^{-1} q][pap + paq + qaq][\lambda^{-1} p + \lambda q] \\
				&= pap + \lambda^2 paq + qaq.
		\end{split}\end{equation}
		Now we apply the multiplicative property of $\Delta$ from \cite[Theorem 1 (1$^\circ$)]{FugledeKadisonDetermimant}, which applies even in the non-invertible case by page 529:
		\begin{equation}
			\Delta_M(a) = \Delta_M(s_\lambda a s_\lambda^{-1}) = \Delta_M(pap + qaq + \lambda^2 paq).
		\end{equation}
		Then using \cite[Lemma 5 (3$^\circ$)]{FugledeKadisonDetermimant},
		\begin{equation}
			\Delta_M(pap + qaq) \geq \limsup_{\lambda \to 0} \Delta_M(pap + qaq + \lambda^2 paq) = \Delta_M(a),
		\end{equation}
		and equality holds in the invertible case by \cite[Theorem 1 (3$^\circ$)]{FugledeKadisonDetermimant}.  Therefore,
		\begin{equation}
			L_M(a) \leq L_M(pap + qaq) = \tau(p) L_{pMp}(pap) + \tau(q) L_{qMq}(qaq),
		\end{equation}
		where the last equality follows because $\log |\cdot|$ distributing over direct sums; and furthermore, the inequality is an equality in the invertible case.

		It remains to prove that $L_M(a) \geq L_{pMp}(pap) + \tau(q) L_{qMq}(qaq)$ in the non-invertible case.  Consider a polar decomposition of $pap$ as a product $ub$ where $u$ is unitary in $pMp$ and $b$ is positive in $pMp$, and take invertible elements $b_n \geq b_{n+1}$ converging in operator norm to $b$.  Thus, by \cite[Lemma 5]{FugledeKadisonDetermimant},
		\begin{equation}
			L_{pMp}(ub_n) = L_{pMp}(b_n) \to L_{pMp}(ub) = L_{pMp}(pap).
		\end{equation}
		Similarly, write $qaq = vc$ where $v$ is unitary in $qMq$ and $c$ is positive, and take invertible $c_n \geq c_{n+1}$ converging to $c$.  Let
		\begin{equation}
			a_n = ub_n + vc_n + qap,
		\end{equation}
		so that $a_n$ is invertible and $a_n \to a$ in operator norm.  We thus have by \cite[Lemma 5 (3$^\circ$)]{FugledeKadisonDetermimant} and by the equality we already proved in the invertible case applied to $a_n$,
		\begin{equation}\begin{split}
				L_M(a) &\geq \limsup_{n \to \infty} L_M(a_n) \\
				&= \limsup_{n \to \infty} \left( \tau(p) L_{pMp}(b_n) + \tau(q) L_{qMq}(c_n) \right) \\
				&= \tau(p) L_{pMp}(pap) + \tau(q) L_{qMq}(qaq).
		\end{split}\end{equation}
	\end{proof}
	
	\begin{corollary}[{Cf. \cite[p.\ 350]{HaagerupLarsen2000}}] \label{cor: triangular Brown measure}
		Consider the same setup as Lemma \ref{lem: triangular determinant}, so in particular, $q = 1-p$ and $qap = 0$.  Then
		\begin{equation}
			\mu_{a}^{\operatorname{Brown}} = \tau(p) \, \mu_{pap}^{\operatorname{Brown}} + \tau(q) \, \mu_{qaq}^{\operatorname{Brown}},
		\end{equation}
		where the Brown measures are computed in $M$, $pMp$, and $qMq$ respectively.
	\end{corollary}
	
	\begin{proof}
		For $\lambda \in \C$, we have $q(a - \lambda)p = 0$.  Hence, by Lemma \ref{lem: triangular determinant},
		\begin{equation}
			L_M(a-\lambda) = \tau(p) L_{pMp}(pap - \lambda p) + \tau(q) L_{qMq}(qaq - \lambda q).
		\end{equation}
		Applying $(1/2\pi)$ times the distributional Laplacian to both sides yields the asserted result.
	\end{proof}
	
	\begin{corollary} \label{cor: kernel Brown measure}
		Let $a$ be an element of a tracial von Neumann algebra $(M,\tau)$, and let $p$ be a projection such that $ap = 0$.  Then $\mu_a^{\operatorname{Brown}}(\{0\}) \geq \tau(p)$.
	\end{corollary}
	
	\begin{proof}
		Let $q = 1-p$.  Then $qap = 0$ and $pap = 0$, so by Corollary \ref{cor: triangular Brown measure},
		\begin{equation}
			\mu_{a}^{\operatorname{Brown}} = \tau(p) \mu_{pap}^{\operatorname{Brown}} + \tau(q) \mu_{qaq}^{\operatorname{Brown}} = \tau(p) \delta_0 + \tau(q) \mu_{qaq}^{\operatorname{Brown}}.
		\end{equation}
		Hence, $\mu_a^{\operatorname{Brown}}(\{0\}) \geq \tau(p) \delta_0(\{0\}) = \tau(p)$ as desired.
	\end{proof}
	
	We next recall the following result of Belinschi--Yin--Zhong.
	
	\begin{theorem}[{\cite[Theorem 1.3]{BYZ2024}}] \label{thm: Brown measure of circular perturbation}
		Let $a$ be an element in a tracial von Neumann algebra and let $c$ be a standard circular element.  Then the Brown measure of $a + t^{1/2} c$ is absolutely continuous with respect to Lebesgue measure and the density is bounded by $1/\pi t$.
	\end{theorem}
	
	Proposition \ref{prop: circular perturbation injective} is now immediate; Theorem \ref{thm: Brown measure of circular perturbation} implies that the Brown measure of $a + t^{1/2} c$ is, in particular, non-atomic, and hence by Corollary \ref{cor: kernel Brown measure}, $a + t^{1/2} c$ cannot have any kernel.
	
	\subsection{Trivial kernel via approximate freeness} \label{subsec: SR1 proof}
	
	We next apply this to selfless $\mathrm{W}^*$-bundles.
	
	We note the following is a special case of Proposition \ref{prop: characterisations of selflessness}(iv) with $|J| = 2$ and $[\alpha_1,\beta_1] = [\alpha_2,\beta_2] = [-1,1]$ and $\mu_1 = \mu_2$ the semicircular measure on $[-1,1]$, re-expressed in terms of the circular element $x + iy$ given by the two semicircular generators $x$ and $y$.
	
	\begin{lemma} \label{lem: existence of independent circular element}
		Let $(\cM,K)$ be a selfless $\mathrm{W}^*$-bundle.  Let $C = C[-1,1] *_u C[-1,1]$ with canonical generators $x$ and $y$, and let $\gamma \in T(C)$ be the tracial state under which $c = x + iy$ is a standard circular element.  For $c' \in \cM$ with real and imaginary parts bounded by $1$, let $\theta_{c'}: \cM *_\mathrm{u} C \to A$ be the map that is the identity on $A$ and sends $c'$ to $c$.  Then there exist $c^{(i)} \in \cM$ with real and imaginary parts bounded by $1$, such that for all $f \in \cM *_\mathrm{u} C$, we have
		\begin{equation}
			\lim_{i \to \omega} \sup_{\tau \in K} |\tau \circ \theta_{c^{(i)}}(f) - (\tau * \gamma)(f)| = 0.
		\end{equation}
	\end{lemma}
		
	\begin{proposition}\label{prop: unif triv kernel generic}
		Let $(\cM,K)$ be a selfless $\mathrm{W}^*$-bundle.  Let $G$ be the set of elements $a \in \cM$ such that $\mu_{a^*a}^\tau(\{0\}) = 0$ for all $\tau \in K$.  Then $G$ is a dense $G_\delta$ set in $\cM$ with respect to $\norm{\cdot}_{2,K}$ and $\norm{\cdot}$.
	\end{proposition}
	
	\begin{proof}
		For each $m\in\N$, define $G_m$ to be the set of elements $a\in \cM$ such that there exists some $f \in C([0,\infty),[0,1])$ with $\mathbbm{1}_{\{0\}} \leq f \leq \mathbbm{1}_{[0,1/m]}$ such that
		\begin{equation}
			\sup_{\tau \in K} \tau\big(f(a^*a)\big) < \frac{1}{m}.
		\end{equation}
		By Lemma \ref{lem: polar decomposition 2}, we have $G=\bigcap_{m\in\N}G_m$. 
		
		Firstly, we claim that each $G_m$ is open with respect to $\|\cdot\|_{2,K}$, and thus also open with respect to $\|\cdot\|$.  Fix $a\in G_m$ and corresponding $f \in C([0,\infty),[0,1])$ with  $f(0) = 1$ such that the above inequality holds. In particular, there is $\varepsilon>0$ such that 
		\begin{equation}
			\sup_{\tau\in K}\tau \big(f(a^*a)\big)+\varepsilon <\frac{1}{m}.
		\end{equation}
		By Lemma \ref{lem: uniform continuity of functional calculus}, there exists $\delta>0$ such that for all $b\in \cM$,
		\begin{equation}
			\norm{a^*a - b^*b}_{1,K} < \delta \implies \sup_{\tau \in K} |\tau(f(a^*a)) - \tau(f(b^*b))| \leq \norm{f(a^*a) - f(b^*b)}_{2,K} < \varepsilon.
		\end{equation}
		We then note that
		\begin{equation}\begin{split}
				\norm{a^*a - b^*b}_{1,K} &\leq \norm{(a - b)^*a}_{1,K} + \norm{b^*(a - b)}_{1,K} \\
				&\leq \norm{a - b}_{2,K} \norm{a}_{2,K} + \norm{b}_{2,K} \norm{a - b}_{2,K} \\
				&\leq \norm{a - b}_{2,K} (2 \norm{a}_{2,K} + \norm{a - b}_{2,K}).
		\end{split}\end{equation}
		Therefore, there exists $\delta'>0$ such that $\|a-b\|_{2,K}<\delta'$ implies that $\sup_{\tau\in K}|\tau(a^*a - b^*b)|<\delta$, and thus also that $\sup_{\tau\in K}|\tau(f(a^*a) - f(b^*b))|<\varepsilon$, meaning $b\in G_m$ as required.    
		
		Secondly, we claim  that each $G_m$ is dense in $\cM$ with respect to $\|\cdot\|$, and thus also with respect to $\|\cdot\|_{2,K}$. Fix $a\in \cM$ and $\varepsilon>0$. Let $(C,\gamma)$ be the tracial von Neumann algebra generated by a free circular element, and consider the free product $\mathrm{W}^*$-bundle $(\cM,K) * (C,\gamma)$.  By Proposition \ref{prop: circular perturbation injective}, for each fixed $\tau \in K$, the spectral distribution $\mu_{|a+\varepsilon c|^2}^{\tau * \gamma}$ has no atom at zero.  Thus, by Lemma \ref{lem: polar decomposition 2}, for each $m > 0$, there exists $f \in C([0,\infty),[0,1])$ such that $\mathbbm{1}_{\{0\}} \leq f \leq \mathbbm{1}_{[0,1/m]}$ and
		\begin{equation}
			\sup_{\tau \in K} \tau * \gamma(f(|a+\varepsilon c|^2)) \leq \frac{1}{m}.
		\end{equation}
		By Lemma \ref{lem: existence of independent circular element}, there exist $(c^{(i)})_{i\in I}\subseteq \cM$ with $\norm{c^{(i)}} \leq 2$ such that
		\begin{equation}
			\lim_{i \to \omega}\sup_{\tau \in K} |\tau \big(f(|a+\varepsilon c^{(i)}|^2)\big) - (\tau * \gamma)\big(f(|a + \varepsilon c|)\big)| = 0.
		\end{equation}
		Therefore, taking sufficiently large $i\in I$, we obtain a contraction $c^{(i)}\in A$ such that
		\begin{equation}
			\sup_{\tau \in K} \tau \big(f(|a+\varepsilon c^{(i)}|^2\big) < \frac{1}{m},
		\end{equation}
		meaning that $a+\varepsilon c^{(i)} \in G_m$, as required.
	\end{proof}

	\begin{proof}[Proof of Theorem \ref{thm: SR1}]
		If $a\in \cM$ satisfies $\mu_{a^*a}^\tau(\{0\}) = 0$ for all $\tau \in K$, then by Lemma \ref{lem: polar decomposition 2}, there is a unitary $u$ such that $a=u|a|$, and so we may approximate $a$ in operator norm by the invertible elements $u(|a|+\varepsilon)$. Thus invertible are dense within the set of elements with uniformly trivial kernel. But by Proposition \ref{prop: unif triv kernel generic}, the elements with uniformly trivial kernel are dense in $\cM$ with respect to operator norm, and thus so is the set of invertible elements.
	\end{proof}
	
	\section{Classification of projections} \label{sec: comparison of proj}
	
	The goal of this section is to prove that selfless $\mathrm{W}^*$-bundles have classification of projections, which we recall to be defined as follows.

	
	

	

	\begin{definition}
		A $\mathrm{W}^*$-bundle $(\cM,K)$ has \emph{classification of projections} if
		\begin{enumerate}[(i)]
			\item it has \emph{existence of projections}: for every $\varphi \in C(K,[0,1])$ there exists a projection $p \in \cM$ with $\tau(p) = \varphi(\tau)$ for $\tau \in K$; and
			\item it has \emph{comparison of projections}: for projections $p,q\in\cM$ with $\tau(p) \leq \tau(q)$ for all $\tau \in K$,  there exists a partial isometry $v \in \cM$ with $vv^* = p$ and $v^*v \leq q$.
		\end{enumerate}
	\end{definition}
	
	After a reformulation of the definition in Section \ref{subsec: classification alternate}, the existence half of this property for a selfless bundle is already covered by Proposition \ref{prop approx constant projections} and Theorem \ref{thm: RR0 and FU}. Section $\ref{subsec: MvN subequivalence}$ is then focused on showing comparison of projections. As in Section \ref{sec: sr1}, our approach will be to take an appropriate polar decomposition, in this case the decomposition of $qp$ for two projections $p$ and $q$ we wish to compare, which will be possible provided the corresponding spectral distribution is well-behaved at $\{0\}$ (Lemma \ref{lem: polar decomposition} and Lemma \ref{genpos:summary}). The specific behaviour we will require here is that $p$ and $1-q$ are in \emph{general position}, which is again a spectral property that will be accessible to us thanks to selflessness (Proposition \ref{Prop:L3generalposition}). We prove the following result, which appears as Theorem \ref{thm: RR0 and classification}(ii) in the introduction. Theorem \ref{Intro:ThmA} then follows as a special case by taking the bundle to be trivial and thus selfless by Proposition \ref{prop: trivial implies selfless}.
	
	\begin{theorem} \label{thm: classification of projections}
		Let $(\cM,K)$ be a selfless $\mathrm{W}^*$-bundle.  Then $(\cM,K)$ has classification of projections.
	\end{theorem}

	\subsection{A characterisation of classification of projections} \label{subsec: classification alternate}
	
	In this subsection we establish the following characterisation of the classification of projections in a $\mathrm{W}^*$-bundle.
	
	\begin{proposition} \label{prop: characterisation of classification of projections}
		A $\mathrm{W}^*$-bundle $(\cM,K)$ has classification of projections if and only if all of the following conditions hold:
		\begin{enumerate}[(i)]
			\item For every $t \in [0,1]$ and $\varepsilon > 0$, there exists a projection $p$ with $t \leq \tau(p) \leq t + \varepsilon$ for every $\tau \in K$.\label{Prop:CharClassProj.1}
			\item For every $\tau$, $\tau' \in K$, there exists a projection $p \in \cM$ with $\tau(p) \neq \tau(p')$.\label{Prop:CharClassProj.2}
			\item For every two projections $p, q \in \cM$, there exists a partial isometry $v$ with $v^*v \leq p$, $vv^* \leq q$, and $\tau(v^*v) = \min(\tau(p),\tau(q))$ for $\tau \in K$.\label{Prop:CharClassProj.3}
		\end{enumerate}
	\end{proposition}
	
	To prove this, we use a variant of the Stone--Weierstrass theorem, quite similar to the lattice version of the theorem. We set this up with the following lemma in which the set $S$ should be thought of as the collection of functions $\tau \mapsto \tau(p)$ given by evaluating the trace on projections in a $\mathrm{W}^*$-bundle over $K$. We write $f_+=\max(f,0)$ for the positive part of a real valued function.
	
	\begin{lemma}\label{SW:Lem}
		Let $K$ be a compact Hausdorff space and suppose that $S \subseteq C(K,[0,1])$ contains the function $1$ and has the property that $f,g\in S$, then $(f-g)_+=\min(0,f-g)\in S$.
		\begin{enumerate}[(i)]
			\item For $f,g\in S$, we have $1-f,\min(f,g),\max(f,g), \min(1,f+g)\in S$. 
			\item If $A,B$ are disjoint closed subsets of $S$ and there exists $g_0\in S$ with $\sup_{a\in A}g_0(a)<\inf_{b\in B}g_0(b)$, then there exists $f\in S$ with $f|_A=0$ and $f|_B=1$.
		\end{enumerate}
	\end{lemma}
	\begin{proof}
		The first statement follows from the identities:
		\begin{itemize}\label{SW:Lem.C1}
			\item $1 - f = (1-f)_+ \in S$;
			\item $\min(f,g) = (f - (f - g)_+)_+ \in S$;
			\item $\max(f,g) = 1 - \min(1-f,1-g) \in S$;
			\item $\min(1,f+g) = 1 - ((1 - f) - g)_+ \in S$;
		\end{itemize}
		For the second statement, we first argue that we can find $f_0\in S$ with $\sup_{a\in A}f_0(a)< 1/2<\inf_{b\in B}f_0(b)$. Indeed, if the given function $g_0$ satisfies this condition we ask of $f_0$, we are done. Otherwise, we have that either $\inf_{b\in B}g_0(b)\leq 1/2$ or $\sup_{a\in A}g_0(a)\geq 1/2$. In the first case, we define $g_1=\min(1,g_0+g_0)\in S$ and note that
		\begin{equation}\label{SW:Lem.E1}
			\inf_{b\in B}g_1(b)-\sup_{a\in A}g_1(a)=2\big(\inf_{b\in B}g_0(b)-\sup_{a\in A}g_0(a)\big)>0,
		\end{equation}
		while in the second we define $g_1=\min(0,g_0-(1-g_0))=\min(0,2g_0-1)\in S$ and again \eqref{SW:Lem.E1} holds.  
		
		If $g_1$ satisfies the requirements of $f_0$, the claim holds, otherwise we continue to construct $g_{n+1}$ from $g_n$ in the same way. Iterating \eqref{SW:Lem.E1} gives
		\begin{equation}
			\inf_{b\in B}g_n(b)-\sup_{a\in A}g_n(a)=2^n\big(\inf_{b\in B}g_0(b)-\sup_{a\in A}g_0(a)\big)>0,
		\end{equation}
		and so this process can only be applied a finite number of times before terminating with a suitable $f_0$.
		
		Now take $f_1=\min(0,2f_0-1)$, so that $f_1|_A=0$ and find $n\in\mathbb N$ such that $\inf_{b\in B}f_1(b)>1/n>0$. Then $f=\min(1,nf_2)\in S$ (by noting that $\min(1,nf_2)=\min(1,\min(1,(n-1)f_2)+f_2)$ and applying induction to the fourth condition in \ref{SW:Lem.C1}) and has $f|_A=0$, while $f|_B=1$.  
	\end{proof}
	
	With the lemma in place, here is the Stone-Weierstrass type theorem.
	
	\begin{proposition} \label{prop: Stone Weierstrass variant}
		Let $K$ be a compact Hausdorff space and let $S \subseteq C(K,[0,1])$ with the following properties:
		\begin{enumerate}[(i)]
			\item\label{prop:SW:C1} For all $t\in[0,1]$ and $\varepsilon>0$, there exists $f \in S$ with $t \leq f \leq t + \varepsilon$.
			\item\label{prop:SW:C2} $S$ separates points.
			\item\label{prop:SW:C3} If $f, g \in S$, then $(f-g)_+ \in S$.
			\item\label{prop:SW:C4} If $(f_n)_{n \in \N}$ in $S$ satisfies $f_n \geq f_{n+1}$ and converges uniformly to $f$, then $f \in S$.
		\end{enumerate}
		Then $S = C(K,[0,1])$. 
	\end{proposition}
	\begin{proof}
		Firstly, we note that conditions \ref{prop:SW:C1} and \ref{prop:SW:C4} ensure that $S$ contains constant functions. Certainly condition \ref{prop:SW:C1} ensures $1\in S$, by taking $t=1$. For  $t\in [0,1)$, by choosing a strictly decreasing sequence $t_n$ in $[0,1]$ converging to $t$ with $t_0=1$ and applying \ref{prop:SW:C1}, we get a strictly decreasing sequence $(f_n)\in S$ with $t_{n}\leq f_{n}\leq t_{n-1}$ for all $n$. Then $f_n$ converges uniformly to $t$, so $t\in S$ by \ref{prop:SW:C4}.
		
		For pairwise disjoint closed subsets $A,B$ in $K$, we claim that there exists $f\in S$ with $f|_A=0$ and $f|_B=1$. Fix $a\in A$. For each $b\in B$, as $S$ separates points Lemma \ref{SW:Lem} provides $f^{(a,b)}\in S$ with $f^{(a,b)}(a)=0$ and $f^{(a,b)}(b)=1$.   By continuity, there is an open neighbourhood $V^{(b)}\ni b$ on which $f^{(a,b)}> 1/2$. By compactness of $K$ and the fact $S$ is closed under finite maxima (from Lemma \ref{SW:Lem}), we obtain $\tilde{f}^{(a)}\in S$ such that $\inf_{b\in B}\tilde{f}^{(a)}|_B> 1/2$ and $\tilde{f}^{(a)}(a)=0$. We then apply Lemma \ref{SW:Lem} to convert this to some $f^{(a)}\in S$ with $f^{(a)}(a)=0$ and $f^{(a)}|_B=1$. Continuity gives an open neighbourhood $U^{(a)}\ni a$ on which $f^{(a)}<1/2$. Compactness of $A$ together with the fact that $S$ is closed under finite minima, gives some $\tilde{f}\in S$ with $\sup_{a\in A}\tilde{f}(a)<1/2$ and $\tilde{f}|_B=1$. One final application of Lemma \ref{SW:Lem} produces the required $f$.
		
		To complete the proof, fix $h \in C[0,1]$ and we will show that $h\in S$.  For each $n \in \N$, set $f_{n,1}=1/2^n$ and for $j\in\{2,\dots  ,2^n\}$ let $f_{n,j} \in S$ be chosen (by the previous paragraph) so that $f_{n,j} = 0$ on $h^{-1}([0,(j-2)/2^n])$ and $f_{n,j} = 1$ on $h^{-1}([(j-1)/2^n,1])$.  Then let $g_{n,j} = \min(f_{n,j},1/2^n)$, so that $g_{n,j} \in S$ (this is possible $S$ is closed under minima and contains constant functions) and
		\begin{equation}
			2^{-n} \mathbbm{1}_{h^{-1}(((j-2)/2^n,1])} \leq g_{n,j} \leq 2^{-n} \mathbbm{1}_{h^{-1}([(j-1)/2^n,1])}.
		\end{equation}
		Let $g_n = \sum_{j=1}^{2^n} g_{n,j}$, so that $h\leq g_n \leq h + 2\cdot2^{-n}$.  Then set $h_n=\min(g_1,\dots  ,g_n)\in S$. This is a decreasing sequence converging uniformly to $h$, so $h\in S$ by Condition \ref{prop:SW:C4}.
	\end{proof}

	\begin{proof}[Proof of Proposition \ref{prop: characterisation of classification of projections}]
		
		First, assume that $(\cM,K)$ has classification of projections. Conditions \ref{Prop:CharClassProj.1} and \ref{Prop:CharClassProj.2} are immediate from uniqueness and existence of projections respectively. For Condition \ref{Prop:CharClassProj.3} fix two projections $p$ and $q \in \cM$.  Let $f(\tau) = \min(\tau(p),\tau(q))$.  Existence of projections provides a projection $r\in\cM$ with $\tau(r) = \min(\tau(p),\tau(q))$ for all $\tau \in K$, while uniqueness gives partial isometries $v_1,v_2\in\cM$ such that 
		\begin{equation}
			v_1^*v_1=v_2^*v_2=r,\ v_1v_1^*\leq p,\ v_2v_2^*\leq q. 
		\end{equation}
		Then $v=v_2v_1^*$ has $v^*v=v_1v_1^*\leq p$, $vv^*=v_2v_2^*\leq q$ and $\tau(v^*v)=\tau(r)=\min(\tau(p),\tau(q))$ for all $\tau\in K$.
		
		Conversely, assume that Conditions \ref{Prop:CharClassProj.1}, \ref{Prop:CharClassProj.2} and \ref{Prop:CharClassProj.3} hold. Condition \ref{Prop:CharClassProj.3} immediately gives the uniqueness component of classification of projections: given projections $p,q\in\mathcal M$ with $\tau(p) \leq \tau(q)$ for all $\tau \in K$, Condition \ref{Prop:CharClassProj.3} gives a partial isometry $v$ with $v^*v\leq p, vv^*\leq q$ and $\tau(v^*v)=\tau(p)$ for all $\tau\in K$ which ensures $v^*v=p$ (as $\|p-v^*v\|_{2,u}=0$). Note that $\tau(q-vv^*)=\tau(q)-\tau(p)$ for all $\tau\in K$.
		
		For existence, we let $S\subset C(K,[0,1])$ consist of the functions of the form $\tau\mapsto \tau(p)$ for a projections $p\in\mathcal M$ and verify that $S$ satisfies the conditions of the Stone-Weierstrass type theorem.
		
		Certainly $S$ satisfies Conditions \ref{prop:SW:C1} and \ref{prop:SW:C2} of Proposition \ref{prop: Stone Weierstrass variant} (from Conditions \ref{Prop:CharClassProj.1} and \ref{Prop:CharClassProj.2} of Proposition \ref{prop: characterisation of classification of projections} respectively). The argument above for uniqueness of projections, also verifies that $S$ satisfies Condition \ref{prop:SW:C3} of Proposition \ref{prop: Stone Weierstrass variant}.  To prove that $S$ satisfies the last condition of Proposition \ref{prop: Stone Weierstrass variant}(iv), let $p_n$ be projections in $\cM$ such that $\tau(p_m)$ decreases uniformly to $f(\tau)$ for some $f\in C(K,[0,1])$.  Let $q_1=p_1$, and by repeatedly using the uniqueness of projections, we can find projections $q_1\geq q_2\geq\dots  $ in $\cM$ with $\tau(q_n)=\tau(p_n)$ for all $n$.  Then $(q_n)$ is $\|\cdot\|_{2,u}$-Cauchy so converges by uniform tracial completeness to a projection $q\in\cM$ with $\tau(q)=f(\tau)$ for all $\tau\in K$. Hence $f\in S$. All conditions required in Proposition \ref{prop: Stone Weierstrass variant} therefore hold, and so $S=C(K,[0,1])$, i.e. $\cM$ has existence of projections.
	\end{proof}
	

	\subsection{Murray von Neumann subequivalence} \label{subsec: MvN subequivalence} In this section, we will complete the proof that selfless $\mathrm{W}^*$-bundles have classification of projections by verifying the strong form of uniqueness found in the third condition of Proposition \ref{prop: characterisation of classification of projections}.
	
	Two projections in a $\mathrm{II}_1$ factor are thought of as being in general position if their intersection is as small as possible (see e.g.\ \cite[Section 1]{CollinsKemp2014}). To make this precise, recall that Kaplansky's identity $(p\vee q) - p \,\sim_{\mathrm{MvN}}\, q-(p\wedge q)$ gives $\tau(p \wedge q) + \tau(p \vee q) = \tau(p) + \tau(q)$. Consequently $\tau(p \wedge q) \geq (\tau(p) + \tau(q)-1)_+$  for all projections $p$ and $q$.  Then $p$ and $q$ are said to be in \emph{general position} when $\tau(p \wedge q) = (\tau(p) + \tau(q)-1)_+$.  This can be charaterised alternatively as follows.
	
	\begin{lemma} \label{lem: general position characterisation}
		Let $p$ and $q$ be projections in a tracial von Neumann algebra.  The following are equivalent:
		\begin{enumerate}[(i)]
			\item $p$ and $q$ are in general position;\label{lem:GP:Char:C1}
			\item $p \wedge q = 0$ or $(1-p) \wedge (1-q) = 0$.\label{lem:GP:Char:C2}
		\end{enumerate}
	\end{lemma}
	
	\begin{proof}
		Using complements and Kaplansky's identity,
		\begin{equation}\begin{split}
				\tau(p \wedge q) &= 1 - \tau((1-p) \vee (1 - q))\nonumber \\
				&= 1 - (\tau(1-p) + \tau(1-q) - \tau((1-p) \wedge (1-q)))\nonumber \\
				&= \tau(p) + \tau(q) - 1 + \tau((1-p) \wedge \tau(1-q)).
		\end{split}\end{equation}
		If $p$ and $q$ are in general position, then either $\tau(p \wedge q) = 0$ or $\tau(p \wedge q) = \tau(p) + \tau(q) - 1 > 0$, which implies that $\tau((1-p) \wedge (1-q)) = 0$ by the above identity.  On the other hand, suppose \ref{lem:GP:Char:C2} holds.  In the case where $\tau(p \wedge q) = 0$, then the above identity shows that $\tau(p) + \tau(q) - 1 \leq 0$ and hence $\tau(p \wedge q) = (\tau(p) + \tau(q) - 1)^+$.  Alternatively, in the case where $\tau((1-p) \wedge (1-q)) = 0$, then $0 \leq \tau(p \wedge q) = \tau(p) + \tau(q) - 1$, and hence $\tau(p \wedge q) = (\tau(p) + \tau(q) - 1)^+$. In both cases $p$ and $q$ are in general position.
	\end{proof}
	
	We are interested in when $p$ and $1-q$ are in general position (which by the previous lemma happens if and only if $1-p$ and $q$ are in general position) as in this case the polar decomposition of $qp$ gives rise to partial isometry which conjugates a subprojection of $p$ under $q$ in a maximal fashion.
	
	\begin{lemma}\label{genpos:summary} We have the following:
		\begin{enumerate}[(i)]
			\item
			Let $p$ and $q$ be projections in a tracial von Neumann algebra.  Then  
			\begin{equation}
				\tau\big(\mathbbm{1}_{\{0\}}(pqp)\big) \geq   1-\min\big\{\tau(p),\tau(q)\big\}
			\end{equation}
			with equality if and only if $p$ and $1-q$ are in general position.\label{genpos:summary.1}
			\item\label{genpos:summary.2} Let $(\cM,K)$ be a $\mathrm{W}^*$-bundle, and let $p,q\in \cM$ be projections such that $\pi_\tau(p)$ and $\pi_\tau(1-q)$ are in general position in $\pi_\tau(\cM)$ for all $\tau\in K$, i.e.
			\begin{equation}
				\sup_{\tau\in K} \big(\tau(\mathbbm{1}_{\{0\}} (pqp) - (1-\min \{ \tau(p), \tau(q)\}) \big)=0.
			\end{equation}
			Then there exists a partial isometry $v\in\cM$ such that $v^*v=p$, $vv^*=q$ and $\tau(v^*v) = \min(\tau(p),\tau(q))$ for all $\tau \in K$.
		\end{enumerate}
	\end{lemma}
	
	\begin{proof}
		The first part is just a rephrasing in terms of $p$ and $1-q$ of the observations before Lemma \ref{lem: general position characterisation}. The kernel projection of $pqp$ is 
		\begin{equation}
			\mathbbm{1}_{\{0\}}(pqp)=(1-p)+p\wedge (1-q).\footnote{It is immediate that $(1-p)+p\wedge (1-q)\leq \mathbbm{1}_{\{0\}}(pqp)$. For the reverse inequality, given a vector $\xi$ with $pqp\xi=0$, note that $\|qp\xi\|^2=\langle pqp\xi,\xi\rangle=0$, so that $\xi=(1-p)\xi+p\xi$ lies in the image of $(1-p)+(p\wedge (1-q))$.}
		\end{equation}
		Then
		\begin{equation}\begin{split}
				1 - \min(\tau(p),\tau(q))\nonumber &= \tau(1-p) + (\tau(p)  - \tau(q))_+ \\&=\tau(1-p)+(\tau(p)-\tau(1-q)-1)_+\nonumber\\
				&\leq \tau(1-p)+\tau(p\wedge (1-q))=\tau(\mathbbm{1}_{\{0\}}(pqp)),
		\end{split}\end{equation}
		with equality if and only if $p$ and $1-q$ are in general position.
		
		For part \ref{genpos:summary.2}, note that the general position hypothesis ensures that $\tau\mapsto \tau\big((\mathbbm{1}_{\{0\}}(\pi_\tau (pqp))\big)$ is continuous. Then Lemma \ref{lem: polar decomposition} applied to $qp$ gives a partial isometry $v\in\cM$ with  $qp=v(pqp)^{1/2}$ and $\pi_\tau(v^*v)=1-\mathbbm{1}_{\{0\}}(\pi_\tau(pqp))=\mathbbm{1}_{(0,1]}(\pi_\tau(pqp))$ for all $\tau\in K$. That is, for every $\tau\in K$, $\pi_\tau(v)$ is the unique partial isometry in the polar decomposition of $\pi_\tau(qp)$ whose domain projection $\pi_\tau(v^*v)$ is the range projection of $\pi_\tau(|qp|)$, and hence $\pi_\tau(vv^*)$ is the range projection of $\pi_\tau(qp)$.  As such, $\pi_\tau(v^*v)\leq \pi_\tau(p)$ and $\pi_\tau(vv^*)\leq\pi_\tau(q)$ for all $\tau\in K$, which gives $v^*v\leq p$ and $vv^*\leq q$ in $\cM$.
	\end{proof}

			The free probability ingredient we will need in this section is that conjugating a projection $q$ by a suitable unitary $u$ free from $q$ and $p$ produces a projection $uqu^*$ which is in general position from $p$. This is implicit in Voiculescu's work on the liberation process \cite{Voiculescu1999}, and was explicitly written down by Collins and Kemp for the case of unitary Brownian motion \cite{CollinsKemp2014} (see also \cite{IzumiUeda2015}). We give a more general proposition here which follows from the same argument as \cite{CollinsKemp2014}. In the short proof -- included for the readers' convenience -- we use some of the notation from \cite{Voiculescu1999}; we will not explain the definitions in detail, since the objects and results will be applied here as black boxes.
			
			\begin{proposition}[{cf. \cite[proof of Proposition 1.2]{CollinsKemp2014}}]\label{Prop:L3generalposition}
				Let $(M,\tau)$ be a tracial von Neumann algebra.  Let $p, q$ be projections in $M$, and let $u$ be a unitary freely independent of $\{p,q\}$, such that the spectral measure $\mu_u^\tau$ has an $L^3$-density with respect to the Haar measure on the circle.  Then $p$ and $uqu^*$ are in general position, and $p$ and $1 - uqu^*$ are in general position.
			\end{proposition}
			
			\begin{proof}
				Let $A$ and $B$ be the von Neumann algebras generated by $p$ and $q$ respectively.  By \cite[Proposition 8.7]{Voiculescu1999}, since $u$ has an $L^3$ density, the unitary free score function $d_{U:\mathbb{C}}^*(1 \otimes 1)$ exists.  By \cite[Corollary 8.6]{Voiculescu1999}, this implies that the liberation gradient $j(uBu^*:A)$ exists in $L^2(M,\tau)$.  Then \cite[Lemma 12.5]{Voiculescu1999}\footnote{Note that there is a typo in this lemma:  All the $\vee$ symbols should be $\wedge$.} shows that $\tau(uqu^* \wedge p) \tau(u(1-q)u^* \wedge 1-p) = 0$ and $\tau(uqu^* \wedge (1-p)) \tau(u(1-q)u^* \wedge p) = 0$.  By Lemma \ref{lem: general position characterisation}, this means that $p$ and $uqu^*$ are in general position, and $p$ and $1 - uqu^*$ are in general position.
			\end{proof}
			
			
			Using the previous result, two projections in a selfless bundle can be put into general position by conjugating one of them by a generic unitary.
			
			\begin{proposition} \label{prop: generic unitary}
				Let $(\cM,K)$ be a selfless $\mathrm{II}_1$-factor bundle, and let $p,q\in \cM$ be projections. The set of unitaries $u \in \mathcal M$ such that $(\pi_\tau(p),1-\pi_\tau(uqu^*))$ are in general position for every $\tau \in K$ is a dense $G_\delta$ set in $\mathcal U(\mathcal M)$ in both the operator norm and the uniform $2$-norm.
			\end{proposition}
			
			\begin{proof}
				Let $G(p,q)$ consist of the set of unitaries $u\in\mathcal M$ for which $\pi_\tau(p)$ and $1-\pi_\tau(uqu^*)$ are in general position for all $\tau\in K$, and for each $k \in \N$, let $G_k(p,q)$ be the set of $u$ such that there exists $f \in C_0([0,\infty),[0,1])$ with $\mathbbm{1}_{\{0\}} \leq f \leq \mathbbm{1}_{[0,1/k]}$ and
				\begin{equation} \label{eq: kth condition for u}
					1 - \min(\tau(p),\tau(q)) \leq \tau(f(puqu^*p)) < 1 - \min(\tau(p),\tau(q)) + \frac{1}{k}, \text{ for } \tau \in K.
				\end{equation}
				We claim that $G(p,q)=\bigcap_{k=1}^\infty G_k(p,q)$. To see this note that $u \in \bigcap_{k \in \N} G_k(p,q)$ precisely when the function $\tau\mapsto 1-\min(\tau(p),\tau(q))$ satisfies Condition (iii) of Lemma \ref{lem: polar decomposition}. As per the final statement of Lemma \ref{lem: polar decomposition}, this happens if and only $1-\min(\tau(p),\tau(q))=\tau(\mathbbm{1}_{\{0\}}(\pi_\tau(puqu^*p)))$.  By Lemma \ref{genpos:summary}, this holds if and only if $\pi_\tau(p)$ and $1-\pi_\tau(q)$ are in general position for all $\tau\in K$.
				
				Next we claim that for each $k$, $G_k(p,q)$ is $\norm{\cdot}_{2,K}$-open (and hence also $\|\cdot\|$-open). To see this, take $u\in G_k(p,q)$ and let $f \in C_0([0,\infty),[0,1])$ have $\mathbbm{1}_{\{0\}} \leq f \leq \mathbbm{1}_{[0,1/k]}$ and satisfy  \eqref{eq: kth condition for u}. Since $K$ is compact, fix $\varepsilon>0$ such that $\tau(f(puqu^*p))+\varepsilon<1-\min(\tau(p),\tau(q))+1/k$.  Now use Lemma \ref{lem: uniform continuity of functional calculus} to find $\delta>0$ such that for self-adjoint contractions $a,b$, we have
				\begin{equation}
					\norm{a - b}_{2,K} < \delta \implies \norm{f(a) - f(b)}_{2,K} < \varepsilon.
				\end{equation}
				Then if $v\in \cM$ is a unitary with $\|u-v\|_{2,K}<\delta/2$, we have $\|pvqv^*p-puqu^*p\|_{2,K}<\delta$, and hence
				\begin{equation}
					\sup_{\tau\in K }|\tau(f(pu_1qu_1^*p)) - \tau(f(pu_2qu_2^*p))|\leq \|f(pvqv^*p)-f(puqu^*p)\|_{2,K} < \varepsilon,
				\end{equation}
				by Cauchy-Schwartz. Therefore $v$ satisfies
				\begin{equation}
					\tau(f(pvqv^*q)<1-\min(\tau(p),\tau(q))+\frac{1}{k}, \text{ for } \tau\in K.
				\end{equation}
				The inequality $\tau(f(pvqu^*q))\geq \tau(\pi_\tau(\mathbbm{1}_{\{0\}}(pvqv^*q)))\geq 1-\min(\tau(p),\tau(q))$ is automatic (as noted in Lemma \ref{genpos:summary}\ref{genpos:summary.1}). Hence any such unitary $v$ lies in $G_k(p,q)$, which is indeed open.
				
				Finally, we use selflessness to show that each $G_k(p,q)$ is dense with respect to $\norm{\cdot}$ (and hence also dense in $\|\cdot\|_{2,K}$). Fix $u \in \mathcal U(\cM)$ and $\varepsilon > 0$.   Let $v_\varepsilon:[0,1]\to S^1$ be $v_\varepsilon(t)=e^{i\varepsilon t}$. Consider the free product $\mathrm{W}^*$-bundle $(\cM,K) * (L^\infty[0,1],\leb)$. Let $x$ be the canonical generator of $L^\infty[0,1]$, so that $v_\varepsilon(x)$ has a bounded (and in particular $L^3$) density on the unit circle. Then for every $\tau\in K$, $\pi_{\tau * \leb}(p)$ and $1 - \pi_{\tau * \leb}(v_\varepsilon(x)uqu^*v_\varepsilon(x)^*)$ are in general position in $\pi_{\tau*\leb}(\cM*L^\infty[0,1])''=\pi_{\tau}(\cM)''*L^\infty[0,1]$ by Proposition \ref{Prop:L3generalposition}.  Recall in the first paragraph we showed that $G(p,q) = \bigcap_{k \in \N} G_k(p,q)$; this characterisation of general position can be applied to $(\cM,K) * L^\infty([0,1],\leb)$ just as well as to $(\cM,K)$. Accordingly, for $k\in\mathbb N$, there exists some $f \in C_0([0,\infty),[0,1])$ with $\mathbbm{1}_{\{0\}} \leq f \leq \mathbbm{1}_{[0,1/2k]}\leq \mathbbm{1}_{[0,1/k]}$ and
				\begin{equation}
					\sup_{\tau \in K} (\tau * \leb)(f(pv_\varepsilon(x)uqu^*v_\varepsilon(x)^*p)) < 1-\min(\tau(p),\tau(q)) + \frac{1}{2k}.
				\end{equation}
				By selflessness, taking $f$ to be $f(pv_\varepsilon(x)uqu^*v_\varepsilon(x)^*p)$ and taking sufficiently large $i \in I$ in the formulation from Corollary \ref{cor: original defn, lebesgue}\ref{item: original definition, lebesgue} gives the existence of some positive contraction $x^{(i)}\in \cM$ for which
				\begin{equation}
					\sup_{\tau \in K} |\tau(f(pv_\varepsilon(x^{(i)})uqu^*v_\varepsilon(x^{(i)})^*p)) -  (\tau * \leb)(f(pv_\varepsilon(x)uqu^*v_\varepsilon(x)^*p))| < \frac{1}{2k}.
				\end{equation}
				Accordingly,
				\begin{equation}
					\sup_{\tau \in K} \tau(f(pv_\varepsilon(y)uqu^*v_\varepsilon(y)^*) < 1-\min(\tau(p),\tau(q))+\frac{1}{k}.
				\end{equation}
				Now, since Lemma \ref{genpos:summary}\eqref{genpos:summary.1} gives 
				\begin{equation}
					\tau(f(pv_\varepsilon(y)uqu^*v_{\varepsilon}(y)^*p)\geq \tau(\mathbbm{1}_{\{0\}}(\pi_\tau(pv_\varepsilon(y)uqu^*v_{\varepsilon}(y)^*p)))\geq 1-\min(\tau(p),\tau(q)),
				\end{equation}
				we have that $v_\varepsilon(y)u\in G_k(p,q)$.  As $\|v_\varepsilon(y)-1\|\leq\varepsilon$, this establishes the operator norm density of $G_k(p,q)$ in $\mathcal U(\cM)$.  
				
				By the Baire Category Theorem, $G(p,q) = \bigcap_{k \in \N} G_k(p,q)\subseteq \mathcal{U}(\cM)$ is a dense $G_\delta$ set with respect to $\norm{\cdot}$, and also with respect to $\norm{\cdot}_{2,K}$.
			\end{proof}
					
			\begin{remark}
				One can also show by similar reasoning that the set of pairs of projections $(p,q)$ in a selfless $\mathrm{W}^*$-bundle $\cM$ such that $\pi_\tau(p)$ and $1-\pi_\tau(q)$ are in general position for all $\tau \in K$ is a dense $G_\delta$ set in $P(\cM) \times P(\cM)$ (with respect to both $\norm{\cdot}$ and $\norm{\cdot}_{2,K}$).  In fact, by making the substitution of $1-q$ for $q$, the set of $(p,q)$ such that $p$ and $q$ are in generic position is also a dense $G_\delta$.
			\end{remark}
			
			Combining Lemma \ref{genpos:summary}\ref{genpos:summary.2} and Proposition \ref{prop: generic unitary} gives the strong form of uniqueness of projections from Proposition \ref{prop: characterisation of classification of projections}\ref{Prop:CharClassProj.3}. Note in this instance that the only consequence of the Baire Category Theorem we require is non-emptiness of $G$, rather than density as in Sections \ref{sec: real rank zero} and \ref{sec: sr1}.
			\begin{proposition}\label{prop strong uniqueness projections}
				Let $(\cM,K)$ be a selfless $\mathrm{W}^*$-bundle. Then for any projections $p,q\in\cM$, there exists a partial isometry $v\in\cM$ with $v^*v\leq p$, $vv^*\leq q$ and $\tau(v^*v)=\min(\tau(p),\tau(q))$ for all $\tau\in K$. 
			\end{proposition}
			\begin{proof}
				By Proposition \ref{prop: generic unitary}, there exists a unitary $u\in \cM$ such that $\pi_\tau(p)$ and $\pi_\tau(u(1-q)u^*)$ are in general position for all $\tau\in K$. Then by Lemma \ref{genpos:summary}(\ref{genpos:summary.2}), there exists a partial isometry $w\in\cM$ with $w^*w\leq p$, $ww^*\leq uqu^*$ and $\tau(w^*w)=\min(\tau(p),\tau(uqu^*))$ for $\tau\in K$.  The partial isometry $v=u^*w$ has the required properties.
			\end{proof}

			We now have all the pieces to assemble the classification of projections.
			
			\begin{proof}[Proof of Theorem \ref{thm: classification of projections}]
				This follows as a selfless $\mathrm{W}^*$-bundle $\cM$ satisfies all three conditions in \ref{prop: characterisation of classification of projections}. Condition \ref{Prop:CharClassProj.1} is the existence of approximately constant projections established in Proposition \ref{prop approx constant projections}.  Condition \ref{Prop:CharClassProj.2} is that projections separate the traces in $K$; this is an immediate consequence of real rank zero established in Theorem \ref{thm: RR0 and FU}. Finally Condition \ref{Prop:CharClassProj.3} was established in Proposition \ref{prop strong uniqueness projections}. 
			\end{proof}

			\section{The uniform Dixmier property} \label{sec: consequences}
			
			As we set out in the introduction, the combination of real rank zero and the classification of projections, which was dubbed \emph{regularity} in \cite{EHSSTW}, provides a fundamental dividing line identifying the factorial tracially complete $\mathrm{C}^*$-algebras and $\mathrm{II}_1$-factor bundles which we expect to have the most von Neumann algebra-like behaviour. Indeed, regular amenable $\mathrm{II}_1$-factor bundles are automatically trivial (\cite{EHSSTW}).
			
			
			\begin{definition}
				A $\mathrm{W^*}$-bundle $\cM$ over $K$ is \emph{regular} if it has real rank zero and has classification of projections.
			\end{definition}
			
			With selflessness now established as a route to regularity, this section turns to some consequences, particularly for positive elements and traces.  Real rank zero allows positive elements to be approximately by those of finite spectrum, and accordingly the comparison of projections by the canonical traces gives rise to \emph{strict comparison of positive elements} (in the sense of the Cuntz semigroup) by these traces (definitions will be recalled below). This is really a general $\mathrm{C}^*$-algebraic phenomenon, going back to work of Perera (\cite{Perera97}) and through work on the Cuntz semigroup and its functionals (\cite{ERS:2011}) strict comparison by traces ensures that we have identified all the . This is in essense how Evington established that factorial tracially complete $\mathrm{C}^*$-algebras have no unexpected traces (\cite{Evington25}),\footnote{In \cite{Evington25}, Evington achieved a version of real rank zero at the level of the Cuntz semigroup; the full strength of real rank zero for such tracially complete $\mathrm{C}^*$-algebras was later obtained by Evington and Tikuisis \cite{EvingtonTikuisis}.} and indeed no unexpected quasitraces either!
			
			For a II$_1$ factor $M$, the corresponding result -- the fact that the trace is unique (not just the unique normal trace) -- is usually obtained from the Dixmier approximation theorem, which goes back to \cite{Dixmier49}.  This shows that for $a\in M$, the element $\tau(a)1$ is the unique element in the centre of $M$ which is in the norm closure of $\{uau^*:u\in\mathcal U(M)\}$.  That is: averages of unitary conjugates of $a$ approximate $\tau(a)$ in norm. From the outset, analogous properties -- whether the norm closed convex hull generated by unitary conjugates hits the centre -- have been studied for $\mathrm{C}^*$-algebras (with Dixmier himself showing that in contrast to von Neumann algebras, which always enjoy this property; $\mathrm{C}^*$-algebras need not) with a characterisation of when simple $\mathrm{C^*}$-algebras have this \emph{Dixmier property} being given by Haagerup and Zsido (\cite{HaagerupZsido}).
			
			The Dixmier property is a place where one can expect a substantial difference between $\mathrm{II}_1$-factor bundles, which have large centre, and the more general factorial tracially complete $\mathrm{C}^*$-algebras, where the centre is often  trivial.\footnote{See \cite[Theorem 3]{Ozawa2004}, which identifies the centre of the tracial completion of a $\mathrm{C}^*$-algebra in terms of the central affine affine functions.} Here we show that all regular $\mathrm{W^*}$-bundles have the Dixmier property, and use this to show that these bundles have a positive answer to the \emph{trace problem} from \cite[Question 1.1]{CCEGSTW} which runs in the same spirit of the $\mathrm{II}_1$ factor result. That is all traces, and indeed all quasitraces, on a regular $\mathrm{W}^*$-bundle factor through the conditional expectation and so are $\|\cdot\|_{2,K}$-continuous. In fact, we obtain the following stronger \emph{uniform Dixmier property} introduced by Archbold, Robert and Tikuisis in \cite{ART:2017}.

			\begin{theorem} \label{thm: Dixmier}
				Let $(\cM,K)$ be a regular $\mathrm{W}^*$-bundle. Then $\cM$ has the uniform Dixmier property, i.e. for any $\varepsilon > 0$, there exists $m \in \N$ such that for all $x\in\cM$, there exists unitaries $u_1,\dots,u_m\in\cM$ such that
				\begin{equation}
					\|\frac{1}{m}\sum_{i=1}^mu_ixu_i^*-E(x)\|<\varepsilon.
				\end{equation}
			\end{theorem}
			
			The usual method (going back to Dixmier in \cite{Dixmier49} for proving the uniform Diximer property (see \cite[Section III.5.1]{Diximer1969} or \cite[Theorem 6.3.1]{AdR-Popa}) for a II$_1$ factor is to take a self-adjoint contraction $x$ which is zero in trace and use comparison to move a projection where $x$ has large positive spectrum under its orthogonal complement, giving rise to a unitary $u$ which interchanges these two project and fixes their complement. Then the average $(x+uxu^*)/2$ has smaller norm. Iterating this process gives the Dixmier averaging theorem.
			
			Our proof of the uniform Dixmier property for regular $\mathrm{W}^*$-bundles uses these ideas a little differently: we first use the classification of projections to perform Dixmier averaging on projections (Lemma \ref{lem: Dixmier for projections}). Then, using real rank zero to perturb so that we can take spectral projections, one can average the spectral projections corresponding to large positive and negative parts of the spectrum, so as to decrease the operator norm.  Repeating this process gives the uniform Dixmier property.  We give the details in \S \ref{subsec: Dixmier proof} below, the first step of which uses the existence of an embedding of the trivial bundle $C_\sigma(K,\mathcal R)$ into any regular $\mathrm{II}_1$-factor bundle over $K$, which is of independent interest.  The final subsection collects the consequences for the trace problem.
			
			\subsection{Embeddings of $C_\sigma(K,\mathcal R)$} \label{subsec: lattice embedding} 
			
			Let $\cM$ be a $\mathrm{II}_1$-factor bundle over $K$ which has classification of projections.  Given projections $p,q\in\cM$ with $\tau(p)=\tau(q)$ for all $\tau\in K$, we can apply the classification of projections to the pair $(p,q)$ and to $(1-p,1-q)$ to obtain a unitary equivalence between $p$ and $q$. This immediately gives a classification of maps from finite dimensional algebras into $\cM$ by traces up to unitary equivalence (see \cite[Propositions 3.3 and 3.4]{EHSSTW} for precise statements set out in the language of tracially complete $\mathrm{C}^*$-algebras). 
			
			Whenever one has a classification of maps out of finite dimensional algebras up to unitary equivalence into some codomain $\mathrm{C}^*$-algebra $B$, an Elliott intertwining argument gives 
			a classification of maps from  approximately finite dimensional $\mathrm{C}^*$-algebras in to $B$, now up to approximate unitary equivalence (using Elliott intertwining for existence).\footnote{This is how one can give a modern take on Elliott's AF-classification theorem from \cite{Elliott:AF}: unital maps from finite dimensional $\mathrm{C}^*$-algebras into unital $\mathrm{C}^*$-algebras with cancellation are classified by $K_0$ together with the position of the unit. Then an intertwining argument gives a classification of maps from AF-algebras into $\mathrm{C}^*$-algebras with cancellation, and Elliott's theorem follows from a further $2$-sided intertwining argument. See \cite[Section 6]{White:ICM} for a discussion.}  Moving to the category of tracially complete $\mathrm{C}^*$-algebras, these intertwining arguments also classify maps from hyperfinite tracially complete $\mathrm{C}^*$-algebras (i.e. inductive limits in the uniform $2$-norm of finite dimensional algebras) into  regular factorial tracially complete $\mathrm{C}^*$-algebras. Since the trivial bundles $C_\sigma(K,\mathcal R)$ are hyperfinite (this follows from the classification results of \cite[Section 9]{CCEGSTW}, and in particular from \cite[Theorem 9.15]{CCEGSTW}), one gets an embedding of $C_\sigma(K,\mathcal R)$ in any regular $\mathrm{W}^*$-bundle over $K$, and this is unique up to $\|\cdot\|_{2,K}$-approximate unitary equivalence. This should be viewed as analogous to the fundamental result that every $\mathrm{II}_1$ factor contains a copy of $\mathcal{R}$; indeed the proof is essentially the same!  We record a direct proof of this below.
			
			\begin{theorem} \label{thm: embedding of R}
				Let $(\cM,K)$ be a $\mathrm{W}^*$-bundle with classification of projections.  Then there exists a $\mathrm{W}^*$-bundle embedding $\rho: C_\sigma(K,\mathcal{R}) \to (\cM,K)$ which restricts to the identity on $C(K)$.  Moreover, $\rho$ is unique up to approximate unitary equivalence in $\norm{\cdot}_{2,K}$.
			\end{theorem}
			\begin{proof}
				First note that as $\mathcal R$ is the inductive limit of the tracial von Neumann algebras $(\mathbb M_2^{\otimes k})_{k=1}^\infty$ with the standard unital connecting maps $x\mapsto x\otimes 1$, it follows that $C_\sigma(K,\mathcal R)$ is the inductive limit of the $\mathrm{W}^*$-bundles $C_\sigma(K,\mathbb M_2^{\otimes k})$. To check this we need to note that the unit ball of $\bigcup_{k=1}^\infty C_\sigma(K,\mathbb M_2^{\otimes k})$ is dense in the unit ball of $C_\sigma(K,\mathcal R)$. This follows as for $f\in C_\sigma(K,\mathcal R)$, we have $\|E_n\circ f-f\|_{2,K}\to 0$, where  $E_k\colon \mathcal R\to \mathbb M_{2}^{\otimes k}$ is the trace-preserving conditional expectation (as compactness of $K$ gives that $f$ is uniformly $\|\cdot\|_2$-continuous). 
				
				As $(\cM,K)$ has classification of projections, we can first find a unital embedding $\theta_1:\mathbb M_2\to\cM$.  Repeating this in the corner $\theta_1(e_{11})\cM\theta_1(e_{11})$ (which also has classification of projections) allows us to extend $\theta_1$ to a unital embedding $\theta_2\colon\mathbb M_2\otimes\mathbb M_2\to\cM$ with $\theta_2(x\otimes 1)=\theta_1(x)$. Continuing in this way, we obtain a unital embedding of the infinite algebraic tensor product $\bigodot_1^\infty\mathbb M_2\to\mathcal M$ (and hence a unital embedding of the CAR algebra).    As $C(K)$ lies in the centre of $\cM$, the sequence $(\theta_k)$ induces a  sequence of compatible unital embeddings of $C(K)\otimes \mathbb M_{2^k}=C_\sigma(K,\mathbb M_{2}^{\otimes k})$ into $\cM$ which are $C(K)$-bundle maps, and hence $\mathrm{W}^*$-bundle embeddings (and $\|\cdot\|_{2,K}$-isometric).  In this way the inductive limit $C_\sigma(K,\mathcal R)$ embeds into $\cM$ as a $\mathrm{W}^*$-subbundle.
				
				As unital embeddings of $\mathbb M_2^{\otimes k}$ into $\mathcal M$ are unique up to unitary conjugacy, so too are $\mathrm{W}^*$-bundle embeddings $C_\sigma(K,\mathbb M_{2}^{\otimes k})\hookrightarrow \mathcal M$: any unitary fixes elements in the centre $C(K)$. Since $C_\sigma(K,\mathcal R)$ is the inductive limit of $(C_\sigma(K,\mathbb M_2^{\otimes k}))_{k=1}^\infty$, we obtain uniqueness of $\mathrm{W}^*$-bundle embeddings $C_\sigma(K,\mathcal R)\to\cM$ upto $\|\cdot\|_{2,K}$-approximate unitary equivalence.
			\end{proof}
			
			By choosing a maximal abelian subalgebra $A\cong L^\infty[0,1]\subseteq\mathcal R$, we obtain a $\mathrm{W^*}$-bundle embedding of $C_\sigma(K,L^\infty[0,1])\to\cM$ whenever $\cM$ is a regular $\mathrm{W}^*$-bundle over $K$.  This allows us to extend the existence of projections in $\cM$ embed $C(K,[0,1])$ into the projections of $\cM$ in a fashion which preserves finite infima and suprema.  Indeed, given $f\in C(K,[0,1])$ we can define a projection $p\in C_\sigma(K,L^\infty[0,]1)$ by defining $p(\tau)$ to be the characteristic function of $[0,f(\tau)]$.
				
			\subsection{Proof of the uniform Dixmier property} \label{subsec: Dixmier proof}
			
			We now turn to the uniform Dixmier property, starting by averaging projections. In a $\mathrm{II}_1$ factor $M$ this is straightforward. For exxample, if  $p\in M$ is a projection of trace $1/2$, then there is a unitary $u\in M$ with $upu^*=1-p$ and hence $(p+upu^*)/2=1/2$.  It is equally straightforward to exactly average a projection of rational trace onto the centre using finitely many unitary conjugates.\footnote{In fact Cao, Fang and Yang have shown that any finite collection of self-adjoint operators in a II$_1$ factor can be simultaneously averaged exactly onto the centre by finitely many unitary conjugates (\cite{CFY:JFA}). This was extended to remove the self-adjointness requirement in \cite{WFY:JFA}, giving the pleasing consequence that trace zero elements are commutators.}  In order to also cover the case $\tau(p)=\alpha$ is irrational, it is convenient to choose a maximal abelian subalgebra $A$ containing $p$, and view $A\cong L^\infty(\mathbb R/\mathbb Z)$ as functions on a circle of measure $1$. In this way we can assume $p$ is the characteristic function of $[0,\alpha]$.  Write $p_0\coloneqq p$, and repeatedly perform rotations to define $p_1,\dots,p_{n-1}$ so that $p_r$ is the characteristic function of the image of $[r\alpha,(r+1)\alpha]$ in $\mathbb R/\mathbb Z$.  Then, if $i/n\leq \alpha\leq (i+1)/n$, it follows that  
			\begin{equation}
				i\leq \sum_{r=0}^{n-1}p_r\leq i+1\text{ in }L^\infty(\mathbb R/\mathbb T).
			\end{equation}
			Since all of $p_0,\dots,p_{n-1}$ have the same trace, they are unitarily equivalent in $M$. In this way, we can take an average of $n$ unitary conjugates of $p$ and land within an error tolerance of $1/n$ of $\tau(p)1$.  The `averaging by rotation' procedure works equally well in the continuous setting of $C_\sigma(K,A)$, and by embedding this into a $\mathrm{W}^*$-bundle with classification of projections give Dixmier averaging of projections.
			
			\begin{lemma}\label{lem: Dixmier for projections}
				Let $(\cM,K)$ be a $\mathrm{W}^*$-bundle with expectation $E$ and which has classification of projections. Let $p \in M$ be a projection. Then there are unitaries $(u_n)_{n \in \N}$, such that for all $n \in \N$,
				\begin{equation} \label{eq: Dixmier averaging for projection}
					\norm{\frac{1}{n} \sum_{n=0}^{n-1} u_n p u_n^* - E(p)} \leq \frac{1}{n}.
				\end{equation}
				Moreover, the projections $(u_n p u_n^*)_{n \in \N}$ can additionlly be taken to commute with each other.
			\end{lemma}
			\begin{proof}
				Let $A$ be a fixed masa in the hyperfinite $\mathrm{II}_1$ factor $\mathcal R$, which we regard as $A\cong L^\infty(\mathbb R / \mathbb Z)\cong L^\infty(\mathbb T)$ (where $\mathbb{T}$ is a circle of circumference $1$) as above.  Let $f\colon K\to[0,1]$ be continuous, and define projections $p_0,p_1,\dots\in C_\sigma(K,A)$ by setting $p_r(\tau)$ to be the characteristic function of the image of $[rf(\tau),(r+1)f(\tau)]$ in $\mathbb R/\mathbb Z$.  Since $f$ is continuous, each $p_r$ is indeed $\|\cdot\|_2$-continuous so gives a projection in $C_\sigma(K,A)$ with $\tau(p_r)=f(\tau)$ for all $\tau\in K$.  Furthermore, for each $n\in\mathbb N$, we have
				\begin{equation}
					f(\tau)-1/n\leq \frac{1}{n}\sum_{r=0}^{n-1}p_r(\tau)\leq f(\tau)+1/n,\quad\tau\in K,    \end{equation}
				in $L^\infty(\mathbb R/\mathbb Z)$.
				Therefore
				\begin{equation}\label{Eq:Diximer1}
					\left\|\frac{1}{n}\sum_{r=0}^{n-1}p_r-f\right\|\leq 1/n
				\end{equation}
				in $C_\sigma(K,A)$.
				
				Now suppose that $(\mathcal M,K)$ has classification of projections.  By Theorem \ref{thm: embedding of R}, we can regard $C_\sigma(K,R)$ (and hence $C_\sigma(K,A)$) as $\mathrm{W}^*$-subbundles of $(\mathcal M,K)$. Given a projection $p\in \mathcal M$, let $f=E(p)\colon K\to [0,1]$, and define $(p_n)_{n=0}^\infty$ as in the previous paragraph.  Since $\mathcal M$ has comparison of projections, there exist unitaries $u_n\in\mathcal M$ with $u_npu_n^*=p_n$ so that  \eqref{eq: Dixmier averaging for projection} is \eqref{Eq:Diximer1}. and all the projections $p_n$ lie in $C_\sigma(K,A)$ so commute.
			\end{proof}
				
			The next lemma morally applies Dixmier averaging to the spectral projections of a centred self-adjoint contraction corresponding to the intervals $[3/4,1]$ and $[-1,-3/4]$. In order to do this from regularity, where not all elements have spectral projections, we use real rank zero to perform a small perturbation.  Needless to say, we have not attempted to optimise the constants in the estimates.
			
			\begin{lemma} \label{lem: Dixmier iteration}
				Let $(\cM,K)$ be a regular $\mathrm{W}^*$-bundle.  Suppose that $a \in A$ is self-adjoint with $E(a)=0$.  Then there exist unitaries $u_1, \dots  , u_{49}$ such that
				\begin{equation}
					\norm{\frac{1}{49} \sum_{m=1}^{49} u_mau_m^*} \leq \frac{14}{15} \norm{a}.
				\end{equation}
			\end{lemma}
			
			\begin{proof}
				Since the case where $a = 0$ is trivial, we can assume without loss of generality that $\norm{a} = 1$ by rescaling.  Fix $\varepsilon>0$ satisfying
				$\frac{13}{14} + \frac{8\varepsilon}{7} = \frac{14}{15}$.  Since $\cM$ has real rank zero, let $a_1 \in \cM$ be a self-adjoint constraction with finite spectrum such that $\norm{a - a_1} < \varepsilon$.  In particular, $p\coloneqq \mathbbm{1}_{[3/4,1]}(a_1)$ is a well-defined element of $\cM$. Since $7p/4-1=3p/4-(1-p)\leq a_1$ and $E(a_1)\leq \epsilon$, we have
				\begin{equation}
					E(p) \leq (1 + \varepsilon) 4/7.
				\end{equation}  By Lemma \ref{lem: Dixmier for projections}, there exist projections $u_1, \dots  ,u_7$ such that
				\begin{equation}
					\sup_{\tau \in K} \norm{\frac{1}{7} \sum_{m=1}^7 u_m p u_m^* - E(p) } \leq \frac{1}{7}.
				\end{equation}
				Thus, 
				\begin{equation}
					\frac{1}{7} \sum_{m=1}^7 u_m p u_m^* \leq E(p) + \frac{1}{7} \leq \frac{5}{7} + \frac{4\varepsilon}{7}.
				\end{equation}
				On the other hand, $a_1\leq p+3(1-p)/4 a_1$, so that
				\begin{equation}
					\frac{1}{7} \sum_{m=1}^7 u_m a_1 u_m^* \leq \frac{3}{4} + \frac{1}{4} \cdot \left( \frac{5}{7} + \frac{4\varepsilon}{7} \right) = \frac{13}{14} + \frac{\varepsilon}{7}.
				\end{equation}
				As a consequence, since $\norm{a_1 - a} < \varepsilon$, our choice of $\varepsilon$ gives
				\begin{equation}
					y := \frac{1}{7} \sum_{m=1}^7 u_m a u_m^* \leq \frac{13}{14} + \frac{8\varepsilon}{7}=\frac{14}{15}.
				\end{equation}
				Note that $y$ satisfies $\tau(y) = 0$ for all $\tau \in K$ as well as $-1 \leq y \leq \frac{14}{15}$.  We now apply a symmetrical argument to $y$ using the projection onto $[-1,-3/4]$ instead of $[3/4,1]$.  We thus obtain unitaries $v_1, \dots ,v_7$ such that
				\begin{equation}\label{e8.11}
					\frac{1}{7} \sum_{m=1}^7 v_myv_m^* \geq -\frac{14}{15}.
				\end{equation}
				As $y\leq 14/15$, so too is the left hand side of \eqref{e8.11}. Therefore,
				\begin{equation}
					\norm{\sum_{m,n=1}^7 v_nu_mau_m^*v_n^*} = \norm{ \frac{1}{7} \sum_{m=1}^7 v_myv_m^* } \leq \frac{14}{15}.
				\end{equation}
				Thus, $(v_nu_m)_{m,n=1}^7$ provided the required $49$ unitaries.
			\end{proof}
			
			Iterating the previous lemma now gives the uniform Dixmier property.
			
			\begin{proof}[Proof of Theorem \ref{thm: Dixmier}] By decomposition into operator real and imaginary parts, it suffices to prove the uniform Dixmier averaging property when $x\in\cM$ is self-adjoint. Applying an $n$-fold application of Lemma \ref{lem: Dixmier iteration} to $x-E(x)$ (which has expectation $0$), there exists unitaries $u_1, \dots  ,u_{7^{2n}}$ such that
				\begin{equation}
					\norm{\frac{1}{7^{2n}} \sum_{m=1}^{7^{2n}} u_mxu_m^*-E(x) } \leq \left( \frac{14}{15} \right)^n \norm{x}\to 0.
				\end{equation}
				This proves the uniform Dixmier property.
			\end{proof}
			
			\subsection{Consequences for traces and quasitraces} 
			
			It readily follows from Dixmier averaging that all tracial states on a regular $\mathrm{W}^*$-bundle $(\cM,K)$ factor through $E$, and so are $\|\cdot\|_{2,X}$-continuous.  This shows that there are no unexpected tracial states on these bundles; traces only arise from probability measures on $K$.  In fact with just a small amount of extra care, the same argument directly shows that `quasitraces are traces' (it is not necessary to pass through strict comparison and Cuntz-semigroup techniques for this). Recall that a \emph{$1$-quasitrace} on a $\mathrm{C}^*$-algebra $A$ is a map $\tau: A_+ \to [0,\infty]$ such that
			\begin{itemize}
				\item $\tau(xx^*)=\tau(x^*x)$ for all $x\in A$;
				\item $\tau(\lambda a) = \lambda \tau(a)$ for $a \in A_+$ and $\lambda \in [0,\infty)$;
				\item $\tau(a + b) = \tau(a) + \tau(b)$ whenever $a$ and $b$ commute;
				\item $\tau$ is lower-semicontinuous.
			\end{itemize}
			We will be concerned with the bounded $1$-quasitraces (and normalise so that $\tau(1)=1$) which are therefore continuous not just lower semicontinuous.  Typically in $\mathrm{C}^*$-algebra theory, one is concerned with the \emph{$2$-quasitraces}, that is those $1$-quasitraces which admit an extension to $A\otimes \mathbb M_2$, which agree with $\tau$ on the top left hand corner entry (such a $2$-quasitrace $\tau$ then admits an extension to $A\otimes \mathbb M_n$ for all $n\in\mathbb N$), as these are exactly the functionals on the Cuntz semigroup (\cite{ERS:2011}) and all  functionals on $K_0$ arise from quasitraces. Kaplansky's question, of whether every type $\mathrm{II}_1$ $\mathrm{AW}^*$ factor is a von Neumann algebra, is equivalent to whether every $2$-quasitrace is a trace.  We now know this is not the case (\cite{openAIQT,BR:2026}), but there are many important situations -- such as all exact $\mathrm{C}^*$-algebras where quasitraces are traces (\cite{Haagerup:QT}); see \cite{MR:QT} for a pre AI-survey and the introduction of \cite{BR:2026} for an account including recent developments.
			
			Since we took care to ensure the projections used in the Dixmier averaging of projections lemma (Lemma \ref{lem: Dixmier for projections}) all commute, the argument for showing traces factor through the expectation, works equally well for all $1$-quasitraces.
			
			\begin{theorem}\label{thm trace-problem}
				Let $(\cM,K)$ be a regular $\mathrm{W}^*$-bundle. Then every finite  $1$-quasitrace $\tau:\mathcal M_+\to[0,\infty)$ factors through the expectation, and hence is a trace.  In particular the tracial state space of $\cM$ is the closed convex hull of $K$.
			\end{theorem}
			
			\begin{proof}
				Let $\tau_0$ be a finite $1$-quasitrace, and without loss of generality, suppose that $\tau_0(1) = 1$.  Let $p \in \cM$ be a projection. Let $(u_m)_{m \in \N}$ be a family of unitaries given by Lemma \ref{lem: Dixmier for projections} so that $p_m = u_mpu_m^*$, gives a family of mutually commuting projections which are all equivalent to $p$. Therefore $\tau_0(u_mpu_m^*)=\tau_0(p)$.
				
				Defining the averages by
				\begin{equation}
					a_M \coloneqq \frac{1}{M} \sum_{m=1}^M p_m,
				\end{equation}
				so that \eqref{eq: Dixmier averaging for projection} gives \begin{equation}
					\norm{a_M - E(p)} \leq \frac{1}{M}.
				\end{equation}
				Therefore
				\begin{equation}
					-\frac{1}{M}\leq a_M-E(p)\leq \frac{1}{M}.
				\end{equation}
				As the elements $p_m$ commute, we have $\tau_0(a_M)=\tau_0(p)$ for all $M\in\mathbb N$. Moreover $E(p)$ and $1/M$ are central, so that we can apply $\tau_0$ to deduce that $|\tau_0(p)-\tau_0(E(p))|\leq 1/M$ for all $M$.  Since $M$ is arbitrary, we have $\tau_0(E(p))=\tau_0(p)$.
				
				The same result holds whenever $x$ is a positive element of finite spectrum (as all the spectral projections commute). Finally since $\tau_0$ is continuous (as it is a bounded lowersemicontinuous quasitrace), real rank zero gives that $\tau_0(x)=\tau_0(E(x))$ for all positive $x\in\cM$.
							
				The last claim follows from the Krein-Milman theorem as traces are determined by their restrictions to $C(K)$, and the extremal states on $C(K)$ are exactly the point masses.
			\end{proof}
			
			\begin{remark}
				It now follows that the fibres of a regular $\mathrm{W}^*$-bundle $\cM$ must be $\mathrm{II}_1$ factors. Indeed, as traces factor through the expectation, each fibre has a unique trace, and must be a factor. The existence component of the classification of projections, ensures that the fibres can not be type $\mathrm{I}_n$.
			\end{remark}
						
			\appendix

			\section{Existential embeddings of $\mathrm{W}^*$-bundles} \label{app: existential embeddings}
				
			This appendix summarises some technical results for the notion of existential embeddings of $\mathrm{W}^*$-bundles. The following appears as Definition \ref{def: existential embedding} in Section \ref{subsec: selfless definitions}. Here $\Delta: \cM \hookrightarrow \cM^\omega$ denotes the diagonal embedding.
			
			\begin{definition}[Existential embedding of $\mathrm{W}^*$-bundles]
				An embedding of $\mathrm{W}^*$-bundles $\varphi: (\cM,K) \hookrightarrow  (\cN,L)$ is called an \emph{existential embedding} if there exists a free ultrafilter $\omega$ on some indexing set $I$ and an embedding $\psi: (\cN,L)\hookrightarrow (\cM^\omega,K^\omega)$ such that the following diagram commutes:
				
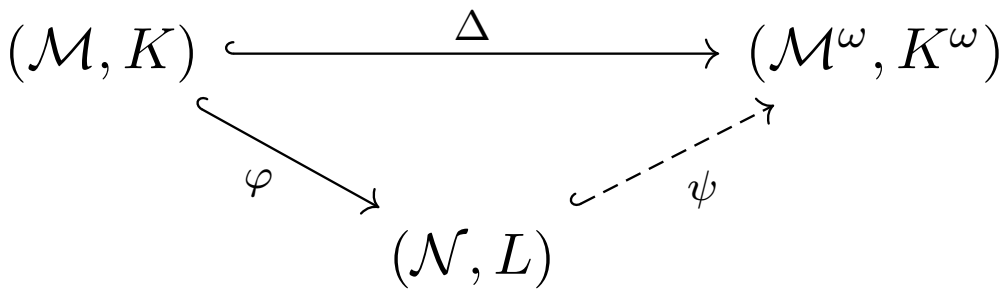
\begin{equation}
					\begin{tikzcd}
						{(\mathcal{M},K)} \arrow[rd, "\varphi"', hook] \arrow[rr, "\Delta", hook] &   & {(\mathcal{M}^\omega,K^\omega)} \\
						& {(\cN,L)} \arrow[ru, "\psi"', dashed, hook] & 
					\end{tikzcd}.
				\end{equation}
			\end{definition}
			
			\begin{lemma} \label{lem: general existential characterisation}
				Let $\varphi: (\cM,K) \to (\cN,L)$ be an embedding of $\mathrm{W}^*$-bundles.  The following are equivalent:
				\begin{enumerate}[(i)]
					\item $\varphi$ is existential.
					\item For every tuple $\underline{x} = (x_j)_{j \in J}$ in $\cN$, there exists a corresponding net $(\underline{x}^{(i)})^{i \in I}$ of tuples
					\begin{equation}
						\underline{x}^{(i)} = (x^{(i)}_j)_{j \in J}
					\end{equation}
					on some directed indexing set $I$ such that $\|x^{(i)}_j\| \leq \|x_j\|$, and for all tuples $\underline{a} \subseteq \cM$ and all $*$-polynomials $q$ and $r$, we have
					\begin{equation} \label{eq: existential condition}
						\lim_{i \in I} \norm{q(\underline{a},\underline{x}^{(i)}) - E_{\cM}[r(\underline{a},\underline{x}^{(i)})]}_{2,K} = \norm{q(\varphi(\underline{a}),\underline{x}) - E_{\cN}[r(\varphi(\underline{a}),\underline{x})]}_{2,L}.
					\end{equation}
				\end{enumerate}
				Moreover, it suffices that (ii) holds only for some generating tuples $\underline{x}\subseteq \cN$ and $\underline{a} \in \cM$, i.e. we have the following third equivalent condition:
				\begin{enumerate}
					\item[(iii)] There exist tuples $\underline{x} = (x_j)_{j\in J} \subseteq\cN$ and $\underline{a} \subseteq \cM$ such that $\underline{a}$ generates a $\norm{\cdot}_{2,K}$-dense $*$-subalgebra of $\cM$, $(\varphi(\underline{a}),\underline{x})$ generates a $\norm{\cdot}_{2,L}$-dense $*$-subalgebra of $\cN$, and for which there exists a net of tuples $\underline{x}^{(i)}$ such that $\|x^{(i)}_j\| \leq \|x_j\|$, and for all $*$-polynomials $q$ and $r$, \eqref{eq: existential condition} holds.
				\end{enumerate}
			\end{lemma}
			
			\begin{proof}
				\emph{(i) $\Rightarrow$ (ii):} This implication follows simply by defining the net of tuples $\underline{x}^{(i)}\subseteq \cM$ to be an appropriate representative of $\psi(\underline{x}) \subseteq \cM^\omega$. Indeed, assume that $\varphi$ is existential. Let $\omega$ be an ultrafilter an index set $I$ and let $\psi: (\cN,L) \to (\cM,K)^\omega$ be an embedding witnessing that $\varphi$ is existential. Fix a tuple $\underline{x}=(x_j)_{j \in J}$ in $\cN$.  For each $j \in J$, $\psi(x_j)$ is represented by a bounded net $(x^{(i)}_j)^{i \in I}$, so let $\underline{x}^{(i)} = (x^{(i)}_j)^{i \in I}$.  Using functional calculus on $|x^{(i)}_j|$, we can also arrange for each $j \in J$ that $\|x^{(i)}_j\| \leq \norm{x_j}$. Since the $*$-algebra operations and conditional expectation in the ultraproduct are applied coordinatewise to each tuples indexed by $I$ and since $\psi$ is a $\mathrm{W}^*$-bundle morphism,
				\begin{equation}\begin{split}
						\lim_{i \to \omega} \norm{q(\underline{a},\underline{x}^{(i)}) - E_{\cM}[r(\underline{a},\underline{x}^{(i)})]}_{2,K} &= \norm{[q(\underline{a},\underline{x}^{(i)}) - E_{\cM}[r(\underline{a},\underline{x}^{(i)})]]^{i \in I}}_{2,\Sigma_\omega K} \\
						&= \norm{[q(\underline{a},\underline{x}^{(i)})]^{i \in I} - E_{\cM^\omega}([r(\underline{a},\underline{x}^{(i)})]^{i \in I}) }_{2,\Sigma_\omega K}\\
						&= \norm{q(\Delta(\underline{a}),\psi(\underline{x})) - E_{\cM^\omega}[r(\Delta(\underline{a}),\psi(\underline{x}))] }_{2,\Sigma_\omega K} \\
						&= \norm{q(\varphi(\underline{a}),\underline{x}) - E_{\cN}[r(\varphi(\underline{a}),\underline{x})]}_{2,L}.
				\end{split}\end{equation}
				Lastly, note that the ultrafilter $\omega$ can itself be viewed as a directed system $\tilde{I}$, so \eqref{eq: existential condition} holds.
				
				\emph{(ii) $\Rightarrow$ (iii):} This is immediate.
				
				\emph{(iii) $\Rightarrow$ (i):} Fix $\underline{a}$, $\underline{x}$, $I$, and $\underline{x}^{(i)}$ as in (iii).  Fix an ultrafilter $\omega$ on the set $I$ which is cofinal (such an ultrafilter always exists), and form the ultraproduct $(\cM,K)^\omega$. Let $\tilde{\underline{x}}$ be the tuple $[\underline{x}^{(i)}]^{i \in I}$ in $\cM^\omega$.  By taking $r = 0$ in \eqref{eq: existential condition}, observe that for $*$-polynomials $q$,
				\begin{equation} \label{eq: existential norm equality}
					\norm{q(\Delta(\underline{a}),\tilde{\underline{x}})}_{2, \Sigma_\omega K} = \lim_{i \to \omega} \norm{q(\underline{a},\underline{x}^{(i)})}_{2,K} = \norm{q(\varphi(\underline{a}),\underline{x})}_{2,L}.
				\end{equation}
				Let $C$ be the universal $\mathrm{C}^*$-algebra generated by elements $\underline{c} = (c_s)_{s \in S}$ and $\underline{d} = (d_j)_{j \in J}$ with $\norm{c_s} \leq \norm{a_s}$ for $s \in S$ and $\norm{d_j} \leq \norm{x_j}$ for $j \in J$. Then there exist $*$-homomorphisms $\rho_1: C \to \cN$ and $\rho_2: C \to \cM^\omega$ given by
				\begin{align}
					\rho_1(c_s) &= \varphi(a_s) & \rho_1(d_j) &= x_j \\
					\rho_2(c_s) &= \Delta(a_s) & \rho_2(d_j) &= \tilde{x}_j.
				\end{align}
				By applying \eqref{eq: existential norm equality} to the $*$-algebra generated by $(\underline{c},\underline{d})$ and extending to $C$, we have $\norm{\rho_1(q)}_{2,L} = \norm{\rho_2(q)}_{2,\Sigma_\omega K}$ for $q \in C$.  By faithfulness of the uniform $2$-norm, this implies that $\ker(\rho_1) = \ker(\rho_2)$, and hence we have a $\mathrm{C}^*$-isomorphism $\psi_0: \mathrm{C}^*(\varphi(\underline{a}),\underline{x}) \to \mathrm{C}^*(\Delta(\underline{a}),\tilde{\underline{x}}) \subseteq \cM^\omega$ which is also isometric with respect the uniform $2$-norm. By the Kaplansky density theorem for $\mathrm{W}^*$-bundles \cite[Theorem 3.2.17]{Evington2018}, elements in the unit ball of $\cN$ can be approximated in $\norm{\cdot}_{2,L}$ by $*$-polynomials of $(\varphi(\underline{a}),\underline{x})$ in the unit ball.  Therefore, the isomorphism $\psi_0$ above extends to a $*$-homomorphism $\psi: \cN \to \cM^\omega$ which is isometric with respect to the uniform $2$-norm, and which satisfies $\psi \circ \varphi = \Delta$ by construction.
				
				So it only remains to show that $\psi$ respects the conditional expectation.  From \eqref{eq: existential condition}, we obtain
				\begin{equation}
					\norm{\pi_1(q) - E_{\cN}[\pi_1(r)]}_{2,L} = \norm{\pi_2(q) - E_{\cM^\omega}[\pi_2(r)]}_{2,\Sigma_\omega K} \text{ for } q, r \in C.
				\end{equation}
				Then extending this equality via density with respect to the uniform $2$-norm, we have
				\begin{equation}
					\norm{z - E_{\cN}[w]}_{2,L} = \norm{\psi(z) - E_{\cM^\omega}[\psi(w)]}_{2,\Sigma_\omega K}
				\end{equation}
				for $z, w \in \cN$, and by taking $z = E_{\cN}[w]$, we see that $\psi \circ E_{\cN} = E_{\cM^\omega} \circ \psi$.
			\end{proof}

			The following lemma is true for existential embeddings in any category, and we include the proof for $\mathrm{W}^*$-bundles for the reader's convenience.
			
			\begin{lemma}\label{lem: composition of existential embeddings}
				Suppose that $\varphi: (\cM_1,K_1) \to (\cM_2,K_2)$ and $\psi: (\cM_2,K_2) \to (\cM_3,K_3)$ are embeddings of $\mathrm{W}^*$-bundles.
				\begin{enumerate}[(i)]
					\item If $\varphi$ and $\psi$ are existential, then $\psi \circ \varphi$ is existential.
					\item If $\psi \circ \varphi$ is existential, then $\varphi$ is existential.
				\end{enumerate}
			\end{lemma}
			
			\begin{proof}
				\emph{(i):} First, we note that for an embedding $(\cM,K) \to (\cN,L)$, the condition (ii) in Lemma \ref{lem: general existential characterisation} can be restated as a finitary condition: For all tuples $\underline{x} = (x_j)_{j \in J}$ from $\cN$, for every $\varepsilon > 0$, all $\underline{a}\subseteq \cM$, and all $*$-polynomials $q_1, \dots  ,q_m$ and $r_1, \dots  ,r_n$, there exist $\underline{x}'$ from $\cM$ with $\norm{(x')_j} \leq \norm{x_j}$ and
				\begin{equation} \label{eq: existential composition 1}
					\max_{s,t} \left| \norm{q_s(\underline{a},\underline{x}') - E_{\cM}[r_t(\underline{a},\underline{x}')]}_{2,K} - \norm{q_s(\varphi(\underline{a}),\underline{x}) - E_{\cN}[r_t(\varphi(\underline{a}),\underline{x})]}_{2,L} \right| < \varepsilon.
				\end{equation}
				
				Now consider embeddings $\varphi: (\cM_1,K_1) \to (\cM_2,K_2)$ and $\psi: (\cM_2,K_2) \to (\cM_3,K_3)$ which are existential.  Let and $\underline{x}=(x_j)$ a tuple from $\cM_3$.  Let $\underline{a}$ be a tuple from $\cM_1$ and $q_1, \dots  ,q_m$ and $r_1, \dots  ,r_n$ be $*$-polynomials. Since $\psi$ is existential, the condition above gives that there exists a tuple $\underline{x}'=(x'_j)_{j\in J}$ in $\cM_2$ with $\| x'_j \| \leq \norm{x_j}$ and
				\begin{equation} \label{eq: existential composition 2}
					\max_{s,t} \left| \norm{q_s(\varphi(\underline{a}),\underline{x}') - E_{\cM_2}[r_t(\varphi(\underline{a}),\underline{x}')]}_{2,K_2} - \norm{q_s(\psi \circ \varphi(\underline{a}),\underline{x}) - E_{\cM_3}[r_t(\psi \circ \varphi(\underline{a}),\underline{x})]}_{2,K_3} \right| < \varepsilon/2.
				\end{equation}
				Then since $\varphi$ is existential, there exists a tuple $\underline{x}''$ in $\cM_1$ such that $\| (x'')_j \| \leq \| x'_j \| \leq \| x_j \|$ for each $j \in J$ and
				\begin{equation} \label{eq: existential composition 3}
					\max_{s,t} \left| \norm{q_s(\underline{a},\underline{x}'') - E_{\cM_1}[r_t(\varphi(\underline{a}),\underline{x}'')]}_{2,K_1} - \norm{q_s(\varphi(\underline{a}),\underline{x}') - E_{\cM_2}[r_t(\varphi(\underline{a}),\underline{x}')]}_{2,K_2} \right| < \varepsilon/2.
				\end{equation}
				Combining \eqref{eq: existential composition 2} and \eqref{eq: existential composition 2} with the triangle inequality, we deduce that \eqref{eq: existential composition 1} holds for $\psi \circ \varphi: \cM_1 \to \cM_3$, and hence the embedding is existential.
				
				\emph{(ii):} Given any tuple $\underline{a}$ from $\cM_1$ and $\underline{x}$ from $\cM_2$, we can apply the existential condition \eqref{eq: existential composition 1} to $\underline{a}$ from $\cM_1$ and $\psi(\underline{x})$ from $\cM_3$, and hence conclude that \eqref{eq: existential composition 1} holds for $\underline{a}$ and $\underline{x}$.  (Alternatively, this is equally easy to prove from the ultraproduct characterisation.)
			\end{proof}
			
			The next lemma is also true for existential embeddings in general.  It shows that they are preserved under inductive limits in an appropriate sense.
			
			\begin{lemma} \label{lem: existential inductive limit}
				Let $\varphi: (\cM,K) \to (\cN,L)$ be an embedding of $\mathrm{W}^*$-bundles.  Assume that $(\cN,L)$ is the inductive limit of a family of $\mathrm{W}^*$-bundles $(\cN_i,L_i)_{i \in I}$ with respect to a family of embeddings $\psi_{i,j}: (\cN_i,L_i) \to (\cN_j,L_j)$ for $i < j$ in $I$, and view $\cN_i$ as a subalgebra of $\cN$.  Suppose there is $i_0 \in I$ such that $\varphi(\cM) \subseteq \cN_{i_0}$ and the embedding $\varphi_i: (\cM,K) \to (\cN_i,L_i)$ is existential for every $i \geq i_0$.  Then $\varphi$ is existential.
			\end{lemma}
			
			\begin{proof}
				Fix a generating tuple $\underline{a}=(a_s)_{s \in S}$ for $\cM$ and generating tuples $\underline{x}^{(i)}=(x_j)_{j\in T_i}$ for $\cN_i$ for each $i \geq i_0$, where by ``generating'' we mean that they generate a $*$-subalgebra which is dense in the uniform $2$-norm.  Let $\underline{x} = (x_j)_{j \in J}$ be the tuple formed by joining together the tuples $\underline{x}^{(i)}$.  By definition of inductive limits, $\underline{b}$ generates a dense $*$-subalgebra of $\cN$.  To show that $\varphi$ is existential, we will use Lemma \ref{lem: general existential characterisation}(iii) with the tuples $\underline{a}$ and $\underline{x}$.  We again reformulate it as a finitary condition; we must show that every $\varepsilon > 0$ and all $*$-polynomials $q_1, \dots  ,q_m$ and $r_1, \dots  ,r_n$, there exist $\underline{b}'$ from $\cM$ with $\norm{(b')_t} \leq \norm{b_t}$ such that \eqref{eq: existential composition 1} holds.  To prove this, note that the finite collection of $*$-polynomials $q_1, \dots  ,q_m$ and $r_1, \dots  ,r_n$ only depend on a finite subset of the variables in $\underline{x}$, say $(x_j)_{j \in J_0}$, and in particular, the relevant elements in $\underline{x}$ are contained in $\cN_i$ for some $i \geq i_0$.  Since $\varphi_i$ is existential, there exists a tuple $\underline{x}'^{(0)} = (x^{(0)}_j)_{j \in J_0}$ from $\cM$ with $\norm{x^{(0)}_j} \leq \norm{x_j}$ for $j \in J_0$ which satisfy \eqref{eq: existential composition 1}.  We extend $\underline{x}'^{(0)}$ to a tuple $\underline{x}'$ indexed by $J$ by choosing the entries for indices in $J \setminus J_0$ arbitrarily such that $\norm{(x')_j} \leq \norm{x_j}$, and then $\underline{x}$ will satisfy \eqref{eq: existential composition 1}.  Hence, the condition (iii) from Lemma \ref{lem: general existential characterisation} holds, as desired.
			\end{proof}
			
			In the context of selflessness, we will primarily be interested in existential embeddings where the base space $K$ remains unchanged.  We therefore present a simpler characterisation of existential embeddings in this special case.
			
			\begin{lemma}\label{lem: existential characterisation same base space}
				Let $\cM$ and $\cN$ be $\mathrm{W}^*$-bundles over the same base space $K$.  Let $\varphi: (\cM,K) \to (\cN,K)$ be an embedding that restricts to the identity on $C(K)$.  The following are equivalent:
				\begin{enumerate}[(i)]
					\item $\varphi$ is existential.
					\item For every tuple $\underline{x} = (x_j)_{j \in J}$ in $\cN$, there exists a corresponding net $(\underline{x}^{(i)})^{i \in I}$ of tuples
					\begin{equation}
						\underline{x}^{(i)} = (x^{(i)}_j)_{j \in J}
					\end{equation}
					on some directed indexing set $I$ such that $\|x^{(i)}_j\| \leq \|x_j\|$, and for all tuples $\underline{a} \subseteq \cM$ and all $*$-polynomials $q$, we have
					\begin{equation} \label{eq: existential condition same base}
						\lim_{i\in I} \norm{E_{\cM}[q(\underline{a},\underline{x}^{(i)})] - E_{\cN}[q(\underline{a},\underline{x})]}_{C(K)} = \; \;  \lim_{i\in I} \sup_{\tau \in K} | \tau_{\cM}[q(\underline{a},\underline{x}^{(i)})] - \tau_{\cN}[q(\underline{a},\underline{x})]| = \, 0.
					\end{equation}
				\end{enumerate}
				Moreover, it suffices that (ii) holds only for some generating tuples $\underline{x}\subseteq \cN$ and $\underline{a} \in \cM$, i.e. we have the following third equivalent condition:
				\begin{enumerate}
					\item[(iii)] There exist tuples $\underline{x} = (x_j)_{j\in J} \subseteq\cN$ and $\underline{a}\subseteq \cM$ such that $\underline{a}$ generates a $\norm{\cdot}_{2,K}$-dense $*$-subalgebra of $\cM$, $(\varphi(\underline{a}),\underline{x})$ generates a $\norm{\cdot}_{2,K}$-dense $*$-subalgebra of $\cN$, and for which there exists a net of tuples $\underline{x}^{(i)}$ such that $\|x^{(i)}_j\| \leq \|x_j\|$, and for all $*$-polynomials $q$, \eqref{eq: existential condition same base} holds.
				\end{enumerate}
			\end{lemma}

			\begin{proof}
				\emph{(i) $\Rightarrow$ (ii):} This follows simply by noting that condition (ii) here is a special instance of (ii) in Lemma \ref{lem: general existential characterisation}. To be clear, assume (i). Let $\underline{x}$ be given as in the hypothesis. By Lemma \ref{lem: general existential characterisation}, choose a net $\underline{x}^{(i)}$ satisfying Lemma \ref{lem: general existential characterisation} item (ii) with respect to $\underline{x}\subseteq \cN$. Then we will show that $\underline{x}^{(i)}$ satisfies item (ii) of Lemma \ref{lem: existential characterisation same base space}, as we require.  Let $r = r(\underline{a},\underline{x})$ be a $*$-polynomial in the variables $\underline{x}\subseteq \cN$ some tuple $\underline{a}\subseteq \cM$. Set $a_0 := E_{\cN}[r(\underline{a},\underline{x})]\in C(K)\subseteq \cM$, and consider the extended tuple $\tilde{\underline{a}} := (\underline{a},a_0)\subseteq\cM$. Define the $*$-polynomials $q(\underline{\tilde{a}},\underline{x}):=a_0$ and $r(\underline{\tilde{a}},\underline{x}):=r(\underline{a},\underline{x})$. Then applying equation (\ref{eq: existential condition}) with these choices of $q$ and $r$, and recalling that $\|\cdot\|_{2,K}$ restricts to $\|\cdot \|_{C(K)}$ on $C(K)$, we have that that
				\begin{equation}\begin{split}
						\lim_{i\in I} \norm{E_{\cN}[r(\underline{a},\underline{x})] - E_{\cM}[r(\underline{a},\underline{x}^{(i)})]}_{C(K)} 
						&= \; \; \lim_{i\in I} \norm{q(\underline{\tilde{a}},\underline{x}^{(i)}) - E_{\cM}[r(\underline{\tilde{a}},\underline{x}^{(i)})]}_{C(K)}\\
						&= \; \; \norm{q(\phi(\underline{\tilde{a}}),\underline{x}) - E_{\cN}[r(\underline{\tilde{a}},\underline{x})]}_{C(K)}\\
						&= \; \; \norm{E_{\cN}[r(\underline{\tilde{a}},\underline{x})] - E_{\cN}[r(\underline{\tilde{a}},\underline{x})]}_{C(K)}\\
						&= \; \; 0,
				\end{split}\end{equation}
				as required.
				
				\emph{(ii) $\Rightarrow$ (iii):}  This is immediate.
				
				\emph{(iii) $\Rightarrow$ (i):}  Assume (iii). Let $q$ and $r$ be $*$-polynomials.  By the traciality and $C(K)$-bimodularity of $E$,
				\begin{multline}
					\norm{q(\underline{a},\underline{x}^{(i)}) - E_{\cM}[r(\underline{a},\underline{x}^{(i)})]}_{2,K}^2 \\
					= \norm{E_{\cM}[(q^*q)(\underline{a},\underline{x}^{(i)})] - 2 \re (E_{\cM}[q^*(\underline{a},\underline{x}^{(i)})] E_{\cM}[r(\underline{a},\underline{x}^{(i)})]) + |E_{\cM}[r(\underline{a},\underline{x}^{(i)})]|^2}_{C(K)}.
				\end{multline}
				Likewise,
				\begin{multline}
					\norm{q(\underline{a},\underline{x}) - E_{\cN}[r(\underline{a},\underline{x})]}_{2,K}^2 \\
					= \norm{E_{\cN}[(q^*q)(\underline{a},\underline{x})] - 2 \re (E_{\cN}[q^*(\underline{a},\underline{x})] E_{\cN}[r(\underline{a},\underline{x})]) + |E_{\cN}[r(\underline{a},\underline{x})]|^2}_{C(K)}.
				\end{multline}
				Therefore, by the triangle inequality and the reverse triangle inequality,
				\begin{align}
					& \left| \norm{q(\underline{a},\underline{x}^{(i)}) - E_{\cM}[r(\underline{a},\underline{x}^{(i)})]}_{2,K}^2 - \norm{q(\underline{a},\underline{x}) - E_{\cN}[r(\underline{a},\underline{x})]}_{2,K}^2 \right| \label{eq: existential bound left} \\
					\leq & \norm{E_{\cM}[(q^*q)(\underline{a},\underline{x}^{(i)}) - E_{\cN}[(q^*q)(\underline{a},\underline{x})]}_{C(K)} \label{eq: existential bound first term} \\
					&+ 2 \norm{E_{\cM}[q^*(\underline{a},\underline{x}^{(i)})] E_{\cM}[r(\underline{a},\underline{x}^{(i)})] - E_{\cN}[q^*(\underline{a},\underline{x})] E_{\cN}[r(\underline{a},\underline{x})]}_{C(K)} \label{eq: existential bound second term} \\
					&+ \norm{|E_{\cM}[r(\underline{a},\underline{x}^{(i)})]|^2 - |E_{\cN}[r(\underline{a},\underline{x})]|^2}_{C(K)}. \label{eq: existential bound third term}
				\end{align}
				Note that \eqref{eq: existential bound first term} vanishes in the limit over $i$ by hypothesis.  Meanwhile, \eqref{eq: existential bound second term} and \eqref{eq: existential bound third term} can be estimated using the general inequality $\norm{ab - cd} \leq \norm{a - c} \norm{b} + \norm{c} \norm{b - d}$ which holds in $C(K)$, giving respectively the upper bounds
				\begin{multline} \label{eq: existential bound second term 2}
					2 \norm{E_{\cM}[q(\underline{a},\underline{x}^{(i)})] - E_{\cN}[q(\underline{a},\underline{x})]}_{C(K)} \norm{E[r(\underline{a},\underline{x}^{(i)})]}_{C(K)} \\
					+ 2 \norm{E_{\cN}(q(\underline{a},\underline{x})}_{C(K)} \norm{E_{\cM}[r(\underline{a},\underline{x}^{(i)})] - E_{\cN}[r(\underline{a},\underline{x}]}_{C(K)}
				\end{multline}
				and
				\begin{equation} \label{eq: existential bound third term 2}
					\left( \norm{E_{\cM}[r(\underline{a},\underline{x}^{(i)})]}_{C(K)} + \norm{E_{\cN}[r(\underline{a},\underline{x})]}_{C(K)} \right) \norm{E_{\cM}[r(\underline{a},\underline{x}^{(i)})] - E_{\cN}[r(\underline{a},\underline{x}]}_{C(K)}.
				\end{equation}
				Since $q(\underline{a},\underline{x}^{(i)})$ and $r(\underline{a},\underline{x}^{(i)})$ are bounded in operator norm as $i \to \infty$, both \eqref{eq: existential bound second term 2} and \eqref{eq: existential bound third term 2} also vanish.  Hence, \eqref{eq: existential bound left} vanishes as $i \to \infty$, which means that $\norm{q(\underline{a},\underline{x}^{(i)}) - E_{\cM}[r(\underline{a},\underline{x}^{(i)})]}_{2,K} \to \norm{q(\underline{a},\underline{x}) - E_{\cN}[r(\underline{a},\underline{x})]}_{2,K}$.  Hence, we can apply the implication (iii) $\Rightarrow$ (i) in Lemma \ref{lem: general existential characterisation} to conclude that the embedding $\varphi$ is existential.
			\end{proof}
			
			\begin{lemma} \label{lem: free product and ultraproduct}
				Let $\omega$ be an ultrafilter on an index set $I$.  Let $(\cM_1,K_1)$ and $(\cM_2,K_2)$ be $\mathrm{W}^*$-bundles.  Then there exists a unique $\mathrm{W}^*$-bundle embedding
				\begin{equation}
					(\cM_1,K_1)^\omega * (\cM_2,K_2)^\omega \to (\cM_1 * \cM_2, K_1 \times K_2)^\omega
				\end{equation}
				which restricts to the identity on $(\cM_1,K_1)^\omega$ and $(\cM_2,K_2)^\omega$.
			\end{lemma}
			
			\begin{proof}
				Consider the homomorphism $\rho: \cM_1^\omega *_\mathrm{u} \cM_2^\omega \to (\cM_1 * \cM_2)^\omega$.  We claim that $\rho$ is contractive with respect to the uniform $2$-norm.  Fix tuples $\underline{a} = (a^{(i)})_{i \in I} \in  \cM_1^\omega$ and $\underline{b} = (b^{(i)})_{i \in I}$ from $\cM_2^\omega$ and let $f$ be a $*$-polynomial in $(\underline{a},\underline{b})$.  Consider a limit trace $\lambda$ on $\cM_1 * \cM_2$ given as the limit of traces $\tau^{(i)} * \sigma^{(i)}$ on $\cM_1 * \cM_2$.  Let $\tau$ be the limit trace on $\cM_1^\omega$ given by $(\tau^{(i)})_{i \in I}$ and let $\sigma$ be the limit trace on $\cM_2^\omega$ given by $(\sigma^{(i)})_{i \in I}$.  Using Lemma \ref{lem: polynomial dependence of moments}, we see that
				\begin{equation} \label{eq: trace on free product versus ultraproduct}
					\tau * \sigma(f(\underline{a},\underline{b})) = \lim_i \tau^{(i)} * \sigma^{(i)}(f(\underline{a}^{(i)},\underline{b}^{(i)})) = \lambda(\rho(f(\underline{a},\underline{b}))).
				\end{equation}
				Since the same holds for $f^*f$, we obtain
				\begin{equation}
					\norm{\rho(f(\underline{a},\underline{b}))}_{2,\lambda} = \norm{f(\underline{a},\underline{b})}_{2,\tau*\sigma} \leq \norm{f(\underline{a},\underline{b})}_{2,\Sigma_\omega K_1 \times \Sigma_\omega K_2}.
				\end{equation}
				Since limit traces $\lambda$ are dense in $\Sigma_\omega(K_1 \times K_2)$, we have
				\begin{equation}
					\norm{\rho(f(\underline{a},\underline{b}))}_{2,\Sigma_\omega(K_1 \times K_2)} \leq \norm{f(\underline{a},\underline{b})}_{2,\Sigma_\omega K_1 \times \Sigma_\omega K_2}.
				\end{equation}
				On the other hand, every trace on $\cM_1^\omega * \cM_2^\omega$ from $\Sigma_\omega K_1 \times \Sigma_\omega K_2$ has the form $\tau * \sigma$ where $\tau$ and $\sigma$ are in the closure of limit traces.  Using Lemma \ref{lem: polynomial dependence of moments}, the map $(\tau,\sigma) \mapsto \tau * \sigma$ is continuous, so to evaluate $\norm{f(\underline{a},\underline{b})}_{2,\Sigma_\omega K_1 \times \Sigma_\omega K_2}$ it suffices to test the free product of limit traces $\tau$ and $\sigma$ given by $(\tau^{(i)})_{i \in I}$ and $(\sigma^{(i)})_{i \in I}$.  Then $(\tau^{(i)} * \sigma^{(i)})_{i \in I}$ defines a limit trace $\lambda$ on $(\cM_1 * \cM_2)^\omega$.  Therefore, we conclude that
				\begin{equation}
					\norm{f(\underline{a},\underline{b})}_{2,\Sigma_\omega K_1 \times \Sigma_\omega K_2} = \norm{\rho(f(\underline{a},\underline{b}))}_{2,\Sigma_\omega(K_1 \times K_2)}.
				\end{equation}
				The mapping $\rho$ is thus isometric with respect to the appropriate uniform $2$-norms, so it descends to an isometric map on the quotient completion $\rho': \cM_1^\omega * \cM_2^\omega \to (\cM_1 * \cM_2)^\omega$.  By functoriality of ultrapowers, it maps $C(\Sigma_\omega K_1)$ and $C(\Sigma_\omega K_2)$ into $C(\Sigma_\omega(K_1 \times K_2))$.  Thus, it maps $C(\Sigma_\omega K_1 \times \Sigma_\omega K_2)$ into $C(\Sigma_\omega(K_1 \times K_2))$.
				
				Using \eqref{eq: trace on free product versus ultraproduct}, we conclude that for $f \in \cM_1^\omega * \cM_2^\omega$ in the image of the quotient map $\cM_1^\omega *_\mathrm{u} \cM_2^\omega \to \cM_1^\omega * \cM_2^\omega$, the functions $E_{(\cM_1 * \cM_2)^\omega}(\rho'(f))$ and $\rho' \circ E_{\cM_1^\omega * \cM_2^\omega}(f)$ agree at all limit traces in $\Sigma_\omega(K_1 \times K_2)$.  Since both are continuous functions on $\Sigma_\omega(K_1 \times K_2)$ and limit traces are dense, we have $E_{(\cM_1 * \cM_2)^\omega}(\rho'(f)) = \rho'(E_{\cM_1^\omega * \cM_2^\omega}(f))$.  Then since the map $\rho'$ is isometric with respect to the uniform $2$-norm, this equality extends to the completion.  Thus, $E_{(\cM_1 * \cM_2)^\omega} \circ \rho' = \rho' \circ E_{\cM_1^\omega * \cM_2^\omega}$ as desired.
			\end{proof}
			
			\begin{lemma} \label{lem: free product of existential}
				Suppose that $\varphi_1: (\cM_1,K_1) \to (\cN_1,L_1)$ and $\varphi_2: (\cM_2,K_2) \to (\cN_2,L_2)$ are existential embeddings of $\mathrm{W}^*$-bundles.  Then the morphism $\varphi_1 * \varphi_2: (\cM_1,K_1) * (\cM_2,K_2) \to (\cN_1,L_1) * (\cN_2,L_2)$ given by Proposition \ref{prop: free product functoriality} is an existential embedding.
			\end{lemma}
			
			\begin{proof}
				Since $\varphi_j$ is existential, there is some ultrafilter $\omega$ on some index set $I$ and an embedding $\psi_j: (\cN_j,L_j) \to (\cM_j^\omega, \Sigma_\omega K_j)$ such that $\psi_j \circ \varphi_j$ is the diagonal embedding.  Note that we can assume without loss of generality that the same index set $I$ and ultrafilter $\omega$ is used for both $\psi_1$ and $\psi_2$, since we can always form a product ultrafilter $\omega_1 \times \omega_2$ on $I_1 \times I_2$ from any two given ultrafilters $\omega_1$ on $I_1$ and $\omega_2$ on $I_2$.
				
				Proposition \ref{prop: free product functoriality} yields a $\mathrm{W}^*$-bundle morphism $\varphi_1 * \varphi_2: (\cM_1,K_1) * (\cM_2,K_2) \to (\cN_1,L_1) * (\cN_2,L_2)$, which also satisfies $(\varphi_1 * \varphi_2)|_{C(K_1) \otimes C(K_1)} = \varphi_1|_{C(K_1)} \otimes \varphi_2|_{C(K_1)}$.  Since $\varphi_1|_{C(K_1)}$ and $\varphi_2|_{C(K_2)}$ are injective, we conclude that $(\varphi_1 * \varphi_2)|_{C(K_1 \times K_2)}$ is injective.  Then by the last statement in Example \ref{ex: embeddings}, this implies that $\varphi_1 * \varphi_2$ is an embedding.  By the same token, we obtain an embedding of $\mathrm{W}^*$-bundles
				\begin{equation}
					\psi_1 * \psi_2: (\cN_1,L_1) * (\cN_2,L_2) \to (\cM_1,K_1)^\omega * (\cM_2,K_2)^\omega.
				\end{equation}
				
				Furthermore, by Lemma \ref{lem: free product and ultraproduct}, we have an embedding
				\begin{equation}
					\rho: (\cM_1,K_1)^\omega * (\cM_2,K_2)^\omega \to (\cM_1 * \cM_2, K_1 \times K_2)^\omega.
				\end{equation}
				By composition, we obtain the embedding
				\begin{equation}
					\rho \circ (\psi_1 * \psi_2): (\cN_1,L_1) * (\cN_2,L_2) \to (\cM_1 * \cM_2, K_1 \times K_2)^\omega.
				\end{equation}
				Note that $\rho \circ (\psi_1 * \psi_2) \circ (\varphi_1 * \varphi_2) = \rho \circ (\Delta_1 * \Delta_2)$ where $\Delta_j$ is the diagonal embedding.  Let $\Delta: (\cM_1 * \cM_2,K_1 \times K_2) \to (\cM_1 * \cM_2,K_1 \times K_2)^\omega$ be the diagonal embedding.  Since $\rho$ restricts to the identity on $(M_1,K_1)^\omega$ and $(M_2,K_2)^\omega$, then in particular $\rho \circ (\Delta_1 * \Delta_2)$ agrees with $\Delta$ on $\cM_1$ and on $\cM_2$.  Since $\cM_1$ and $\cM_2$ generate a dense $*$-subalgebra of $\cM_1 * \cM_2$ with respect to the uniform $2$-norm, we conclude that
				\begin{equation}
					\rho \circ (\psi_1 * \psi_2) \circ (\varphi_1 * \varphi_2) = \rho \circ (\Delta_1 * \Delta_2) = \rho \circ (\Delta_1 * \Delta_2) = \Delta.
				\end{equation}
				Thus, $\rho \circ (\psi_1 * \psi_2)$ witnesses that the embedding $\varphi_1 * \varphi_2$ is existential.
			\end{proof}

			\bibliographystyle{plain}
			\bibliography{references}

		\end{document}